\documentclass[11pt,a4paper]{article}

\usepackage[T1]{fontenc}
\usepackage{lmodern}
\usepackage{amsmath,amssymb,amsthm}
\usepackage[margin=25mm]{geometry}
\usepackage{enumitem}
\usepackage{tikz}
\usepackage{microtype}
\usepackage[hidelinks]{hyperref}
\theoremstyle{plain}
\newtheorem{theorem}{Theorem}[section]
\newtheorem{lemma}[theorem]{Lemma}
\newtheorem{corollary}[theorem]{Corollary}
\newtheorem{proposition}[theorem]{Proposition}
\newtheorem{maintheorem}{Theorem}

\theoremstyle{definition}
\newtheorem{definition}[theorem]{Definition}
\newtheorem{example}[theorem]{Example}
\newtheorem{remark}[theorem]{Remark}
\numberwithin{equation}{section}
\setlist[enumerate,1]{label=\textup{(\arabic*)},leftmargin=2.4em}
\setlist[itemize]{leftmargin=1.5em}
\setlist{itemsep=1pt,topsep=3pt,parsep=0pt,beginpenalty=10000}

\newcommand{\IL}{\mathsf{IL}}
\newcommand{\ILW}{\mathsf{ILW}}
\newcommand{\ILP}{\mathsf{ILP}}
\newcommand{\ILM}{\mathsf{ILM}}
\newcommand{\GL}{\mathsf{GL}}
\newcommand{\ILb}{\mathsf{IL}^{\circ}}
\newcommand{\All}{\IL(\mathrm{All})}
\newcommand{\PA}{\mathsf{PA}}
\newcommand{\Sb}{\mathsf{S}^1_2}
\newcommand{\Lang}{\mathcal L}
\newcommand{\Kclass}{\mathcal K}
\newcommand{\Int}{\operatorname{Int}}
\newcommand{\Con}{\operatorname{Con}}
\newcommand{\Prf}{\operatorname{Prf}}
\newcommand{\Ax}{\operatorname{Ax}}
\newcommand{\tri}{\mathrel{\triangleright}}
\newcommand{\m}[1]{#1^{\circ}}
\newcommand{\bx}{\Box_{\circ}}
\newcommand{\dm}{\Diamond_{\circ}}
\newcommand{\proves}{\vdash}
\newcommand{\F}{\mathfrak F}

\title{The Interpretability Logic $\mathrm{IL}(\mathrm{All})$:\\
	Characterization and Decidability}
\author{Mitar Nedeljkovic\\[2pt]
	\normalsize University of Pristina in Kosovska Mitrovica, Serbia\\
	\normalsize\texttt{mitar.nedeljkovic@gmail.com}}
\date{}
\hypersetup{
	pdftitle={The Interpretability Logic IL(All): Characterization and Decidability},
	pdfauthor={Mitar Nedeljkovic}}

\AtBeginDocument{\setbox0\hbox{$\mathfrak F_{\mathfrak F}$}}

\begin{document}
	
	\maketitle
	
	\begin{abstract}
The interpretability logic $\All$ consists of the modal principles about provability and relative interpretability that are valid in all reasonable arithmetical theories. The problem of characterizing this logic was raised by Visser in the late 1980s and has remained open. We solve this problem. We axiomatize $\All$ by finitely many schemes in an extended modal language, in which one can refer to the finite extensions of a given theory $T$ and also to those of Buss's theory $\Sb$, a finitely axiomatized subtheory of~$T$. The axioms are versions of the basic principles of interpretability logic for this language and one new principle, which we call packet denial. We also characterize $\All$ semantically, as the logic of all finite frames that are intersections of an $\ILM$-frame and an $\ILP$-frame, where $\ILM$ and $\ILP$ are the interpretability logics of Peano arithmetic and of sufficiently strong and sound finitely axiomatized theories, respectively. It follows that $\All$ is decidable and has the finite model property. Moreover, all arithmetical instances of the formulas in $\All$ are provable in $\Sb$, and several variants of the definition of $\All$ yield the same logic. We also show that $\All$ is not finitely axiomatizable in the usual modal language. It cannot even be axiomatized by schemes in a bounded number of propositional letters.
\end{abstract}



\section{Introduction}\label{sec:intro}

A first-order theory $T$ \emph{interprets} a first-order theory $V$ if the language of $V$ can be translated into the language of~$T$ in such a way that all theorems of $V$ become theorems of~$T$; see Definition~\ref{def:int}. Interpretations are a standard tool for the comparison of theories. \emph{Interpretability logic} studies what a theory $T$ can prove about interpretations between its extensions $T+\varphi$, where $\varphi$ is a sentence of the language of $T$ that is added as a new axiom. For this purpose $T$ must contain enough arithmetic to speak about proofs and interpretations.

The formulas of interpretability logic are built from propositional letters and the constant $\bot$ by means of the Boolean connectives, a unary operator $\Box$ and a binary operator~$\tri$. If sentences of the language of $T$ are assigned to the letters, then every formula becomes a sentence of this language, which is called an \emph{arithmetical instance} of the formula in~$T$. Here $\Box A$ becomes the sentence that expresses that $T$ proves $A$, and $A\tri B$ becomes the sentence that expresses that $T+A$ interprets $T+B$. We write $\Diamond A$ for $\neg\Box\neg A$, which says that $T+A$ is consistent. A formula is \emph{valid} for $T$ if all its arithmetical instances in $T$ are provable in~$T$, and the \emph{interpretability logic} $\IL(T)$ of $T$ consists of all formulas that are valid for~$T$.

For the operator $\Box$ alone, the corresponding logic is called the \emph{provability logic} of~$T$. Solovay \cite{Solovay} proved that the provability logic of Peano arithmetic $\PA$ is the G\"odel--L\"ob logic $\GL$, whose characteristic axiom is L\"ob's principle $\Box(\Box A\to A)\to\Box A$. His result extends to all sufficiently strong sound theories with a computably enumerable set of axioms. Interpretability logic is more sensitive to the choice of~$T$. Berarducci \cite{Berarducci} and, independently, Shavrukov \cite{Shavrukov} proved that $\IL(\PA)$ is the logic $\ILM$. Visser \cite{VisserIL} proved that $\IL(T)$ is the logic $\ILP$ if $T$ is finitely axiomatized and satisfies certain natural conditions; an example is G\"odel--Bernays set theory. The logics $\ILM$ and $\ILP$ extend a basic logic $\IL$, which will be defined in Section~\ref{sec:logic}, by the axiom schemes
\[
M\colon\ (A\tri B)\to\bigl((A\land\Box C)\tri(B\land\Box C)\bigr)\qquad\text{and}\qquad
P\colon\ (A\tri B)\to\Box(A\tri B),
\]
respectively. The principle $M$ says that interpretability is preserved if the same provability statement $\Box C$ is added on both sides, and it is valid for theories such as $\PA$, which have induction for all formulas of their language. The principle $P$ says that an interpretability statement implies its own provability, and it is valid for theories that are given by a finite list of axioms.

Neither of these principles is valid for all theories, because $M$ does not belong to~$\ILP$, and $P$ does not belong to~$\ILM$. This leads to the question of which principles are valid for \emph{all} reasonable arithmetical theories, that is, for all theories that contain a certain weak theory of arithmetic. The logic of these principles is denoted by $\All$. The problem of characterizing it was raised by Visser~\cite[p.~177]{VisserIL}, who later listed it among the major open problems of interpretability logic \cite[Appendix~B]{VisserOverview}.

Visser first conjectured that the answer is the logic $\ILW$ \cite[p.~188]{VisserIL}, which extends $\IL$ by the principle $(A\tri B)\to\bigl(A\tri(B\land\Box\neg A)\bigr)$. The discovery of further valid principles led to stronger conjectures, first by Visser \cite[p.~100]{VisserFormalization} and then by Joosten and Visser~\cite{JV}. Goris and Joosten \cite{GJ-R} refuted the latter conjecture by finding a valid principle that is not derivable in the conjectured logic. They subsequently found two infinite series of further valid principles \cite{GJ-series}, and a third series is due to Mikec, Joosten and Vukovi\'c; see \cite[Chapter~8]{Mikec}. These principles provide lower bounds for $\All$; see \cite{Survey} for an overview. So far, a complete answer has been known for the fragment in which $\tri$ occurs only in the form $\top\tri A$, by a result of de Rijke \cite{deRijke}. The general problem has remained open \cite{FrigolaEtAl,Tame}.

In this paper we solve the problem. We axiomatize $\All$ by finitely many axiom schemes in an extended language, we characterize it in terms of the usual semantics, and we show that it is decidable (Theorem~\ref{thm:A}). In the usual language it is not finitely axiomatizable (Theorem~\ref{thm:B}).

\paragraph{Packets and the two-sorted language.}
The extension of the language is suggested by the principle~$P$. This principle is not valid for all theories, but a variant of it is. Suppose that a theory $Q$ interprets a theory $V$ that is given by a finite list of axioms. This can be certified by a finite object, which essentially consists of the translation and of proofs in $Q$ of the translated axioms. We call it a \emph{packet} for $V$ in~$Q$; see Definition~\ref{def:packet}. Even a weak theory of arithmetic can check the proofs in a packet, and therefore it proves that $Q$ interprets~$V$. This is why $P$ is valid for finitely axiomatized theories. If $T$ has infinitely many axioms, however, then a packet for $T+B$ would have to contain infinitely many proofs. We therefore replace $T+B$ by $\Sb+B$, where $\Sb$ is Buss's theory \cite{BussHandbook}, a finitely axiomatized weak theory of arithmetic that is contained in all theories under consideration.

To refer to the theory $\Sb+B$, we extend the language. As before, a formula $A$ on either side of $\tri$ stands for the theory $T+A$. In addition we admit the \emph{marked} expression $\m A$, which stands for $\Sb+A$. The variant of $P$ is the formula $(A\tri\m B)\to\Box(A\tri\m B)$, which is valid for every theory~$T$. It tells us what follows if there is a packet for $\Sb+B$ in $T+A$.

For a complete list of axioms we also have to know what follows if there is \emph{no} such packet. To formulate the answer, we also admit the expression $C\lor\m D$, which stands for the \emph{disjunction} of $T+C$ and $\Sb+D$, that is, for the theory whose theorems are the common theorems of both. A model of the disjunction is a model of $T+C$ or a model of $\Sb+D$. Suppose that $T+A$ interprets this disjunction. Then every model of $T+A$ yields a model of $T+C$ or a model of $\Sb+D$. If there is no packet for $\Sb+D$ in $T+A$, then we do not always obtain a model of $\Sb+D$, and hence some model of $T+A$ yields a model of $T+C$. This is the idea of our new principle, which we call \emph{packet denial}:
\begin{equation}\label{eq:pdintro}
	A\tri(C\lor\m D)\ \to\ \m{\bigl(\neg(A\tri\m D)\bigr)}\tri C .
\end{equation}
Its conclusion says that even the weak theory $\Sb$, together with the statement that there is no packet for $\Sb+D$ in $T+A$, interprets $T+C$. Here an interpretation takes the place of the model, as in the principle $\Diamond A\tri A$ of~$\IL$, which is a formalized version of the completeness theorem.

In this extended language, which we call \emph{two-sorted}, we define a logic~$\ILb$; see Definition~\ref{def:ILb}. Besides the tautologies, it has five axiom schemes: three axioms of $\IL$, adapted to the new language, the axiom $A\tri\m A$, which is valid because $T$ contains~$\Sb$, and packet denial. In Section~\ref{ssec:conseq} we derive from them, for example, the principle by which Goris and Joosten refuted the earlier conjecture.

\paragraph{Main results.}
Our main result describes $\All$ in two ways, by the axiom system $\ILb$ and by a class of models. The models are based on \emph{Veltman frames} \cite{dJV}, which play the same role for interpretability logic as Kripke frames do for other modal logics; see Section~\ref{ssec:intersections} for the definitions. De Jongh and Veltman proved that $\ILM$ and $\ILP$ consist of exactly those formulas that are valid on all frames of a certain kind, which are called \emph{$\ILM$-frames} and \emph{$\ILP$-frames}, respectively. For $\All$ we combine the two kinds of frames. If $N_1$ and $N_2$ are frames with the same points, then their \emph{intersection} $N_1\cap N_2$ is the frame with these points in which a relation holds if and only if it holds in both $N_1$ and~$N_2$. An \emph{arithmetical theory} is a theory that is given by a polynomial-time algorithm recognizing its axioms, whose language contains the language of arithmetic, and that proves the axioms of~$\Sb$; see Definition~\ref{def:theory}.

\begin{maintheorem}\label{thm:A}
	For every formula $A$ of interpretability logic the following are equivalent.
	\begin{enumerate}
		\item $A$ belongs to $\All$, that is, for every arithmetical theory $T$ all arithmetical instances of $A$ in $T$ are provable in~$T$.
		\item $A$ is provable in $\ILb$.
		\item $A$ is valid on $N_1\cap N_2$ for all finite $\ILM$-frames $N_1$ and all finite $\ILP$-frames $N_2$ with the same points.
		\item All arithmetical instances of $A$ in arithmetical theories are provable in $\Sb$.
	\end{enumerate}
	Moreover, $\All$ is decidable and has the finite model property.
\end{maintheorem}

Statement~(3) is not about the intersection of the logics $\ILM$ and $\ILP$, which is strictly larger than $\All$, as Visser showed \cite[\S9.3]{VisserOverview}. For example, the formula $(p\tri\Diamond q)\to\Box(p\tri\Diamond q)$ belongs to both logics, but not to~$\All$; see Example~\ref{ex:running}. By statement~(4), the principles in $\All$ can be verified in the weak theory $\Sb$, independently of the strength of~$T$. Here $\Sb$ is regarded as a theory in the language of~$T$, without additional axioms. Formulas with marks that can be derived in~$\ILb$ are also valid for all arithmetical theories (see Theorem~\ref{thm:arsound}), but we do not prove the converse; see Remark~\ref{rem:marked}.

The early conjectures about $\All$ proposed axiomatizations by finitely many principles. Our second result shows that no such axiomatization exists in the usual language.

\begin{maintheorem}\label{thm:B}
	The logic $\All$ is not finitely axiomatizable over~$\IL$. In fact, the following holds for every number~$k$. If all formulas in $\All$ with at most $k$ propositional letters are added to $\IL$ as axiom schemes, then there is still a formula in $\All$ that cannot be derived by means of modus ponens and necessitation.
\end{maintheorem}

In the two-sorted language, on the other hand, finitely many axiom schemes are sufficient by Theorem~\ref{thm:A}. This agrees with a remark of Goris and Joosten \cite[p.~24]{GJ-series}, who considered it unlikely that $\All$ has a nice axiomatization, but suggested that a richer language might simplify the answer.

\paragraph{An example.}
The following example shows how marks help to verify a formula without marks for all theories~$T$. Consider the formula
\begin{equation}\label{eq:psi1}
	(p\tri\Diamond q)\to\Box\bigl((q\tri p)\to\Box\neg q\bigr),
\end{equation}
and let $\varphi$ and $\psi$ be the sentences that are assigned to $p$ and~$q$. Then $\Diamond q$ stands for the sentence $\Con(T+\psi)$, which says that $T+\psi$ is consistent. By a strengthened form of G\"odel's second incompleteness theorem, a consistent theory $T+\psi$ does not interpret $\Sb+\Con(T+\psi)$, and hence it does not interpret $T+\Con(T+\psi)$ either; see Lemma~\ref{lem:second}. So if $T+\varphi$ interprets $T+\Con(T+\psi)$ and $T+\psi$ interprets $T+\varphi$, then $T+\psi$ is inconsistent, because interpretations can be composed. In \eqref{eq:psi1}, however, the second premise occurs within the scope of the outer box, and there the first premise cannot be used, because it need not be provable in~$T$. But it implies $p\tri\m{(\Diamond q)}$, which says that $T+\varphi$ interprets $\Sb+\Con(T+\psi)$. This statement implies its own provability, and it is sufficient for the argument. In the proof of Theorem~\ref{thm:B} we use generalizations of \eqref{eq:psi1} that contain more and more letters $p_0,\dots,p_n$ in place of $p$ and~$q$; see Section~\ref{sec:letters}.

The idea of replacing a theory by a finitely axiomatized part of it can also be found in the literature. Joosten and Visser \cite[\S3.3]{JV} use it to verify the principle $A\tri\Diamond B\to\Box(A\tri B)$. Mikec \cite[\S7.3.5]{Mikec} considers statements of the form $A\tri\m B$, which he writes as $A\tri_0B$, and proves that $A\tri B$ implies the provability of $A\tri\m B$ in~$\Sb$.

\paragraph{Outline of the paper.}
Section~\ref{sec:theories} contains the arithmetical preliminaries. In Section~\ref{sec:denial} we prove that packet denial is valid, and in Section~\ref{sec:logic} we define $\ILb$ and show that all arithmetical instances of its theorems are provable in~$\Sb$. In Section~\ref{sec:trees} we define simpler models for the two-sorted language. They are finite trees in which some of the nodes above a node $x$ may be hidden from~$x$. A marked expression refers to all nodes, and a plain expression refers only to those that are not hidden. In Section~\ref{sec:completeness} we show that every formula without marks that cannot be derived in $\ILb$ is false in such a model, and we obtain a bound for the size of the model, which yields decidability. In Section~\ref{sec:arcompleteness} we transform this model into an arithmetical theory $T$ and an arithmetical instance of the formula that is not provable in~$T$. The starting point is Visser's theorem on $\ILP$, which yields unprovable instances in a finitely axiomatized theory~$T_0$. The theory $T$ has the same axioms as~$T_0$, but they are defined by another formula; this idea goes back to Feferman \cite{Feferman} and is used systematically in~\cite{JMV}. Since $T_0$ cannot exclude that this formula defines further axioms, the principle $P$ can fail for~$T$. In Section~\ref{sec:all} we show that the trees and the frames $N_1\cap N_2$ validate the same formulas without marks, we complete the proof of Theorem~\ref{thm:A}, and we show that several variants of the definition of $\All$ yield the same logic. Theorem~\ref{thm:B} is proved in Section~\ref{sec:letters}, and Section~\ref{sec:conclusion} contains some further questions.

\emph{Notation.} Theories are denoted by $Q$, $T$, $U$, $V$, arithmetical sentences by $\varphi$, $\psi$, $\chi$, modal formulas by $A$, $B$, $C$, $D$, $E$, and expressions, that is, the possible arguments of~$\tri$, by $X$, $Y$, $Z$. In Section~\ref{sec:theories} the letters $A$, $B$, $C$, $D$ also stand for first-order formulas. The symbol $\tri$ binds more strongly than $\to$ and $\leftrightarrow$, and less strongly than all other symbols. For example, $\neg A\tri B\to C$ stands for $((\neg A)\tri B)\to C$.

\section{Theories and interpretations}\label{sec:theories}

In this section we fix the arithmetical setting and collect the facts about interpretations that will be needed. Interpretations can be composed and defined by cases, a theory interprets a finitely axiomatized theory if and only if there is a packet, and $\Sb$ together with the statement that a theory $Q$ is consistent interprets~$Q$. These facts are known, but we need them as theorems of the weak theory~$\Sb$, and therefore we derive them in some detail.

\subsection{Buss's theory}\label{ssec:base}

We formalize syntax in Buss's theory $\Sb$, for which we refer to \cite{BussHandbook}. This is a weak theory of arithmetic in which polynomial-time constructions can be carried out, and this is sufficient for our purposes. Formulas and proofs will be coded by numbers, and one should think of a number as the string of its binary digits. The language of $\Sb$ consists of the symbols $0,\mathsf S,+,\cdot,\le$ and three further function symbols.
\begin{itemize}
	\item $|x|$ is the number of binary digits of $x$, where $|0|=0$.
	\item $\lfloor x/2\rfloor$ is $x/2$, rounded down to an integer. This means that the last binary digit of $x$ is deleted.
	\item $x\mathbin{\#}y$ is the number $2^{|x|\cdot|y|}$, which has $|x|\cdot|y|+1$ binary digits. This function is needed because a transformed proof can be, for instance, as long as the square of the old length, whereas $x\cdot y$ has at most $|x|+|y|$ digits.
\end{itemize}

The axioms of $\Sb$ are finitely many basic axioms about these symbols, which are listed in \cite[p.~101]{BussHandbook}, and a restricted form of induction for the so-called $\Sigma^b_1$ formulas, which is called \emph{polynomial induction}. We shall use it only in the form (S3) below. A quantifier is \emph{bounded} if it has the form $\exists x\le t$ or $\forall x\le t$, where $x$ does not occur in~$t$. It is \emph{sharply bounded} if moreover $t$ has the form~$|t'|$. In this case a polynomial-time computation can go through all possible values of~$x$. The \emph{$\Sigma^b_1$ formulas} form the smallest class that contains all formulas in which every quantifier is sharply bounded and that is closed under $\land$, $\lor$ and the quantifiers $\forall x\le|t|$ and $\exists x\le t$; see \cite[pp.~99--100]{BussHandbook}.

We use the following facts about~$\Sb$.
\begin{enumerate}[label=\textup{(S\arabic*)},leftmargin=3em]
	\item $\Sb$ is finitely axiomatizable \cite[\S2.1]{JMV}. This is essential for us, because packets exist only for finitely axiomatized theories.
	\item A function is computable in polynomial time if and only if it can be defined by a $\Sigma^b_1$ formula for which $\Sb$ proves the existence and the uniqueness of the values; see \cite[Theorem~1.3.4.1]{BussHandbook} for one direction and \cite[Theorem~3.2]{BussHandbook} for the other one. These functions are called \emph{feasible}. Symbols for feasible functions may be added to $\Sb$ together with their definitions, and they may be used in the induction axioms. No new theorems in the original language arise in this way; see \cite[Theorems 1.3.3.3 and~1.3.4.2]{BussHandbook}.
	\item $\Sb$ proves the scheme of \emph{length induction} $A(0)\land\forall x\,(A(x)\to A(x+1))\to\forall x\,A(|x|)$ for $\Sigma^b_1$ formulas~$A$, which may contain further free variables; see \cite[Theorem~1.3.3.4]{BussHandbook}. This is ordinary induction, but its conclusion holds only for numbers of the form~$|x|$. With the help of~$\#$, it can be carried out up to every polynomial in the lengths of the given data.
	\item Suppose that $\Sb$ proves $\forall x\,\exists y\,A(x,y)$ for a $\Sigma^b_1$ formula~$A$. Then there is a feasible function $f$ that computes such a $y$ from~$x$, and $\Sb$ proves $\forall x\,A(x,f(x))$. This is Buss's witnessing theorem; see \cite[Theorem~2.3]{JMV} for this formulation and \cite[\S3.2]{BussHandbook} for the method of proof.
\end{enumerate}

Two kinds of formulas will play a special role. Formulas of the first kind express statements that can be checked in polynomial time, such as ``$w$ is a proof of $s$ in the theory~$T$''. A formula $A$ is called \emph{$\Delta^b_1$ in $\Sb$} if $\Sb$ proves that $A$ and $\neg A$ are both equivalent to $\Sigma^b_1$ formulas. For example, let $A$ say that $x$ is even. Then $A$ is equivalent to $\exists y\le x\,(x=y+y)$, and $\neg A$ is equivalent to $\exists y\le x\,(x=y+y+1)$. So whether the answer is yes or no, there is always a number $y\le x$ that shows it. The relations that are defined by such formulas are exactly the relations that are decidable in polynomial time; see \cite[pp.~104 and~127]{BussHandbook}.

Formulas of the second kind say that there is a number with such a property, without a bound for its size. For example, ``$s$ is provable in~$T$'' says that there is a proof $w$ of $s$ in~$T$. A formula is called an \emph{$\exists\Sigma^b_1$ formula} if $\Sb$ proves that it is equivalent to a formula $\exists w\,D(w,\vec x)$, where $D$ is $\Delta^b_1$ in~$\Sb$. If a sentence of this kind is true, then there is a number $w$ that shows it, and $\Sb$ can check this number. Hence $\Sb$ proves every true $\exists\Sigma^b_1$ sentence; see Proposition~\ref{prop:basic}(3). This does not hold for the negations of such sentences. For example, the consistency of $\Sb$ is true, but $\Sb$ does not prove it.

\emph{Constructions in $\Sb$.} Many arguments below transform given proofs into new ones. For example, if we write a proof of $s\to t$ and a proof of $s$ one after the other and add the line $t$, then we obtain a proof of~$t$. We need that $\Sb$ \emph{proves} that such a transformation works, because we want to show that $\Sb$ proves statements such as ``if $s\to t$ and $s$ are provable in $T$, then $t$ is provable in~$T$''. We say that a construction \emph{can be carried out in $\Sb$} if it is given by a feasible function and if $\Sb$ proves that this function has the required property. Here we use one of the usual efficient codings, in which the binary code of an object is about as long as the object itself when it is written down, and we do not distinguish between an object and its code.

In all our constructions the new proof is composed of several parts, and we have to check two things. First, every part can be computed in polynomial time, and the number of the parts and their lengths are bounded by a polynomial in the lengths of the given data. Secondly, $\Sb$ proves for an arbitrary part that its lines are axioms or follow from earlier lines. Then $\Sb$ proves by length induction on $i$ that the first $i$ parts are correct. We shall carry this out in detail once, in the proof of the deduction theorem; see Proposition~\ref{prop:basic}(1). In all later proofs we only describe the parts and leave these routine verifications to the reader.

\emph{Relational languages.} A translation is a dictionary that gives a formula for every symbol of a language. Function symbols are inconvenient for this purpose, because they can be nested. As usual, we therefore replace every function by the relation between its arguments and its value. For example, instead of $+$ we use a relation symbol $P$, where $P(x,y,z)$ means that $x+y=z$, and we add the axiom that for all $x$ and $y$ there is exactly one such~$z$. Constants are treated as functions without arguments. We still write formulas with function symbols, but we regard them as abbreviations. For example, $x+y=y+x$ stands for $\exists z\,\bigl(P(x,y,z)\land P(y,x,z)\bigr)$.

Thus all languages in this paper are \emph{finite relational languages with equality}. Let $\Lang$ be the language that we obtain in this way from the language of~$\Sb$. This is what we mean by the language of arithmetic. An $\Lang$-formula is called a $\Sigma^b_1$ formula if it is the unabbreviated form of a $\Sigma^b_1$ formula with function symbols. By (S1), Buss's theory can be axiomatized by finitely many $\Lang$-sentences. We fix such a finite set of sentences, and from now on $\Sb$ denotes this set.

\subsection{Theories}\label{ssec:theories}

In order to express in the language of $\Sb$ that a sentence is provable in a theory~$T$, we have to say which sentences are axioms of~$T$. For this we need a formula $\Ax_T(u)$ in the language of $\Sb$, which says that the number $u$ is the code of an axiom of~$T$. For example, if $T$ has the axioms $\varphi_1,\dots,\varphi_n$, then we can take the formula $u=\varphi_1\lor\dots\lor u=\varphi_n$. If $T$ is Peano arithmetic, then $\Ax_T(u)$ says that $u$ is one of the basic axioms or has the form of an induction axiom. Since $\Sb$ can speak about the axioms of $T$ only by means of $\Ax_T(u)$, we include this formula in the definition of a theory.

\begin{definition}\label{def:theory}
	A \emph{theory} $T$ consists of a finite relational language $\Lang_T$ and an $\Lang$-formula $\Ax_T(u)$ with the following two properties.
	\begin{enumerate}
		\item The formula $\Ax_T(u)$ is $\Delta^b_1$ in~$\Sb$.
		\item $\Sb$ proves that every $u$ with $\Ax_T(u)$ is an $\Lang_T$-sentence.
	\end{enumerate}
	The sentences for which $\Ax_T$ is true are called the \emph{axioms} of~$T$. We write $T\proves\varphi$ if $\varphi$ is derivable from the axioms of~$T$. An \emph{arithmetical theory} is a theory $T$ such that $\Lang_T$ contains $\Lang$ and $T$ proves all axioms of~$\Sb$.
\end{definition}

Property (1) says that the axioms can be recognized in polynomial time by a method that $\Sb$ knows to be correct. A theory in our sense is not just a set of axioms, but a set of axioms together with a formula that defines it. This is usual in interpretability logic, see for instance \cite[\S1.2]{JV}. In Section~\ref{sec:arcompleteness} it will be important how this formula is chosen.

We use the following notation. A finite set $V$ of sentences is regarded as the theory whose axioms are given by the formula $\bigvee_{\varphi\in V}u=\varphi$. Such theories are called \emph{finitely axiomatized}. If $T$ is a theory and $\varphi$ is an $\Lang_T$-sentence, then $T+\varphi$ is the theory with the same language and the axiom formula $\Ax_T(u)\lor u=\varphi$. Here $\varphi$ stands for a term that denotes its code. If $T$ is an arithmetical theory, then $\Lang_T$ may contain symbols outside~$\Lang$. In this case $\Sb+\varphi$ is also regarded as a theory in the language~$\Lang_T$. We use $T+\varphi$ and $\Sb+\varphi$ also inside~$\Sb$, where $\varphi$ is a variable for $\Lang_T$-sentences. This variable then occurs as a free variable in the axiom formula.

\emph{Craig's trick.} Later we shall have to add a sentence $\varphi$ to a theory $T$ under a condition. For example, we may want $\varphi$ to be an axiom only if a certain sentence $s$ is provable in a theory~$Q$. The obvious description of the new axioms is this: $u$ is an axiom of~$T$, or $u$ is $\varphi$ and $s$ is provable in~$Q$. But in general this description does not have property (1), because ``$s$ is provable in~$Q$'' says that there is a proof of~$s$, without a bound for its size.

Craig's trick solves this problem. Instead of $\varphi$ we add a sentence that says the same as $\varphi$, but that also contains a proof of~$s$. More precisely, for every proof $w$ of $s$ in $Q$ we add the axiom $\varphi\land\top_w$. Here $\top_w$ is a logically valid sentence that shows the binary digits of~$w$. It is the conjunction of the sentences $\forall x\,x=x$ for every digit $0$ and $\forall y\,y=y$ for every digit~$1$. For example, $5$ is $101$ in binary, and hence $\top_5$ is $\forall y\,y=y\land\forall x\,x=x\land\forall y\,y=y$.

If $s$ is provable in $Q$, then we have added an axiom that is equivalent to~$\varphi$, and $\Sb$ can verify this equivalence by proving $\top_w$ digit by digit. If $s$ is not provable in $Q$, then we have added nothing. Moreover, the new axioms can be recognized in polynomial time, because we can read off $w$ from $\varphi\land\top_w$ and check whether it is a proof of~$s$ in~$Q$. The same method works for every condition of the form ``there is a $w$ such that \dots'', if it can be checked in polynomial time whether a given $w$ is suitable. The method also shows that property (1) is not a serious restriction: if the axioms of a theory are listed by an algorithm, then we can attach to each of them the record of the computation that lists it.

\emph{Proofs.} We shall transform proofs line by line into other proofs, and therefore we have to fix a proof calculus. The primitive logical symbols are $\neg,\land,\exists$, and the other ones are regarded as abbreviations. The sentence $\bot$ is $\exists x\,\neg\,x=x$, and $\top$ is $\forall x\,x=x$. The conjunction of an empty set of formulas is~$\top$. A \emph{proof} in a theory $T$ is a finite sequence of $\Lang_T$-formulas, its \emph{lines}. Every line is an axiom of~$T$, a logical axiom, or it follows from earlier lines by one of two rules. The logical axioms are the following formulas:
\begin{itemize}
	\item the instances of finitely many propositional schemes from which all tautologies can be derived;
	\item the formulas $\varphi(z)\to\exists y\,\varphi(y)$, where $z$ is a variable that is free for $y$ in $\varphi(y)$;
	\item finitely many sentences which say that $=$ is reflexive and that equal objects can be replaced by each other in atomic formulas.
\end{itemize}
The rules are modus ponens and the following rule for the existential quantifier: from $\varphi\to\psi$ we may infer $\exists y\,\varphi\to\psi$ if $y$ is not free in~$\psi$. A proof is a proof \emph{of} its last line.

\emph{Provability as a formula.} Let $\Prf_T(w,s)$ be the $\Lang$-formula which says that $w$ is a proof of the $\Lang_T$-sentence $s$ in~$T$. In this formula $\Ax_T$ is used in order to say that a line is an axiom of~$T$. Since $\Ax_T$ is $\Delta^b_1$ in~$\Sb$, so is $\Prf_T$. We define
\[
\Box_T\,s\ :\Longleftrightarrow\ \exists w\,\Prf_T(w,s),\qquad\qquad \Con(T)\ :\Longleftrightarrow\ \neg\Box_T\bot .
\]
Thus $\Box_T\,s$ is an $\exists\Sigma^b_1$ formula which says that $s$ is provable in~$T$, and $\Con(T)$ says that $T$ is consistent. When we say, for example, that $\Sb$ proves that $T$ and $T'$ have the same theorems, we mean that $\Sb$ proves the sentence $\forall s\,(\Box_T\,s\leftrightarrow\Box_{T'}\,s)$.

In the formula $\Box_T\,s$, the letter $s$ is a variable for codes of sentences. If we replace it by a term that denotes the code of a particular sentence $\varphi$, then we obtain the sentence $\Box_T\,\varphi$. A term that denotes the number $a$ is called a \emph{numeral} for $a$ and is written as~$\bar a$. We use the numerals defined in \cite[p.~116]{BussHandbook}, whose length is proportional to the number of binary digits of~$a$. Since numerals contain function symbols, a formula with numerals is an abbreviation, as explained in Section~\ref{ssec:base}. If $A(z)$ is a formula, then $A(\bar a)$ stands for $\exists z\,(z=\bar a\land A(z))$.

The following proposition collects the facts about provability that we shall use. Part (1) is the deduction theorem. By part (2), the theorems of $T$ are closed under propositional reasoning, and every arithmetical theory proves all theorems of~$\Sb$. Part (3) says that $\Sb$ proves all true $\exists\Sigma^b_1$ sentences, and that this fact can be formalized in~$\Sb$, for single sentences as well as for all instances $A(\bar x)$ of a formula that is $\Delta^b_1$ in~$\Sb$. Part (4) is a formalized version of L\"ob's theorem~\cite{Loeb}. For $\varphi=\bot$ it yields G\"odel's second incompleteness theorem.

\begin{proposition}\label{prop:basic}
	Let $T$ be a theory.
	\begin{enumerate}
		\item $\Sb$ proves for all $\Lang_T$-sentences $\varphi$ and $s$ that $T+\varphi$ proves $s$ if and only if $T$ proves $\varphi\to s$.
		\item $\Sb$ proves for all $\Lang_T$-sentences $s$ and $t$ that $\Box_T(s\to t)$ and $\Box_T\,s$ imply $\Box_T\,t$. The same holds for every other fixed inference of propositional logic, for example the inference from $s\to t$ and $t\to u$ to $s\to u$. If $T$ is an arithmetical theory, then $\Sb$ proves that all theorems of $\Sb$ are theorems of~$T$.
		\item Let $\sigma$ be an $\exists\Sigma^b_1$ sentence. If $\sigma$ is true, then $\Sb$ proves~$\sigma$. Moreover, $\Sb$ proves $\sigma\to\Box_{\Sb}\,\sigma$. If $A(x)$ is a formula that is $\Delta^b_1$ in $\Sb$ and has no free variable besides~$x$, then $\Sb$ proves $\forall x\,(A(x)\to\Box_{\Sb}\,A(\bar x))$. The same holds for formulas with several free variables.
		\item If $T$ is an arithmetical theory, then $\Sb$ proves $\Box_T(\Box_T\,\varphi\to\varphi)\to\Box_T\,\varphi$ for every $\Lang_T$-sentence~$\varphi$.
	\end{enumerate}
\end{proposition}

\begin{proof}
	We first show that $\Sb$ proves every true sentence that is $\Delta^b_1$ in~$\Sb$, and that it therefore proves $\Box_T\,\varphi$ for every theorem $\varphi$ of~$T$. Both facts will be used throughout. Let $B(x)$ be a $\Sigma^b_1$ formula with no free variable besides~$x$. By Buss's formalized completeness theorem, $\Sb$ proves $\forall x\,(B(x)\to\Box_{\Sb}\,B(\bar x))$; see \cite[p.~117]{BussHandbook}, and \cite[Theorem~2.5]{JMV} for arithmetical theories with an arbitrary axiom formula as in Definition~\ref{def:theory}, in particular for our finite list of axioms of~$\Sb$. Moreover, $\Sb$ is \emph{sound}, that is, all its theorems are true in the standard model~$\mathbb N$; see \cite[p.~120]{BussHandbook}. Hence $\Sb$ proves every true $\Sigma^b_1$ sentence~$B$. Indeed, $\Sb$ proves $B\to\Box_{\Sb}\,B$, and therefore this implication is true. Since $B$ is true, $\Box_{\Sb}\,B$ is also true, that is, $\Sb$ proves~$B$. The same holds for every true sentence $D$ that is $\Delta^b_1$ in~$\Sb$, because $\Sb$ proves that $D$ is equivalent to a $\Sigma^b_1$ sentence, which is then also true. Now suppose that $T$ proves a sentence $\varphi$, and let $w$ be a proof. The sentence which says that $w$ is a proof of $\varphi$ in~$T$ is true, and it is $\Delta^b_1$ in~$\Sb$, because $\Prf_T$ is. Hence $\Sb$ proves it, and therefore $\Sb$ also proves that there is a proof of $\varphi$ in~$T$. This shows that
	\begin{equation}\label{eq:reflect}
		\text{if }T\proves\varphi,\text{ then }\Sb\proves\Box_T\,\varphi .
	\end{equation}
	
	(1) If we add the lines $\varphi$ and $s$ to a proof of $\varphi\to s$ in~$T$, then we obtain a proof of $s$ in $T+\varphi$. Conversely, let $w$ be a proof of $s$ in $T+\varphi$ with the lines $\chi_1,\dots,\chi_k$, so that $\chi_k$ is~$s$. We replace every line $\chi_i$ by a block $d_i$ of lines that ends with $\varphi\to\chi_i$. It is defined by the first of the following cases that applies. If $\chi_i$ is $\varphi$, then $d_i$ is a derivation of the tautology $\varphi\to\varphi$. If $\chi_i$ is an axiom of $T$ or a logical axiom, then $d_i$ consists of $\chi_i$ and a derivation of $\varphi\to\chi_i$ from it. If $\chi_i$ follows by modus ponens from $\chi_j$ and $\chi_j\to\chi_i$, then two earlier blocks end with $\varphi\to\chi_j$ and $\varphi\to(\chi_j\to\chi_i)$, and $d_i$ derives $\varphi\to\chi_i$ from these two lines. Finally, let $\chi_i$ be $\exists y\,\alpha\to\psi$, inferred from $\alpha\to\psi$ by the quantifier rule. Then an earlier block ends with $\varphi\to(\alpha\to\psi)$, and from this line $d_i$ derives, one after the other,
	\[
	\alpha\to(\varphi\to\psi),\qquad \exists y\,\alpha\to(\varphi\to\psi),\qquad \varphi\to(\exists y\,\alpha\to\psi).
	\]
	The second formula follows by the quantifier rule, because $y$ is not free in $\psi$, and $\varphi$ is a sentence. The other steps in the four cases only use modus ponens and instances of four tautologies. For each of them we fix a derivation, which is included in the blocks.
	
	Let $f(w,\varphi)$ be the sequence $d_1,\dots,d_k$. Every line in it is an axiom of~$T$, a logical axiom, or follows from earlier lines, and the last line is $\varphi\to s$. Hence $f(w,\varphi)$ is a proof of $\varphi\to s$ in~$T$.
	
	It remains to show that this can be carried out in~$\Sb$. The function $f$ is feasible, because we can check in polynomial time which case applies to a line, and because every block has a bounded number of lines, whose lengths are at most proportional to the lengths of $w$ and~$\varphi$. We now argue in~$\Sb$. Let $P(i)$ be the statement that every line in the first $i$ blocks of $f(w,\varphi)$ is an axiom of~$T$, a logical axiom, or follows from earlier lines. If $i>k$, then this refers to all $k$ blocks. Like $\Prf_T$, the formula $P(i)$ is $\Delta^b_1$ in~$\Sb$, so that length induction~(S3) can be applied to it. Clearly $P(0)$ holds. Suppose that $P(i)$ holds. If $i<k$, then the lines of the block $d_{i+1}$ are axioms or follow from earlier lines, as we have shown above, and hence $P(i+1)$ holds. If $i\ge k$, then $P(i+1)$ says the same as~$P(i)$. By (S3) we obtain $P(|w|)$. Since $w$ has $k$ lines, we have $k\le|w|$, and hence $P(|w|)$ says that all lines of $f(w,\varphi)$ are correct. So $f(w,\varphi)$ is a proof of $\varphi\to s$ in~$T$.
	
	(2) For the first statement we write a proof of $s\to t$ and a proof of $s$ one after the other and add the line~$t$, which follows by modus ponens. Any other propositional inference corresponds to a tautology, in the example to $(s\to t)\to((t\to u)\to(s\to u))$. We add a derivation of this tautology and apply modus ponens. For the last statement let $T$ be an arithmetical theory, and let $\sigma_1,\dots,\sigma_m$ be the finitely many axioms of~$\Sb$. By definition, $T$ proves each of them, and by \eqref{eq:reflect}, $\Sb$ proves that they are provable in~$T$. We now argue in~$\Sb$. Let $p_1,\dots,p_m$ be proofs of $\sigma_1,\dots,\sigma_m$ in~$T$. If a proof in $\Sb$ is given, then we replace every line that is an axiom $\sigma_i$ of $\Sb$ by the proof~$p_i$, and we obtain a proof in~$T$.
	
	(3) We first prove the statement about the formula $A(x)$. By definition there is a $\Sigma^b_1$ formula $A'(x)$ such that $\Sb$ proves $\forall x\,(A(x)\leftrightarrow A'(x))$. By \eqref{eq:reflect}, $\Sb$ also proves that this sentence is provable in~$\Sb$. We now argue in~$\Sb$. Suppose that $A(x)$ holds. Then $A'(x)$ holds, and by Buss's formalized completeness theorem $A'(\bar x)$ is provable in~$\Sb$. Since the equivalence of $A$ and $A'$ is provable in~$\Sb$, so is $A(\bar x)$. For several variables we apply this to a number $z$ that codes the tuple of their values. Here we also use that $\Sb$ proves that the components of~$\bar z$ are the given values; such a proof goes through $z$ digit by digit.
	
	Now let $\sigma$ be an $\exists\Sigma^b_1$ sentence. By definition there is a formula $D(w)$ that is $\Delta^b_1$ in $\Sb$ such that $\Sb$ proves $\sigma\leftrightarrow\exists w\,D(w)$. We argue in~$\Sb$. Suppose that $\sigma$ holds. Then there is a $w$ with $D(w)$, and $D(\bar w)$ is provable in~$\Sb$, as we have just shown for the formula~$A$. Hence $\exists w\,D(w)$ is provable in~$\Sb$, and by \eqref{eq:reflect} and (2) so is~$\sigma$. This shows that $\Sb$ proves $\sigma\to\Box_{\Sb}\,\sigma$. Since $\Sb$ is sound, this implication is true. So if $\sigma$ is true, then $\Box_{\Sb}\,\sigma$ is also true, that is, $\Sb$ proves~$\sigma$.
	
	(4) We write $\Box$ for~$\Box_T$. As usual, the proof uses a sentence $\lambda$ that says about itself: ``if I am provable in~$T$, then~$\varphi$''. By the diagonal lemma \cite[\S2.2.1]{BussHandbook} there is such a sentence, that is, an $\Lang_T$-sentence $\lambda$ such that $T$ proves $\lambda\leftrightarrow(\Box\lambda\to\varphi)$. By \eqref{eq:reflect}, $\Sb$ proves
	\begin{equation}\label{eq:loeb}
		\Box\bigl(\lambda\leftrightarrow(\Box\lambda\to\varphi)\bigr).
	\end{equation}
	
	\emph{Step 1: $\Sb$ proves $\Box\lambda\to\Box\varphi$.} We argue in $\Sb$ and suppose that $\Box\lambda$. By \eqref{eq:loeb} and (2) we obtain $\Box(\Box\lambda\to\varphi)$. On the other hand, $\Box\lambda$ is an $\exists\Sigma^b_1$ sentence, and we have assumed that it holds. Hence we have $\Box_{\Sb}\Box\lambda$ by~(3), and by (2) we obtain $\Box\Box\lambda$. From $\Box(\Box\lambda\to\varphi)$ and $\Box\Box\lambda$ we obtain $\Box\varphi$ by~(2).
	
	\emph{Step 2: $\Sb$ proves $\Box(\Box\varphi\to\varphi)\to\Box\varphi$.} Since $T$ proves all theorems of $\Sb$, it follows from Step~1 that $T$ proves $\Box\lambda\to\Box\varphi$. By \eqref{eq:reflect}, $\Sb$ proves $\Box(\Box\lambda\to\Box\varphi)$. We now argue in $\Sb$ and suppose that $\Box(\Box\varphi\to\varphi)$. By (2) we obtain $\Box(\Box\lambda\to\varphi)$. By \eqref{eq:loeb} and (2) we obtain $\Box\lambda$, and by Step~1 this implies~$\Box\varphi$.
\end{proof}

The proposition has the following consequence. $\Sb$ proves for all $\Lang_T$-sentences $\varphi$ and $\varphi'$: if $T$ proves $\varphi\leftrightarrow\varphi'$, then $T+\varphi$ and $T+\varphi'$ have the same theorems. Indeed, by~(2) $T$ then proves $\varphi\to s$ if and only if it proves $\varphi'\to s$, and the claim follows from~(1). If $\varphi\leftrightarrow\varphi'$ is in fact a theorem of $T$, then $\Sb$ proves the assumption by~\eqref{eq:reflect}, and hence also the conclusion.

\subsection{Interpretations}\label{ssec:int}

We now define translations and interpretations. Besides a formula $R_j$ for every relation symbol~$R$, a translation $j$ contains a formula $\delta_j(x)$, which says which objects we are speaking about. For example, if arithmetic is interpreted in set theory, then $\delta_j(x)$ says that $x$ is a finite ordinal, and ``there is a number~$y$'' is translated by ``there is a finite ordinal~$y$''.

\begin{definition}\label{def:int}
	A \emph{translation} $j$ of a language $\Lang_1$ into a language $\Lang_2$ consists of an $\Lang_2$-formula $\delta_j(x)$, its \emph{domain}, and an $\Lang_2$-formula $R_j(x_1,\dots,x_n)$ for each $n$-ary relation symbol $R$ of $\Lang_1$, including equality. These formulas have no free variables besides the displayed ones. The translation $\varphi^j$ of an $\Lang_1$-formula $\varphi$ is defined by recursion: $R(\vec y)^j$ is $R_j(\vec y)$, the translation commutes with $\neg$ and $\land$, and $(\exists y\,\varphi)^j$ is $\exists y\,(\delta_j(y)\land\varphi^j)$. Whenever it is necessary to avoid clashes, bound variables are renamed.
	
	Let $Q$ and $V$ be theories. We say that $j$ is an \emph{interpretation} of $V$ in $Q$ if $Q$ proves the translations of all theorems of~$V$, and that $Q$ \emph{interprets} $V$ if such a translation exists. This is expressed by the $\Lang$-sentence
	\begin{equation}\label{eq:int}
		\Int(Q,V)\ :\Longleftrightarrow\ \exists j\,\forall s\,\bigl(\Box_V\,s\to\Box_Q\,s^j\bigr),
	\end{equation}
	where $j$ ranges over translations of $\Lang_V$ into $\Lang_Q$ and $s$ over $\Lang_V$-sentences.
\end{definition}

The sentence $\Int(Q,V)$ can be expressed in the language $\Lang$, because a translation is a finite object and $s^j$ is computed from $j$ and $s$ by a feasible function. The objects of $V$ are represented by single objects of~$Q$, and not by pairs or longer tuples, and the formulas $\delta_j$ and $R_j$ contain no additional free variables. Such interpretations are called one-dimensional interpretations without parameters; see \cite[p.~86]{VisserFormalization} and \cite[\S2]{GJ-series}. The equality symbol is treated like the other relation symbols, so that it need not be translated by equality.

In \eqref{eq:int} we refer to all theorems of $V$, and not only to its axioms, as in \cite[\S5.5]{VisserIL} and~\cite{JMV}. This matters because we argue in the weak theory~$\Sb$. With \eqref{eq:int} it is easy to prove in $\Sb$ that interpretations can be composed; see Lemma~\ref{lem:int}(2). With the definition by means of axioms, $\Sb$ does not prove this in general; see \cite[\S2.3]{JMV}. For sufficiently strong theories the choice makes no difference; see Remark~\ref{rem:variants}(a).

The following lemma contains the basic facts about interpretations. They can be composed~(2) and defined by cases~(3), and they transfer consistency~(4). These facts are well known, and the translations in the proof are the usual ones; see \cite[\S2.2]{VisserIEL}.

\begin{lemma}\label{lem:int}
Let $Q,V,V'$ be theories and $\varphi,\psi$ sentences in the language of $Q$. The following statements are provable in~$\Sb$.
\begin{enumerate}
\item If every theorem of $V$ is a theorem of $Q$, then $Q$ interprets $V$. An inconsistent theory interprets every theory.
\item If $Q$ interprets $V$ and $V$ interprets $V'$, then $Q$ interprets $V'$.
\item If $Q+\varphi$ and $Q+\psi$ interpret $V$, then $Q+(\varphi\lor\psi)$ interprets $V$.
\item If $Q$ interprets $V$ and $V$ is inconsistent, then $Q$ is inconsistent.
\end{enumerate}
\end{lemma}

\begin{proof}
	We argue in~$\Sb$.
	
	(1) Let $\iota$ be the identity translation, which leaves every relation symbol unchanged and has the domain $x=x$. Every sentence $s$ is equivalent to $s^\iota$ in pure logic. In order to prove this, we derive the equivalence $\chi\leftrightarrow\chi^\iota$ for all subformulas $\chi$ of $s$, one after the other, beginning with the atomic ones. Now suppose that every theorem of $V$ is a theorem of~$Q$. Then all symbols of $V$ belong to the language of~$Q$, because they occur in logical theorems of~$V$. If $V$ proves $s$, then $Q$ proves $s$, and hence also~$s^\iota$. So $\iota$ is an interpretation of $V$ in~$Q$. If $Q$ is inconsistent, then $Q$ proves every sentence, and therefore every translation is an interpretation.
	
	(2) Let $j$ be an interpretation of $V$ in $Q$, and $k$ an interpretation of $V'$ in~$V$. If $V'$ proves $s$, then $V$ proves $s^k$, and therefore $Q$ proves $(s^k)^j$. It remains to replace the two translations by a single one, which first applies $k$ and then~$j$. Its objects are the objects in the domain of $j$ that satisfy the translation of~$\delta_k$. Thus let $jk$ be the translation with
	\[
	\delta_{jk}(x)=\delta_j(x)\land(\delta_k(x))^j,\qquad R_{jk}(\vec x)=(R_k(\vec x))^j .
	\]
	 As in (1), we derive the equivalence of $(\chi^k)^j$ and $\chi^{jk}$ for all subformulas $\chi$ of $s$ in pure logic. For atomic formulas the two are equal by definition, and for $\exists y\,\chi$ both say that there is a $y$ with $\delta_j(y)$, $(\delta_k(y))^j$ and the translation of~$\chi$. Hence $Q$ proves $s^{jk}$, and $jk$ is an interpretation of $V'$ in~$Q$.
	
	(3) Let $j$ and $k$ be interpretations of $V$ in $Q+\varphi$ and in $Q+\psi$, respectively. We define a translation $h$ that agrees with $j$ if $\varphi$ holds, and with $k$ otherwise:
	\[
	\delta_h=(\varphi\land\delta_j)\lor(\neg\varphi\land\delta_k),\qquad R_h=(\varphi\land R_j)\lor(\neg\varphi\land R_k).
	\]
	As in (1), we see that $\varphi$ implies $s^h\leftrightarrow s^j$, and that $\neg\varphi$ implies $s^h\leftrightarrow s^k$, for every sentence~$s$. Now let $s$ be a theorem of~$V$. Then $Q+\varphi$ proves $s^j$, and $Q+\psi$ proves~$s^k$. By Proposition~\ref{prop:basic}(1), $Q$ proves $\varphi\to s^j$ and $\psi\to s^k$. We now argue in $Q+(\varphi\lor\psi)$. If $\varphi$ holds, then we have $s^j$, and hence~$s^h$. If $\varphi$ does not hold, then $\psi$ holds. In this case we have $s^k$, and hence again~$s^h$. So $Q+(\varphi\lor\psi)$ proves~$s^h$.
	
	(4) Let $j$ be an interpretation of $V$ in~$Q$. The sentence $\neg\bot$ is a theorem of~$V$, and hence $Q$ proves its translation, which is $\neg(\bot^j)$. If $V$ is inconsistent, then $V$ proves $\bot$, and $Q$ also proves~$\bot^j$. Hence $Q$ is inconsistent.
\end{proof}

\subsection{Finitely axiomatized theories}\label{ssec:packets}

We now come to the packets from the introduction. Let $V$ be a finite set of sentences. We show that $Q$ interprets $V$ if there is a translation $j$ such that $Q$ proves the translations of the axioms of $V$ and of a few logical theorems. The latter are needed because the domain of a translation could be empty, and because the formula that translates equality need not behave like equality.

\begin{definition}\label{def:packet}
	Let $V$ be a finite set of sentences in a language $\Lang_V$, and let $V^+$ consist of the elements of $V$, the equality axioms for $\Lang_V$, and the sentence $\exists x\;x=x$. A \emph{packet} for $V$ in a theory $Q$ is a sequence that consists of a translation $j$ of $\Lang_V$ into $\Lang_Q$ and, for each $\sigma\in V^+$, a proof of $\sigma^j$ in~$Q$.
\end{definition}

The statement ``$q$ is a packet for $V$ in $Q$'' is $\Delta^b_1$ in~$\Sb$, because it only says that finitely many proofs are correct, and $\Prf_Q$ is $\Delta^b_1$ in~$\Sb$. In essence, a packet is just a translation $j$ packaged together with the finitely many $Q$-proofs that certify that $j$ actually works.

\begin{lemma}\label{lem:packet}
	Let $V$ be a finite set of sentences and $Q$ a theory. Then $\Sb$ proves the following equivalence: $Q$ interprets $V$ if and only if there is a packet for $V$ in~$Q$. In particular, $\Int(Q,V)$ is an $\exists\Sigma^b_1$ sentence, and $\Sb$ proves $\Int(Q,V)\to\Box_{\Sb}\Int(Q,V)$.
\end{lemma}

\begin{proof}
	For the equivalence we argue in~$\Sb$.
	
	\emph{If $Q$ interprets $V$, then there is a packet.} Let $j$ be an interpretation of $V$ in~$Q$. The finitely many elements $\sigma$ of $V^+$ are theorems of~$V$. Hence $Q$ proves all sentences $\sigma^j$, and $j$ together with proofs of these sentences is a packet.
	
	\emph{If there is a packet, then $Q$ interprets $V$.} Let a packet with the translation $j$ be given. We show that $j$ is an interpretation. Thus let a proof of a sentence $s$ in $V$ be given. We have to find a proof of $s^j$ in~$Q$. Let $z_1,\dots,z_n$ be the variables that occur in the given proof, and let
	\[
	D\ =\ \delta_j(z_1)\land\dots\land\delta_j(z_n) .
	\]
	Thus $D$ says that all variables refer to objects in the domain of~$j$. Under this assumption the given proof can be translated line by line: we derive $D\to\varphi^j$ in $Q$ for all lines $\varphi$, one after the other.
	\begin{itemize}
		\item If $\varphi$ is an axiom of $V$ or an equality axiom, then $\varphi\in V^+$, and the packet contains a proof of~$\varphi^j$.
		\item If $\varphi$ is a propositional axiom, then $\varphi^j$ is an instance of the same scheme.
		\item If $\varphi$ is the axiom $\psi(z)\to\exists y\,\psi(y)$, then $\varphi^j$ is $\psi^j(z)\to\exists y\,(\delta_j(y)\land\psi^j(y))$. This follows from~$\delta_j(z)$, which is contained in~$D$. If $y$ is not free in $\psi$, then $z$ need not occur in $\varphi$, and we use $\delta_j(y)$ instead.
		\item If $\varphi$ follows from $\psi$ and $\psi\to\varphi$ by modus ponens, then $D\to\varphi^j$ follows from $D\to\psi^j$ and $D\to(\psi^j\to\varphi^j)$.
		\item Let $\varphi$ be $\exists y\,\alpha\to\psi$, inferred from $\alpha\to\psi$ by the quantifier rule. Let $D'$ be the conjunction $D$ without~$\delta_j(y)$. From $D\to(\alpha^j\to\psi^j)$ we obtain $\delta_j(y)\land\alpha^j\to(D'\to\psi^j)$. Since $y$ is not free in $D'$ and $\psi^j$, the quantifier rule yields $\exists y\,(\delta_j(y)\land\alpha^j)\to(D'\to\psi^j)$. The premise of this formula is $(\exists y\,\alpha)^j$, and hence $D\to\varphi^j$ follows.
	\end{itemize}
	For the last line we obtain $D\to s^j$. It remains to remove the assumption~$D$. Since $s^j$ is a sentence, we can apply the quantifier rule to the variables $z_1,\dots,z_n$, one after the other, and replace every $\delta_j(z_i)$ by $\exists z_i\,\delta_j(z_i)$. These sentences follow from the translation of $\exists x\,x=x$, that is, from $\exists x\,\bigl(\delta_j(x)\land{=_j}(x,x)\bigr)$, which is proved in the packet. Hence $Q$ proves~$s^j$.
	
	The number $n$ is at most the length of the given proof. Hence the lengths of all derivations are bounded by a polynomial in the lengths of the given proof and of the packet, and the construction can be carried out in $\Sb$ as described in Section~\ref{ssec:base}.
	
	\emph{The last statement.} The sentence ``there is a packet for $V$ in $Q$'' is an $\exists\Sigma^b_1$ sentence. By the first part, $\Int(Q,V)$ is equivalent to it in~$\Sb$. Hence $\Int(Q,V)$ is also an $\exists\Sigma^b_1$ sentence, and $\Sb$ proves $\Int(Q,V)\to\Box_{\Sb}\Int(Q,V)$ by Proposition~\ref{prop:basic}(3).
\end{proof}

It follows that the principle $P$ is valid for all arithmetical theories $T$ that are given by a finite list of axioms. Indeed, if $\varphi$ and $\psi$ are $\Lang_T$-sentences, then $T+\psi$ is also given by a finite list. By the lemma and Proposition~\ref{prop:basic}(2), $\Sb$ proves $\Int(T+\varphi,T+\psi)\to\Box_T\Int(T+\varphi,T+\psi)$, and hence so does~$T$.

\subsection{From consistency to interpretations}\label{ssec:henkin}

The last fact that we need is a formalized version of the completeness theorem, which says that every consistent theory has a model.

\begin{lemma}[Interpretation existence]\label{lem:henkin}
	$\Sb$ proves $\Int(\Sb+\Con(Q),Q)$ for every theory~$Q$.
\end{lemma}

Versions of this lemma are well known; see \cite[Theorem~3]{Joosten} and \cite[Theorem~3.1]{VisserIEL}. Since they are not stated in the form that we need, we give a direct proof.

The idea is due to Henkin. We extend $\Lang_Q$ by new constants $c_0,c_1,\dots$ and construct a maximal consistent set of sentences in the extended language. Going through all such sentences, we accept $A$ if it does not contradict $Q$ and the sentences accepted before, and otherwise we accept~$\neg A$. Whenever we accept a sentence $\exists y\,B(y)$, we also accept $B(c)$ for a constant $c$ that has not been used before. Since $Q$ is consistent, the accepted sentences never contradict~$Q$, and therefore all theorems of $Q$ are accepted. We now take the constants as the domain and define the relations, including equality, by the accepted atomic sentences. Thus two constants count as the same object if the sentence saying that they are equal is accepted. This yields a model in which, by induction on the structure of the sentence, a sentence is true if and only if it is accepted. Hence it is a model of~$Q$, and the formulas that define it form an interpretation of~$Q$.

Let $U=\Sb+\Con(Q)$. If we argue in $U$, one step is a problem, namely that the construction can be continued through all sentences. In $U$ we can show that every single step is possible, but the induction of $\Sb$ is too weak to conclude that $n$ steps are possible for all~$n$. We therefore build the model only from the constants $c_i$ with $i\in J$ and the sentences with codes in~$J$, where $J$ is a set of numbers up to which the construction succeeds.

This is sufficient, and $U$ need not prove that $J$ contains all numbers. We have to show in $\Sb$ that $U$ proves the translation of every theorem $s$ of~$Q$. For a given $s$, $U$ only has to prove that $J$ contains the code of this one sentence. No induction is needed for this, because the code can be reached from $0$ by doubling and adding~$1$, with one step for every binary digit, and $J$ will be closed under these operations.

\begin{proof}
	Let $U=\Sb+\Con(Q)$. We have to find a translation $\eta$ such that $\Sb$ proves: if $s$ is a theorem of~$Q$, then $U$ proves~$s^\eta$. In the first part of the proof we argue in~$U$. We define the set $\Gamma$ of accepted sentences and the translation~$\eta$, and we show that acceptance follows the same rules as truth. The results of this part are finitely many theorems of $U$ that do not depend on~$s$. By \eqref{eq:reflect}, $\Sb$ proves that they are provable in~$U$. In the second part we argue in~$\Sb$. For a given theorem $s$ of $Q$ we use these results to construct a proof of $s^\eta$ in~$U$.
	
	\emph{Consistent sets.} We add the constants $c_0,c_1,\dots$ to the language of~$Q$. In this part of the proof, sentences and proofs in $Q$ may contain these constants, and $\varphi(c_i)\to\exists y\,\varphi(y)$ is also a logical axiom. No new $\Lang_Q$-sentences become provable in this way, because the constants in a proof can be replaced by new variables. Let $\Delta$ be a finite set of sentences. We say that $\Delta$ \emph{implies} $A$ if $Q$ proves $\bigwedge\Delta\to A$, and that $\Delta$ is \emph{consistent} if it does not imply~$\bot$. Every consistent set $\Delta$ has the following properties.
	\begin{enumerate}[label=\textup{(\alph*)}]
		\item For every sentence $A$, at least one of the sets $\Delta\cup\{A\}$ and $\Delta\cup\{\neg A\}$ is consistent.
		\item If $\Delta$ implies $\exists y\,B(y)$ and the constant $c$ does not occur in $\Delta$ and $B$, then $\Delta\cup\{B(c)\}$ is consistent.
	\end{enumerate}
	Property (a) holds, because otherwise $\Delta$ would imply both $\neg A$ and~$A$. For (b), suppose that $\Delta\cup\{B(c)\}$ is not consistent. Then $Q$ proves $B(c)\to\neg\bigwedge\Delta$. We replace $c$ by a new variable $z$ in this proof and apply the quantifier rule. This yields $\exists z\,B(z)\to\neg\bigwedge\Delta$. Since $\Delta$ implies $\exists y\,B(y)$, it follows that $\Delta$ is not consistent, a contradiction.
	
	\emph{Runs.} We identify sentences with their codes, and decide them in this order. A \emph{run} of length $n$ records the first $n$ steps of the construction. It is a sequence $\Gamma_0,\dots,\Gamma_n$ of finite consistent sets of sentences with $\Gamma_0=\varnothing$ such that the following holds for all $a<n$.
	\begin{itemize}
		\item If $a$ is a sentence $A$ and $\Gamma_a\cup\{A\}$ is consistent, then $\Gamma_{a+1}=\Gamma_a\cup\{A\}$. If moreover $A$ has the form $\exists y\,B(y)$, then $\Gamma_{a+1}=\Gamma_a\cup\{A,B(c_a)\}$ instead.
		\item If $a$ is a sentence $A$ and $\Gamma_a\cup\{A\}$ is not consistent, then $\Gamma_{a+1}=\Gamma_a\cup\{\neg A\}$.
		\item If $a$ is not a sentence, then $\Gamma_{a+1}=\Gamma_a$.
	\end{itemize}
	
	There is at most one run of length~$n$, because $\Gamma_a$ determines $\Gamma_{a+1}$. In order to prove this in $U$, let two runs of length $n$ be given. The statement that they agree up to the index $a$ can be checked in polynomial time. It holds for $a=0$, and if it holds for $a$, then it holds for $a+1$. A run of length $n$ has more than $n$ members, and hence at least $n$ binary digits. Therefore length induction (S3) reaches the index $n$, and the two runs are equal. In the same way we see that $\Gamma_a\subseteq\Gamma_b$ for $a\le b\le n$, and that the elements of $\Gamma_n$ are sentences with codes below $n$, negations of such sentences, and witnesses $B(c_a)$ with $a<n$. Since an initial part of a run is also a run, we can speak of \emph{the} set~$\Gamma_n$ whenever there is a run of length~$n$.

	Every run can be extended by one step. We do not need an algorithm that decides which of the cases holds, but we have to show that the set $\Gamma_{n+1}$ that is defined in this way from $\Gamma_n$ is consistent. This follows from (a) and~(b), if the constant $c_n$ is new. We use a coding in which the index of a constant is smaller than the code of every sentence that contains it. By the description of the elements of $\Gamma_n$, the constant $c_n$ does not occur in $\Gamma_n$ or in the sentence~$n$.
	
	\emph{How far the construction goes.} Let $I$ be the set of all $n$ for which there is a run of length~$n$. We have $0\in I$, because $\varnothing$ is consistent by $\Con(Q)$. As we have just seen, $I$ contains with $n$ also $n+1$ and all numbers below~$n$. However, we cannot conclude that $I$ contains all numbers. Length induction is only available for $\Sigma^b_1$ formulas, whereas the consistency of a set is a statement about all proofs.
	
	The set $I$ itself is not suitable for the model. In order to evaluate a sentence $\exists y\,B(y)$ in the model, we have to consider the sentences $B(c_i)$ for all elements~$i$. Even if $I$ contains $i$ and the code of $\exists y\,B(y)$, it need not contain the code of $B(c_i)$, which may be larger. However, this code is bounded by a term that is built from the two given numbers by means of $+$, $\cdot$ and~$\#$. We therefore look for a subset $J$ of $I$ that is closed under these operations. It is obtained by a method of Solovay; see \cite[p.~72]{Joosten}. Let
	\begin{gather*}
		I_1=\{x:y+x\in I\text{ for all }y\in I\},\qquad I_2=\{x:y\cdot x\in I_1\text{ for all }y\in I_1\},\\
		J=\{x:y\mathbin{\#}x\in I_2\text{ for all }y\in I_2\}.
	\end{gather*}
	It is easy to check that $0,1\in J\subseteq I_2\subseteq I_1\subseteq I$, and that each of these sets is closed downwards, that is, it contains with a number also all smaller ones. In every step we gain closure under one more operation. For example, $I_1$ is closed under~$+$. Indeed, if $x,z\in I_1$ and $y\in I$, then $y+x\in I$, and hence $(y+x)+z\in I$. In the same way we see that $I_2$ is closed under $+$ and $\cdot$, and that $J$ is closed under $+$, $\cdot$ and~$\#$. For $+$ and $\cdot$ we use that $y\mathbin{\#}(x+z)$ and $y\mathbin{\#}(x\cdot z)$ are at most $(y\mathbin{\#}x)\cdot(y\mathbin{\#}z)$, and for $\#$ that $y\mathbin{\#}(x\mathbin{\#}z)\le((y\mathbin{\#}x)\mathbin{\#}z)\cdot(y\mathbin{\#}1)$.
	
	We shall use $J$ in two ways: the elements of the model are the constants $c_i$ with $i\in J$, and we only work with formulas and sentences whose codes belong to~$J$. These choices fit together. Indeed, let $i\in J$, and let $B(y)$ be a formula in which at most $y$ is free and whose code belongs to~$J$. If we substitute $c_i$ for $y$ in $B(y)$, we obtain the sentence~$B(c_i)$. Its code $b$ is bounded by a term that is built from $i$ and the code of $B(y)$ by means of $+$, $\cdot$ and~$\#$. Since $J$ is closed under these operations and closed downwards, we have $b\in J$. Hence $b+1\in J\subseteq I$, which means that there is a run of length $b+1$. So the construction reaches the sentence $B(c_i)$ and decides it at step~$b$.
	
	\emph{The accepted sentences.} Let
	\[
	\Gamma=J\cap\bigcup_{m\in J}\Gamma_m .
	\]
	Thus $\Gamma$ consists of the sentences in $J$ that are accepted at some stage $m\in J$. In order to see whether a sentence belongs to $\Gamma$, it is sufficient to consider a single stage. Indeed, let $A$ be a sentence whose code $a$ belongs to $J$, and fix a number $n\in J$ with $n>a$. Then
	\begin{equation}\label{eq:accepted}
		A\in\Gamma\iff A\in\Gamma_n\iff\Gamma_n\text{ implies }A .
	\end{equation}
	If $A\in\Gamma_n$, then the other two statements clearly hold. Now let $A\notin\Gamma_n$. The sentence $A$ was decided at step~$a$, and this decision is contained in $\Gamma_{a+1}$ and hence in~$\Gamma_n$. Therefore $\neg A\in\Gamma_n$. Since $\Gamma_n$ is consistent, it does not imply~$A$. Moreover, $A$ does not belong to $\Gamma_m$ for any $m\in J$, because otherwise the larger one of the sets $\Gamma_m$ and $\Gamma_n$ would contain both $A$ and~$\neg A$. Hence $A\notin\Gamma$.

	If finitely many sentences in $J$ are given, then \eqref{eq:accepted} holds for all of them with the same $n$, if $n\in J$ is greater than all their codes. Hence the following holds for all sentences in~$J$.
	\begin{enumerate}[label=\textup{(\alph*)},resume]
		\item If $Q$ proves $A$, then $A\in\Gamma$.
		\item $\neg A\in\Gamma$ if and only if $A\notin\Gamma$, and $A\land B\in\Gamma$ if and only if $A\in\Gamma$ and $B\in\Gamma$.
		\item $\exists y\,B(y)\in\Gamma$ if and only if $B(c_i)\in\Gamma$ for some $i\in J$.
	\end{enumerate}
	Note that in (c) only the code of $A$ has to belong to $J$, but not the code of its proof. For (e), let $a$ be the sentence $\exists y\,B(y)$. If $a\in\Gamma$, then it was accepted at step~$a$, because otherwise $\neg a\in\Gamma_{a+1}$, in contradiction to~\eqref{eq:accepted}. Hence $B(c_a)\in\Gamma_{a+1}$. Since $a$ and $B(c_a)$ belong to $J$, we have $B(c_a)\in\Gamma$. The converse holds because $Q$ proves $B(c_i)\to\exists y\,B(y)$.
	
	\emph{The interpretation.} We now define a translation $\eta$ of $\Lang_Q$ into $\Lang$, which will be the required interpretation. Recall what we need: a formula for the domain and a formula for every relation symbol of $\Lang_Q$, such that $U$ proves the translation of every theorem of~$Q$. We read off these formulas from~$\Gamma$. The elements of the model are the constants $c_i$ with $i\in J$, and we represent $c_i$ by its index~$i$. So the domain $\delta_\eta(x)$ is the formula $x\in J$. A relation holds between constants if the corresponding atomic sentence is accepted:
	\[
	R_\eta(x_1,\dots,x_k)\ :\Longleftrightarrow\ R(c_{x_1},\dots,c_{x_k})\in\Gamma ,
	\]
	for every relation symbol $R$ of $\Lang_Q$, including equality. 
	
	By (c), the theorems of $Q$ belong to~$\Gamma$ if their codes are in~$J$. Hence it is sufficient to show that a sentence is true in this model if and only if it belongs to~$\Gamma$. For atomic sentences this is the definition of the model. For other sentences we have to go through their subformulas, and these may contain free variables. 
	
	A formula with free variables is true or false only after we have chosen values for these variables. An \emph{assignment} $e$ is a finite list that gives a value $e(v)$ to each variable $v$ in the list, and we put $e(v)=0$ for all other variables. For a formula $B$ let $B[e]$ be the sentence that we obtain from $B$ if we replace every free variable $v$ by the constant with the index~$e(v)$. In order to evaluate a quantifier $\exists v$, we have to change the value of~$v$. Let $e[v:=i]$ be the assignment that gives the value $i$ to $v$ and agrees with $e$ otherwise.
	
	If the codes of $B$ and $e$, the variable $v$ and the number $i$ belong to $J$, then so do the codes of $B[e]$ and $e[v:=i]$, by the closure properties of~$J$. We can therefore apply (d) and (e) to the sentences $B[e]$, and we obtain for all formulas and assignments in~$J$:
	\begin{equation}\label{eq:sat}
		\begin{aligned}
			(\neg B)[e]\in\Gamma&\iff B[e]\notin\Gamma,\\
			(B\land C)[e]\in\Gamma&\iff B[e]\in\Gamma\text{ and }C[e]\in\Gamma,\\
			(\exists v\,C)[e]\in\Gamma&\iff C[e[v:=i]]\in\Gamma\text{ for some }i\in J .
		\end{aligned}
	\end{equation}
	The third line says that $\exists v\,C$ is accepted if and only if $C$ is accepted for some value $i$ of~$v$. Thus acceptance follows the same rules for $\neg$, $\land$ and $\exists$ as truth in the model. It remains to conclude that the two notions agree.
	
	\emph{Second part: construction of proofs in $U$.} From now on we argue in~$\Sb$. Let $B$ be an $\Lang_Q$-formula. We construct a proof in $U$ of the statement that $B\in J$ and that for all assignments $e\in J$
	\begin{equation}\label{eq:henkin}
		B^\eta(e)\iff B[e]\in\Gamma ,
	\end{equation}
	where $B^\eta(e)$ results from $B^\eta$ if we substitute $e(v)$ for every free variable~$v$. The numeral of the code of $B$ is built from $0$ by doubling and adding~$1$, and in $U$ we can prove for each of these numbers in turn that it belongs to~$J$. The equivalence is proved for all subformulas of $B$, one after the other. For atomic formulas it is the definition of~$\eta$. For negations and conjunctions it follows from~\eqref{eq:sat}, and for $\exists v\,C$ we have
	\begin{align*}
		(\exists v\,C)^\eta(e)&\iff C^\eta(e[v:=i])\text{ for some }i\in J\\
		&\iff C[e[v:=i]]\in\Gamma\text{ for some }i\in J\\
		&\iff(\exists v\,C)[e]\in\Gamma .
	\end{align*}
	The first equivalence holds because $J$ is the domain of~$\eta$ and $e[v:=i]$ differs from $e$ only in the value of~$v$, which is~$i$. The second one is \eqref{eq:henkin} for~$C$, and the third one is contained in~\eqref{eq:sat}.
	
	This construction can be carried out in~$\Sb$. Indeed, the statements \eqref{eq:sat}, the closure properties of~$J$, and the equations $e[v:=i](v)=i$ and $e[v:=i](v')=e(v')$ for $v'\ne v$ are finitely many theorems of $U$ that do not depend on~$B$. Apart from them we only need simple facts about particular codes, for example that one formula is the conjunction of two others, or that two variables are different. These facts are $\Delta^b_1$ in~$\Sb$. By Proposition~\ref{prop:basic}(3), $\Sb$ proves that they are provable in~$\Sb$ if they are true, and by (S4) such proofs can be computed in polynomial time. The proof for a subformula only uses the results for its immediate subformulas. Since these hold for all assignments $e\in J$, they are proved only once. Hence the whole proof consists of one part for every subformula, and the length of each part is bounded by a polynomial in the length of~$B$. The correctness of these parts is verified by length induction, as in the proof of Proposition~\ref{prop:basic}(1).
	
	\emph{Conclusion.} Now let $w$ be a proof of a sentence $s$ in~$Q$. By Proposition~\ref{prop:basic}(3), applied to the pair of $w$ and $s$, $\Sb$ proves that $w$ is a proof of $s$ in~$Q$. Hence $U$ proves that $s$ is provable in~$Q$. Moreover, $U$ proves that $s\in J$, as we have just shown. By~(c), $U$ proves $s\in\Gamma$, and by~\eqref{eq:henkin} it proves~$s^\eta$. We have thus shown in $\Sb$ that $U$ proves $s^\eta$ for all theorems $s$ of~$Q$, that is, that $\eta$ is an interpretation of $Q$ in~$U$.
\end{proof}

In Section~\ref{sec:denial} we need this lemma for theories $Q+\chi$, where $\chi$ is a variable. If we apply the lemma to each of these theories, we obtain a separate proof in $\Sb$ for every sentence~$\chi$. But we need a single proof for all~$\chi$. It is obtained from the proof of the lemma, because the axioms of $Q+\chi$ are given by the formula $\Ax_Q(u)\lor u=\chi$, in which $\chi$ can be a variable.

\begin{corollary}\label{cor:henkin}
	Let $Q$ be a theory. Then $\Sb$ proves for all $\Lang_Q$-sentences $\chi$ that $\Sb+\Con(Q+\chi)$ interprets $Q+\chi$.
\end{corollary}

\begin{proof}
	We repeat the proof of Lemma~\ref{lem:henkin} with $Q+\chi$ in place of $Q$, where $\chi$ is a variable. The formulas that define $J$ and $\Gamma$ now contain $\chi$ as an additional free variable. The finitely many statements about $J$ and $\Gamma$ that were proved in $U$ become theorems of $\Sb$ of the form ``for all $\chi$, if $Q+\chi$ is consistent, then \dots''. Now we argue in~$\Sb$. Let $\chi$ be given. We insert the numeral of $\chi$ into the formulas and obtain a translation~$\eta$. As in the proof of the lemma, we construct a proof of $s^\eta$ in $\Sb+\Con(Q+\chi)$ for every theorem $s$ of $Q+\chi$. The lengths of these proofs are bounded by a polynomial in the lengths of $\chi$ and of the given proof of~$s$.
\end{proof}

\section{Packet denial}\label{sec:denial}

In this section we prove that packet denial, that is, the formula
\[
A\tri(C\lor\m D)\ \to\ \m{\bigl(\neg(A\tri\m D)\bigr)}\tri C ,
\]
is valid. The expression $C\lor\m D$ stands for the disjunction of the theories $T+C$ and $\Sb+D$. We first make this notion precise. The theorems of the disjunction should be the common theorems of the two theories. However, a theory has to be given by its axioms. We therefore choose suitable axioms and show in Lemma~\ref{lem:disj} that they yield exactly these theorems. It is sufficient to consider disjunctions in which the second theory is finitely axiomatized.

\begin{definition}\label{def:disj}
	Let $Q$ be a theory, $V$ a finite set of sentences in the language of~$Q$, and $\beta$ the conjunction of the elements of~$V$. The \emph{disjunction} $Q\lor V$ is the theory in the language of $Q$ whose axioms are the sentences $\tau\lor\beta$ for all axioms $\tau$ of~$Q$. This is a theory in the sense of Definition~\ref{def:theory}, because $\tau$ can be read off from $\tau\lor\beta$.
\end{definition}

\begin{lemma}\label{lem:disj}
	Let $Q$ and $V$ be as in the definition, and let $V'$ be a theory. The following statements are provable in~$\Sb$.
	\begin{enumerate}
		\item The theorems of $Q\lor V$ are the common theorems of $Q$ and~$V$.
		\item If $Q$ and $V$ interpret $V'$, then $Q\lor V$ interprets~$V'$.
	\end{enumerate}
\end{lemma}

\begin{proof}
	We argue in~$\Sb$. If we add the axiom $\neg\beta$ to $Q\lor V$, then we can prove all axioms of~$Q$, and hence all theorems of~$Q$. If we add~$\beta$, then we can prove all axioms of~$V$, and hence all theorems of~$V$. Here and in similar steps below, the proofs of the axioms can be computed from the given data by a feasible function, and we insert them into a given proof.

	(1) Let $s$ be a theorem of both $Q$ and~$V$. Then $s$ is a theorem of $(Q\lor V)+\neg\beta$ and of $(Q\lor V)+\beta$, and hence of $Q\lor V$ by Proposition~\ref{prop:basic}(1). Conversely, $Q$ and $V$ prove every axiom $\tau\lor\beta$ of $Q\lor V$, because $Q$ proves~$\tau$ and $V$ proves~$\beta$. Hence they prove all theorems of $Q\lor V$.
	
	(2) Suppose that $Q$ and $V$ interpret~$V'$. By the first paragraph and Lemma~\ref{lem:int}, parts (1) and~(2), the theories $(Q\lor V)+\neg\beta$ and $(Q\lor V)+\beta$ also interpret~$V'$. By Lemma~\ref{lem:int}(3), so does $(Q\lor V)+(\neg\beta\lor\beta)$, which has the same theorems as $Q\lor V$.
\end{proof}

We now explain the idea of the proof of packet denial. Suppose that the premise is true, that is, $T+A$ interprets the disjunction of $T+C$ and $\Sb+D$. Let $U$ be the theory $\Sb$ together with the statement that $T+A$ does not interpret $\Sb+D$. We have to show that $U$ interprets $T+C$. For this purpose we look for a theory $T'$ with the following two properties:
\begin{enumerate}[label=\textup{(\roman*)},leftmargin=2.6em]
	\item $T'$ interprets $T+C$;
	\item $U$ proves that $T'$ is consistent.
\end{enumerate}
This is sufficient. By (ii), all theorems of $\Sb+\Con(T')$ are theorems of~$U$. Hence $U$ interprets $T'$ by Lemma~\ref{lem:henkin}, and by (i) and composition it interprets $T+C$.

We now show how to find such a theory. Let $j$ be the interpretation that is given by the premise, and let $\beta$ be the conjunction of the finitely many axioms of $\Sb+D$. By means of~$j$, every model of $T+A$ yields a model of the disjunction, that is, a model of $T+C$ or a model of $\Sb+D$. We want to obtain a model of $T+C$. We therefore exclude the other case by adding the axiom~$\neg\beta^j$, which says that the model given by $j$ is not a model of $\Sb+D$. Thus let $T'$ be the theory $T+A+\neg\beta^j$.

This choice gives property~(i). In every model of~$T'$, the model given by~$j$ is not a model of $\Sb+D$, and therefore it is a model of $T+C$. So if $s$ is a theorem of $T+C$, then its translation $s^j$ is true in all models of~$T'$. By the completeness theorem, $T'$ proves~$s^j$. Hence $j$ is an interpretation of $T+C$ in~$T'$. For property (ii), we first note that $T+A+\beta^j$ interprets $\Sb+D$. Indeed, in every model of $T+A+\beta^j$ the model given by $j$ is a model of $\Sb+D$, and as in (i) it follows that $j$ is such an interpretation. Since $\Sb+D$ has only finitely many axioms, there is a packet for $\Sb+D$ in $T+A+\beta^j$. This is a finite object that $\Sb$ can check. So $\Sb$, and hence also~$U$, proves that $T+A+\beta^j$ interprets $\Sb+D$. We now argue in~$U$. Suppose that $T'$ is inconsistent. Then $T+A$ proves~$\beta^j$, so that $T+A$ and $T+A+\beta^j$ have the same theorems. Hence $T+A$ interprets $\Sb+D$. But $U$ has the axiom that there is no such interpretation. This is a contradiction, and therefore $T'$ is consistent.

So far we have shown that the conclusion of packet denial is true if the premise is true. To do so, we used the theory $T'$ with the properties (i) and~(ii). However, truth is not sufficient. We want to use packet denial to derive formulas of $\IL(T)$, and these are the formulas whose instances are provable in~$T$. Hence the instances of packet denial also have to be provable in~$T$. We therefore repeat the argument in~$\Sb$, which is contained in~$T$. This changes two things. First, we have to replace the arguments about models by arguments about proofs. The second point concerns the translation~$j$. So far, $j$ was a particular translation. Hence $T'=T+A+\neg\beta^j$ was a particular theory, and we could apply Lemma~\ref{lem:henkin} to it. In~$\Sb$, however, the premise only says that \emph{there is} a translation $j$ that interprets the disjunction in $T+A$, and we do not know which one it is. So $j$ is now a variable, and we need the statement of Lemma~\ref{lem:henkin} for all theories $T+A+\neg\beta^j$ at once. This is Corollary~\ref{cor:henkin}, applied to $T+A$ and $\chi=\neg\beta^j$.

In the following theorem, $Q$ is an arbitrary theory in place of $T+A$, the letter $T$ now denotes an arbitrary theory in place of $T+C$, and $V$ is an arbitrary finite set of sentences in place of $\Sb+D$. This generality is needed because other expressions can occur in place of $A$ and~$C$.

\begin{theorem}[Packet denial]\label{thm:denial}
	Let $Q$ and $T$ be theories, and let $V$ be a finite set of sentences in the language of~$T$. Then $\Sb$ proves
	\begin{equation}\label{eq:denial}
		\Int(Q,\,T\lor V)\ \to\ \Int\bigl(\Sb+\neg\Int(Q,V),\;T\bigr).
	\end{equation}
\end{theorem}

\begin{proof}
	We argue in $\Sb$ and assume the premise. Let $j$ be an interpretation of $T\lor V$ in~$Q$, and let $\beta$ be the conjunction of the elements of~$V$. Let $U=\Sb+\neg\Int(Q,V)$ and $T'=Q+\neg\beta^j$. We have to show that $U$ interprets~$T$. As above, it is sufficient to show that
	\begin{enumerate}[label=\textup{(\roman*)},leftmargin=2.6em]
		\item $T'$ interprets $T$;
		\item $U$ proves $\Con(T')$.
	\end{enumerate}

	(i) Let $s$ be a theorem of~$T$. Then $T$ proves $\beta\lor s$, because it proves~$s$, and $V$ proves $\beta\lor s$, because it proves~$\beta$. By Lemma~\ref{lem:disj}(1), $\beta\lor s$ is a theorem of $T\lor V$. By the choice of $j$, $Q$ proves the translation $\beta^j\lor s^j$. Hence $T'$ proves~$s^j$, so that $j$ is an interpretation of $T$ in~$T'$.

	(ii) We first show that $Q+\beta^j$ interprets~$V$. If $s$ is a theorem of~$V$, then $\beta\to s$ is provable in pure logic, and hence it is a theorem of $T\lor V$. By the choice of~$j$, $Q$ proves $\beta^j\to s^j$, and hence $Q+\beta^j$ proves~$s^j$. In particular, this holds for the finitely many elements $s$ of the set $V^+$ from Definition~\ref{def:packet}, and hence there is a packet $p$ for $V$ in $Q+\beta^j$. By Proposition~\ref{prop:basic}(3), applied to $p$ and $\beta^j$, $\Sb$ proves that $p$ is such a packet, and so does~$U$.
	
	It remains to show that $U$ proves the consistency of $Q+\neg\beta^j$. Since $\beta^j$ depends on the variable~$j$, we show more generally that $U$ proves for all sentences~$\chi$: if there is a packet for $V$ in $Q+\chi$, then $Q+\neg\chi$ is consistent. By \eqref{eq:reflect}, $\Sb$ then proves that this is a theorem of~$U$, and for $\chi=\beta^j$ we obtain~(ii). We argue in~$U$. Suppose that there is a packet for $V$ in $Q+\chi$, but that $Q+\neg\chi$ is inconsistent. Then $Q$ proves~$\chi$, so that $Q$ and $Q+\chi$ have the same theorems. Hence there is also a packet for $V$ in~$Q$, and by Lemma~\ref{lem:packet} $Q$ interprets~$V$. This contradicts the axiom $\neg\Int(Q,V)$ of~$U$.

	\emph{Conclusion.} By (ii), all theorems of $\Sb+\Con(T')$ are theorems of~$U$. Hence $U$ interprets $T'$ by Corollary~\ref{cor:henkin}, applied to $\chi=\neg\beta^j$. By (i) and composition, $U$ interprets~$T$. Here we have used parts (1) and (2) of Lemma~\ref{lem:int} for theories that depend on the variable~$j$. This is possible because their proofs are the same for all~$j$.
\end{proof}

\section{A two-sorted logic}\label{sec:logic}

In this section we make the two-sorted language from the introduction precise. On either side of $\tri$, a formula $A$ refers to the theory $T+A$, the marked expression $\m A$ refers to $\Sb+A$, and $A\lor\m B$ refers to the disjunction of $T+A$ and $\Sb+B$. We define the logic $\ILb$ and show that all arithmetical instances of its theorems are provable in~$\Sb$. Then we derive some consequences that will be needed later.

\subsection{Language and arithmetical interpretation}\label{ssec:language}

\begin{definition}\label{def:language}
\emph{Formulas} and \emph{expressions} are defined simultaneously. Propositional letters $p,q,\dots$ and the constant $\bot$ are formulas. If $A$ and $B$ are formulas, then $A\to B$ is a formula, and $A\lor\m B$ is an expression. If $X$ and $Y$ are expressions, then $X\tri Y$ is a formula, with \emph{source} $X$ and \emph{target}~$Y$. We write $A$ for the expression $A\lor\m\bot$, and $\m B$ for the expression $\bot\lor\m B$. Expressions of the first form are called \emph{plain}, and expressions of the second form are called \emph{marked}. A formula is \emph{unmarked} if all expressions that occur in it are plain.
\end{definition}

For example, $p\tri\m q$ is a formula and can therefore be used as a plain expression, but it is not an unmarked formula. The other Boolean connectives are defined as usual, with $\neg A=(A\to\bot)$. Moreover we put
\[
  \Box A=(\neg A\tri\bot),\qquad \Diamond A=\neg\Box\neg A,\qquad\quad
  \bx A=\bigl(\m{(\neg A)}\tri\bot\bigr),\qquad \dm A=\neg\bx\neg A .
\]
In the literature $\Box$ is usually a primitive symbol. Since $\Box A$ is equivalent to $\neg A\tri\bot$ in $\IL$, this makes no difference. The disjunction of two arbitrary expressions is
\[
  (A\lor\m B)\lor(C\lor\m D)\ =\ (A\lor C)\lor\m{(B\lor D)} ,
\]
where disjuncts $\bot$ are omitted. For example, $\m C\lor\m D$ is $\m{(C\lor D)}$, and for plain expressions we obtain the usual disjunction of formulas.

\begin{definition}\label{def:instance}
Let $T$ be an arithmetical theory. An \emph{assignment} $\rho$ maps every propositional letter to an $\Lang_T$-sentence. It is extended to all formulas by $\bot^\rho=\bot$, $(A\to B)^\rho=(A^\rho\to B^\rho)$ and
\[
  (X\tri Y)^\rho=\Int\bigl([X]_\rho,[Y]_\rho\bigr),
\]
where $[A]_\rho=T+A^\rho$ for every formula~$A$, $[\m B]_\rho=\Sb+B^\rho$ if $B$ is different from~$\bot$, and $[A\lor\m B]_\rho=[A]_\rho\lor[\m B]_\rho$ if both $A$ and $B$ are different from~$\bot$. The sentence $A^\rho$ is called an \emph{arithmetical instance} of $A$ in $T$. The \emph{interpretability logic} $\IL(T)$ of $T$ is the set of all
unmarked formulas $A$ such that $T\proves A^\rho$ for every assignment~$\rho$. The logic $\All$ is the intersection of the logics $\IL(T)$ for all
arithmetical theories~$T$.
\end{definition}

Recall that a formula $A$, used as an expression, abbreviates $A\lor\m\bot$. The case of $\bot$ is treated separately, so that $(A\tri B)^\rho$ is $\Int(T+A^\rho,\,T+B^\rho)$ for all formulas $A$ and~$B$, as in the introduction. Since $\m\bot$ and $\bot$ are the same expression, we have $[\m\bot]_\rho=T+\bot$. We can also use $\Sb+\bot$ instead, because both theories prove every sentence. Since $\bot$ is refutable in pure logic, $(\neg A)^\rho$ and $(A\lor B)^\rho$ are equivalent to $\neg A^\rho$ and $A^\rho\lor B^\rho$, and equivalent sentences are interchangeable by the remark after Proposition~\ref{prop:basic}. As agreed in Section~\ref{ssec:theories}, $\Sb+A^\rho$ and $\Sb$ are regarded here as theories in the language of~$T$. The results of Sections \ref{sec:theories} and \ref{sec:denial} also hold for this version of~$\Sb$, because it has the same axioms and the proofs remain the same. 

We shall need two facts about this interpretation. First, the operators $\Box$ and $\bx$ have the intended meaning: $\Sb$ proves
\begin{equation}\label{eq:boxes}
	(\Box A)^\rho\leftrightarrow\Box_T\,A^\rho\qquad\text{and}\qquad(\bx A)^\rho\leftrightarrow\Box_{\Sb}\,A^\rho .
\end{equation}
In order to prove the first equivalence, we argue in~$\Sb$. By definition, $(\Box A)^\rho$ says that $T+\neg A^\rho$ interprets $T+\bot$. Since $T+\bot$ is inconsistent, this holds if and only if $T+\neg A^\rho$ is inconsistent, by Lemma~\ref{lem:int}, parts (4) and~(1). By Proposition~\ref{prop:basic}, parts (1) and~(2), this holds if and only if $T$ proves~$A^\rho$. The second equivalence is proved in the same way, with $\Sb+\neg A^\rho$ in place of $T+\neg A^\rho$.

Secondly, the disjunction of expressions corresponds to the disjunction of theories. The theory $[A\lor\m B]_\rho$ has exactly the common theorems of $T+A^\rho$ and $\Sb+B^\rho$. This follows from Lemma~\ref{lem:disj}(1), and it also holds if $A$ or $B$ is $\bot$, because $T+\bot$ and $\Sb+\bot$ prove every sentence. Moreover, by Proposition~\ref{prop:basic}, the theorems of $T+(A\lor C)^\rho$ are the common theorems of $T+A^\rho$ and $T+C^\rho$, and the same holds for $\Sb$ in place of~$T$. Hence $\Sb$ proves for all expressions $X$ and~$Y$
\begin{equation}\label{eq:joins}
	\text{the theorems of }[X\lor Y]_\rho\text{ are the common theorems of }[X]_\rho\text{ and }[Y]_\rho .
\end{equation}
By \eqref{eq:int}, theories that provably have the same theorems are interchangeable in~$\Int$.

\subsection{The axioms}\label{ssec:axioms}

The basic interpretability logic $\IL$ is the smallest set of unmarked formulas that contains all tautologies and the formulas
\[
\begin{array}{r@{\quad}l@{\qquad\quad}r@{\quad}l}
 (K)& \Box(A\to B)\to(\Box A\to\Box B), & (J2)& (A\tri B)\land(B\tri C)\to A\tri C,\\
 (L)& \Box(\Box A\to A)\to\Box A, & (J3)& (A\tri C)\land(B\tri C)\to(A\lor B)\tri C,\\
 (J1)& \Box(A\to B)\to A\tri B, & (J4)& A\tri B\to(\Diamond A\to\Diamond B),\\
 && (J5)& \Diamond A\tri A,
\end{array}
\]
and that is closed under modus ponens and necessitation (from $A$ infer $\Box A$). These principles reflect the facts from Section~\ref{sec:theories}. The axiom $(J1)$ expresses that the identity is an interpretation, $(J2)$ that interpretations can be composed, $(J3)$ that they can be defined by cases, and $(J4)$ that a consistent theory interprets only consistent theories. The axiom $(J5)$ corresponds to Lemma~\ref{lem:henkin}. We now define the two-sorted counterpart of~$\IL$.

\begin{definition}\label{def:ILb}
The logic $\ILb$ is the smallest set of formulas that contains all tautologies and all formulas of the forms
\begin{enumerate}[label=\textup{(A\arabic*)},leftmargin=3.2em]
\item\label{ax:tr} $(X\tri Y)\land(Y\tri Z)\to X\tri Z$,
\item\label{ax:un} $(X\tri Z)\land(Y\tri Z)\to(X\lor Y)\tri Z$,
\item\label{ax:inc} $A\tri\m A$,
\item\label{ax:lob} $\bx(\bx A\to A)\to\bx A$,
\item\label{ax:pd} $X\tri(Z\lor\m D)\,\to\,\m{\bigl(\neg(X\tri\m D)\bigr)}\tri Z$,
\end{enumerate}
and that is closed under modus ponens and under the rule ``from $A\to C$ and $B\to D$ infer $(A\lor\m B)\tri(C\lor\m D)$''. We write $\proves A$ if $A\in\ILb$, and say that $A$ is \emph{provable} in $\ILb$.
\end{definition}

The rule takes the place of $(J1)$ and of necessitation, and \ref{ax:tr} and \ref{ax:un} are the two-sorted versions of $(J2)$ and~$(J3)$. Together they say that $\tri$ is reflexive and transitive, that it respects provable implications, and that $X\lor Y$ is a least upper bound of $X$ and~$Y$. The axiom \ref{ax:inc} connects the two sorts. It is valid because $T$ contains~$\Sb$. The axiom \ref{ax:lob} is L\"ob's principle for~$\Sb$.

The axiom \ref{ax:pd} is \emph{packet denial}. It is the formula from Section~\ref{sec:denial}, where arbitrary expressions $X$ and $Z$ take the place of $A$ and~$C$. It is essential here that $D$ is marked, because packets exist only for finitely axiomatized theories. The other principles of $\IL$ are not needed as axioms. In Lemma~\ref{lem:contains} we show that all theorems of $\IL$ are provable in~$\ILb$.

\begin{theorem}[Arithmetical soundness]\label{thm:arsound}
Let $T$ be an arithmetical theory and $\rho$ an assignment. If $A$ is provable in $\ILb$, then $\Sb\proves A^\rho$.
\end{theorem}

\begin{proof}
We use induction on the derivation of~$A$. So we have to show that $\Sb$ proves all instances of tautologies and of the axioms, and that the property $\Sb\proves A^\rho$ is preserved by the two rules. Instances of tautologies are provable in pure logic, because $\bot$ is refutable. Modus ponens preserves the property, because $(A\to B)^\rho$ is $A^\rho\to B^\rho$.

For the other rule, suppose that $\Sb$ proves $A^\rho\to C^\rho$ and $B^\rho\to D^\rho$. We have to show that $\Sb$ proves that $[A\lor\m B]_\rho$ interprets $[C\lor\m D]_\rho$. By \eqref{eq:reflect} and Proposition~\ref{prop:basic}(2), $\Sb$ proves that the two implications are theorems of both $\Sb$ and~$T$. By Proposition~\ref{prop:basic}(1) it follows that all theorems of $T+C^\rho$ are theorems of $T+A^\rho$, and that all theorems of $\Sb+D^\rho$ are theorems of $\Sb+B^\rho$. By~\eqref{eq:joins}, all theorems of $[C\lor\m D]_\rho$ are then theorems of $[A\lor\m B]_\rho$, and the claim follows from Lemma~\ref{lem:int}(1). It remains to consider the axioms.

\ref{ax:tr} The instance says: if $[X]_\rho$ interprets $[Y]_\rho$, and $[Y]_\rho$ interprets $[Z]_\rho$, then $[X]_\rho$ interprets $[Z]_\rho$. This is Lemma~\ref{lem:int}(2).

\ref{ax:un} We argue in~$\Sb$. Let $X=A\lor\m B$ and $Y=C\lor\m D$, and suppose that $[X]_\rho$ and $[Y]_\rho$ interpret $[Z]_\rho$. Each of the theories $T+A^\rho$, $T+C^\rho$, $\Sb+B^\rho$ and $\Sb+D^\rho$ proves all theorems of $[X]_\rho$ or all theorems of $[Y]_\rho$. Hence these four theories also interpret $[Z]_\rho$. By Lemma~\ref{lem:int}(3), so do $T+(A\lor C)^\rho$ and $\Sb+(B\lor D)^\rho$, and by Lemma~\ref{lem:disj}(2) so does $[X\lor Y]_\rho$.

\ref{ax:inc} The instance says that $T+A^\rho$ interprets $\Sb+A^\rho$. This follows from Lemma~\ref{lem:int}(1), because $\Sb$ proves that all theorems of $\Sb+A^\rho$ are theorems of $T+A^\rho$.

\ref{ax:lob} By \eqref{eq:boxes}, $\Sb$ proves that $(\bx A)^\rho$ is equivalent to $\Box_{\Sb}A^\rho$. By \eqref{eq:reflect} and Proposition~\ref{prop:basic}(2), one can be replaced by the other also inside~$\Box_{\Sb}$. Hence the instance is equivalent in $\Sb$ to $\Box_{\Sb}(\Box_{\Sb}A^\rho\to A^\rho)\to\Box_{\Sb}A^\rho$. This is Proposition~\ref{prop:basic}(4) for the theory~$\Sb$.

\ref{ax:pd} We argue in~$\Sb$. Suppose that the premise holds, that is, $[X]_\rho$ interprets $[Z\lor\m D]_\rho$. Let $V=\Sb+D^\rho$. By \eqref{eq:joins} and Lemma~\ref{lem:disj}(1), $[Z\lor\m D]_\rho$ has the same theorems as $[Z]_\rho\lor V$. Hence $[X]_\rho$ interprets $[Z]_\rho\lor V$. By Theorem~\ref{thm:denial}, $\Sb+\neg\Int([X]_\rho,V)$ interprets $[Z]_\rho$. The sentences $\Int([X]_\rho,V)$ and $(X\tri\m D)^\rho$ are provably equivalent in~$\Sb$. By the remark after Proposition~\ref{prop:basic}, one can be replaced by the other, and hence $\Sb+\neg(X\tri\m D)^\rho$ interprets $[Z]_\rho$. This is the conclusion of the axiom.
\end{proof}

\subsection{Consequences}\label{ssec:conseq}

We collect some theorems of $\ILb$ that will be used frequently. We say that $A$ \emph{implies} $B$ if $\proves A\to B$, and that $A$ and $B$ are \emph{equivalent} if $\proves A\leftrightarrow B$. A chain $X\tri Y\tri Z$ stands for the conjunction of $X\tri Y$ and $Y\tri Z$. By \ref{ax:tr} it implies $X\tri Z$.

\begin{lemma}\label{lem:basic}
Let $A,B$ be formulas.
\begin{enumerate}
\item Equivalent formulas can be replaced by each other within arbitrary formulas. In particular, $\Box\neg A$ is equivalent to $A\tri\bot$, and $\bx\neg A$ is equivalent to $\m A\tri\bot$.
\item If $\proves A$, then $\proves\Box A$ and $\proves\bx A$. The principle $(K)$ holds for $\Box$ and for~$\bx$. Moreover, $\proves\bx A\to\Box A$.
\item $\proves\Box(A\to B)\to A\tri B$.
\end{enumerate}
\end{lemma}

\begin{proof}
(1) If $A$ and $B$ are equivalent, then the rule of $\ILb$ yields $\proves(A\lor\m C)\tri(B\lor\m C)$ and $\proves(C\lor\m A)\tri(C\lor\m B)$ for all formulas~$C$, and the same with $A$ and $B$ interchanged. By \ref{ax:tr}, $A$ and $B$ can be replaced by each other on both sides of $\tri$, and by induction within arbitrary formulas. This will be used without further mention. The second statement holds because $\Box\neg A$ is $\neg\neg A\tri\bot$, and $\bx\neg A$ is $\m{(\neg\neg A)}\tri\bot$.

(2) If $\proves A$, then $\proves\neg A\to\bot$, and the rule yields $\neg A\tri\bot$ and $\m{(\neg A)}\tri\bot$. For $(K)$ suppose that $\Box(A\to B)$ and $\Box A$, that is, $\neg(A\to B)\tri\bot$ and $\neg A\tri\bot$. By~\ref{ax:un}, $(\neg(A\to B)\lor\neg A)\tri\bot$. Since $\neg B$ implies $\neg(A\to B)\lor\neg A$, the rule and \ref{ax:tr} yield $\neg B\tri\bot$, that is,~$\Box B$. The argument for $\bx$ is the same with marks. Finally, $\bx A$ implies $\neg A\tri\m{(\neg A)}\tri\bot$ by~\ref{ax:inc}, and this yields $\Box A$.

(3) Suppose that $\Box(A\to B)$, and let $N=\neg(A\to B)$. Then $N\tri\bot$, and the rule yields $\bot\tri B$ and $B\tri B$. Hence $(N\lor B)\tri B$ by \ref{ax:tr} and~\ref{ax:un}. Since $A$ implies $N\lor B$, we obtain $A\tri B$.
\end{proof}

\begin{lemma}[Consequences of packet denial]\label{lem:pdcons}
Let $A,D$ be formulas and $X$ an expression.
\begin{enumerate}
\item $\proves\m{\bigl(\neg(X\tri\bot)\bigr)}\tri X$. In particular, $\proves\m{(\Diamond A)}\tri A$ and $\proves\m{(\dm A)}\tri\m A$.
\item $\proves X\tri\m D\to\bx(X\tri\m D)$.
\item $\proves\m A\tri\m{(A\land\bx\neg A)}$.
\end{enumerate}
\end{lemma}

Part (1) strengthens $(J5)$. It says that already the extension of $\Sb$ by the consistency of $T+A$ interprets $T+A$. Part (2) says that statements with a marked target satisfy the principle~$P$. Thus packet denial is a common generalization of $(J5)$ and of the characteristic principle of finitely axiomatized theories. Part (3) will be used in the completeness proof in order to find nodes at which a formula is true for the last time.

\begin{proof}
(1) For $Z=X$ and $D=\bot$, the axiom \ref{ax:pd} is $X\tri X\to\m{(\neg(X\tri\bot))}\tri X$. Its premise is provable by the rule of~$\ILb$, and hence so is its conclusion. The other two statements are the cases $X=A$ and $X=\m A$, because $\neg(A\tri\bot)$ and $\neg(\m A\tri\bot)$ are equivalent to $\Diamond A$ and~$\dm A$.

(2) For $Z=\bot$, the axiom \ref{ax:pd} is $X\tri\m D\to\m{(\neg(X\tri\m D))}\tri\bot$. By definition, its conclusion is $\bx(X\tri\m D)$.

(3) Let $E=A\land\bx\neg A$. We first show that $A$ implies $E\lor\dm E$, that is, that $\neg E$ and $\bx\neg E$ together imply~$\neg A$. The formula $\neg E$ is equivalent to $\bx\neg A\to\neg A$. Hence $\bx\neg E$ implies $\bx\neg A$ by \ref{ax:lob}, and together with $\neg E$ we obtain~$\neg A$. It follows that $\proves\m A\tri\m{(E\lor\dm E)}$. By (1) we have $\m{(\dm E)}\tri\m E$, and hence $\m{(E\lor\dm E)}\tri\m E$ by~\ref{ax:un}. By transitivity, $\proves\m A\tri\m E$.
\end{proof}

The next lemma is a version of G\"odel's second incompleteness theorem. By Theorem~\ref{thm:arsound} it yields the statement that was used in the introduction: $T+A$ interprets $\Sb+\Con(T+A)$ only if $T+A$ is inconsistent. The proof is the usual derivation from L\"ob's principle \ref{ax:lob}. It uses Lemma~\ref{lem:pdcons}(2), which can be applied because the target is marked.

\begin{lemma}[Second incompleteness theorem]\label{lem:second}
$\proves A\tri\m{(\Diamond A)}\to\Box\neg A$ for every formula $A$.
\end{lemma}

\begin{proof}
Let $D$ be the formula $A\tri\m{(\Diamond A)}$, and let $G=\Box\neg A$, so that $\Diamond A=\neg G$. We first show that $D$ implies $\bx G\to G$. Suppose that $D$ and $\bx G$. By definition, $\bx G$ is $\m{(\Diamond A)}\tri\bot$. Hence $A\tri\m{(\Diamond A)}\tri\bot$, and by Lemma~\ref{lem:basic}(1) we obtain~$G$. By Lemma~\ref{lem:basic}(2) it follows that $\bx D$ implies $\bx(\bx G\to G)$, and hence $\bx G$ by~\ref{ax:lob}. By Lemma~\ref{lem:pdcons}(2), $D$ implies $\bx D$. Therefore $D$ implies $\bx G$, and hence also~$G$.
\end{proof}

\begin{lemma}\label{lem:contains}
All theorems of $\IL$ are provable in $\ILb$.
\end{lemma}

\begin{proof}
Since $\ILb$ contains all tautologies and is closed under modus ponens, it is sufficient to derive the axioms of $\IL$ and to show closure under necessitation. The axioms $(J2)$ and $(J3)$ are contained in \ref{ax:tr} and \ref{ax:un}. The axioms $(K)$ and $(J1)$ and closure under necessitation follow from Lemma~\ref{lem:basic}. For $(J4)$ suppose that $A\tri B$ and $\Box\neg B$. Then $A\tri B\tri\bot$, and hence $\Box\neg A$. By contraposition, $A\tri B$ implies $\Diamond A\to\Diamond B$. The axiom $(J5)$ follows from $\Diamond A\tri\m{(\Diamond A)}\tri A$, where we use Lemma~\ref{lem:pdcons}(1). For $(L)$ suppose that $\Box(\Box A\to A)$, which is equivalent to $\Box(\neg A\to\neg\Box A)$. Then $\neg A\tri\neg\Box A$ by $(J1)$, and hence $\neg A\tri\m{(\neg\Box A)}$ by~\ref{ax:inc}. Since $\neg\Box A$ is equivalent to $\Diamond\neg A$, Lemma~\ref{lem:second} yields $\Box\neg\neg A$, and hence $\Box A$.
\end{proof}

As an illustration we derive the principle
\[
R\colon\quad A\tri B\to\neg(A\tri\neg C)\tri(B\land\Box C) ,
\]
by which Goris and Joosten \cite{GJ-R} refuted the conjecture from \cite{JV} mentioned in the introduction. The idea is to divide $B$ into two cases, according to whether $\Box C$ holds. Let $E=\neg\Box C$ and $F=B\land\Box C$, and suppose that $A\tri B$. Since $B$ implies $F\lor E$ and $E\tri\m E$, we have $A\tri(F\lor\m E)$ by \ref{ax:tr} and~\ref{ax:un}. Hence packet denial yields $\m{(\neg(A\tri\m E))}\tri F$. Since $E$ is equivalent to $\Diamond\neg C$, we have $\m E\tri\neg C$ by Lemma~\ref{lem:pdcons}(1). So $A\tri\m E$ implies $A\tri\neg C$, and by contraposition $\neg(A\tri\neg C)$ implies $\neg(A\tri\m E)$. We obtain the chain
\[
\neg(A\tri\neg C)\ \tri\ \neg(A\tri\m E)\ \tri\ \m{\bigl(\neg(A\tri\m E)\bigr)}\ \tri\ F .
\]
By \ref{ax:tr} this yields the conclusion of~$R$.

\section{Two-sorted trees}\label{sec:trees}

In this section we define models for the two-sorted language and show that all theorems of $\ILb$ are true in them. The models are finite trees in which some nodes may be hidden from others. Their relation to the frames in Theorem~\ref{thm:A} will be discussed in Section~\ref{ssec:intersections}.

\subsection{The models}\label{ssec:models}

We begin with an informal motivation; the precise definitions follow below. The arithmetical instances of our formulas are sentences, and they are true or false in every model of~$\Sb$. We think of the nodes of a tree as such models. If the sentence $\Con(Q)$ is true in a model~$x$, then $x$ says that $Q$ is consistent, that is, that $Q$ has a model. We express this by saying that there is a model of $Q$ \emph{from the point of view of}~$x$. The nodes above $x$ are the models that exist from the point of view of~$x$. All of them are models of~$\Sb$, but not all of them have to be models of~$T$. We say that $x$ \emph{sees} those nodes above $x$ that are models of $T$ from the point of view of~$x$. The other nodes above $x$ are \emph{hidden} from~$x$.

How are the points of view of two nodes related? Let $y$ be above~$x$ and $z$ above~$y$, and suppose that $z$ is hidden from~$x$. Then, from the point of view of~$x$, some axiom of $T$ is false at~$z$. That this sentence is an axiom of $T$ can be checked by a finite computation, and this computation also exists from the point of view of~$y$. Hence $z$ is hidden from $y$, too. In other words, if $y$ sees~$z$, then $x$ sees $z$ as well. The converse need not hold, because $y$ can contain numbers that do not exist from the point of view of~$x$, and some of them can be codes of further axioms of~$T$.

When should $A\tri B$ be true at~$x$? This formula says that $T+A$ interprets $T+B$. From the point of view of~$x$, the models of $T+A$ are the nodes that $x$ sees and at which $A$ is true, and the interpretation transforms each of them into a model of $T+B$. If the first model exists from the point of view of some node $m\ge x$, then so does the second one, because the translation is a finite object that is also available at~$m$. Hence the following holds for all $m\ge x$: if $x$ sees a node above $m$ at which $A$ is true, then $x$ also sees a node above $m$ at which $B$ is true. We take this condition as the definition of truth for $A\tri B$. For $m=x$ alone it would only say that $T+B$ is consistent if $T+A$ is. Marked expressions are treated in the same way, but the models of $\Sb+A$ are all nodes above $x$ at which $A$ is true, whether $x$ sees them or not.

\begin{definition}\label{def:tree}
A \emph{finite tree} is a finite set $W$ of \emph{nodes} with a strict partial order $<$ such that there is a least node, the \emph{root}, and the nodes below any given node are linearly ordered. If $x<y$, we say that $y$ is \emph{above} $x$ and $x$ is \emph{below}~$y$. A \emph{two-sorted tree} is a finite tree together with a relation $R$ between nodes such that $xRz$ implies $x<z$, and
\begin{equation*}
	x<y\ \text{ and }\ yRz\ \text{ imply }\ xRz.\tag{V}\label{eq:V}
\end{equation*}
We read $xRz$ as ``$x$ \emph{sees}~$z$''. If $z$ is above $x$ and $x$ does not see~$z$, then $z$ is \emph{hidden} from~$x$.
\end{definition}

\begin{definition}\label{def:truth}
A \emph{model} on a two-sorted tree is given by a relation $x\models p$ between nodes $x$ and propositional letters~$p$. It is extended to all formulas as follows. We have $x\not\models\bot$, and $x\models A\to B$ if and only if $x\not\models A$ or $x\models B$. An \emph{$A$-node} is a node at which $A$ is true. Let $m\ge x$. We say that $x$ \emph{realizes}
\begin{itemize}
	\item a plain expression $A$ above $m$ if $x$ sees an $A$-node above~$m$;
	\item a marked expression $\m B$ above $m$ if there is a $B$-node above~$m$, whether $x$ sees it or not;
	\item an expression $A\lor\m B$ above $m$ if $x$ realizes $A$ or $\m B$ above~$m$.
\end{itemize}
For all expressions $X$ and $Y$ we put $x\models X\tri Y$ if and only if for every node $m\ge x$: if $x$ realizes $X$ above~$m$, then $x$ realizes $Y$ above~$m$. In particular, for plain expressions this means:
\begin{equation}\label{eq:truth}
	\parbox{0.84\textwidth}{\strut$x\models A\tri B$ if and only if for every node $m\ge x$: if $x$ sees an $A$-node above~$m$, then $x$ sees a $B$-node above~$m$.\strut}
\end{equation}
\end{definition}

Thus a marked expression refers to all nodes, and a plain expression refers only to those that are seen. The expression $\bot$ is never realized. Hence $\Box A$ is true at $x$ if and only if $A$ is true at all nodes that $x$ sees, and $\bx A$ is true at $x$ if and only if $A$ is true at all nodes above~$x$. This agrees with the meaning of the two operators, because a sentence is provable in a theory if and only if it is true in all models of this theory. In order to check whether $x\models A\tri B$, we need not consider all nodes $m\ge x$. If $x$ sees no $A$-node above~$m$, then the condition for $m$ holds trivially. Now let $y$ be an $A$-node that $x$ sees, and let $m_y$ be the node directly below~$y$. Suppose that $x$ sees a $B$-node $z$ above~$m_y$. Then the condition also holds for every other node $m$ with $x\le m<y$. Indeed, the nodes below $y$ are linearly ordered, and $m_y$ is the greatest of them. Hence $m<m_y<z$, so that the same node $z$ is also above~$m$. Therefore $x\models A\tri B$ holds if and only if for every $A$-node $y$ that $x$ sees, $x$ sees a $B$-node above~$m_y$.

Structures of this kind were introduced by Visser \cite[\S8.1]{VisserIL}, who called them Friedman structures and used them for~$\ILP$. There is one essential difference. In Visser's definition of truth for $A\tri B$, the $A$-nodes and the $B$-nodes have to be seen by~$m$ instead of~$x$. So it is $m$, and not~$x$, that decides which nodes are models of~$T$. If $T$ is given by a finite list of axioms, then all nodes agree about this, and it does not matter which of them we ask. In general, however, there may be more axioms from the point of view of~$m$ than from the point of view of~$x$. As we shall see, $\All$ is exactly what remains of $\ILP$ if the axioms may depend on the point of view.

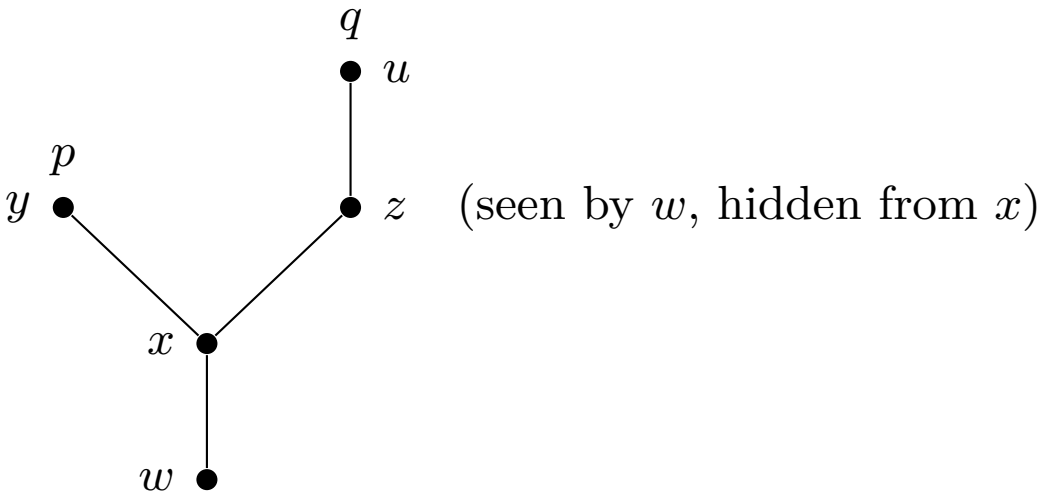
\begin{figure}[t]
\centering
\begin{tikzpicture}[>=stealth,
  pt/.style={circle,fill,inner sep=1.4pt},
  lab/.style={font=\footnotesize}]
  \node[pt,label={[lab]left:$w$}] (w) at (0,0) {};
  \node[pt,label={[lab]left:$x$}] (x) at (0,0.9) {};
  \node[pt,label={[lab]left:$y$},label={[lab]above:$p$}] (y) at (-0.95,1.8) {};
  \node[pt,label={[lab]right:$z$\quad(seen by $w$, hidden from $x$)}] (z) at (0.95,1.8) {};
  \node[pt,label={[lab]right:$u$},label={[lab]above:$q$}] (u) at (0.95,2.7) {};
  \draw (w)--(x)--(y);
  \draw (x)--(z)--(u);
\end{tikzpicture}
\caption{The two-sorted tree of Example~\ref{ex:running}. The letter $p$ is true at $y$ only, and $q$ is true at $u$ only.}
\label{fig:example}
\end{figure}

\begin{example}\label{ex:running}
This example shows why we need hidden nodes. If every node sees all nodes above it, then the principle $P$ is true at all nodes. Indeed, let $A\tri B$ be true at~$x$, and let $y$ be above~$x$. Then the condition in~\eqref{eq:truth} holds at $x$ for all $m\ge x$, and in particular for all $m\ge y$. Since $x$ and $y$ both see all nodes above such an~$m$, $A\tri B$ is also true at~$y$. Hence $\Box(A\tri B)$ is true at~$x$. We now hide a single node, and $P$ becomes false. In the tree in Figure~\ref{fig:example} let every node see all nodes above it, except that $z$ is hidden from~$x$. Condition \eqref{eq:V} is satisfied. Indeed, $w$ sees all nodes above it, and $z$ sees only~$u$, which is also seen by~$x$. Let $p$ be true at $y$ only, and $q$ at $u$ only. Then $w\models p\tri\Diamond q$. Indeed, the nodes $m\ge w$ with a $p$-node above them are $w$ and~$x$, and the $\Diamond q$-node $z$ is above both of them and is seen by~$w$. On the other hand, $x\not\models p\tri\Diamond q$, because $x$ sees the $p$-node~$y$, whereas the only $\Diamond q$-node above $x$ is hidden from~$x$. Hence the formula
\begin{equation}\label{eq:Pinstance}
  (p\tri\Diamond q)\to\Box(p\tri\Diamond q)
\end{equation}
is false at~$w$. Note, however, that $p\tri\m{(\Diamond q)}$ is true at all nodes above~$w$. Indeed, $x$ is the only one of them with a $p$-node above it, and the $\Diamond q$-node $z$ is also above~$x$. For the marked expression it does not matter that $z$ is hidden from~$x$. This is the situation that was described in the introduction: at~$w$, the statement $p\tri\Diamond q$ is true, but not provable, whereas the weaker statement $p\tri\m{(\Diamond q)}$ is provable.

The formula \eqref{eq:Pinstance} also shows that $\All$ is strictly contained in $\ILM\cap\ILP$. Since it is false at~$w$, it is not provable in $\ILb$ by Theorem~\ref{thm:modalsound} below, and by Theorem~\ref{thm:A} it does not belong to~$\All$. However, it belongs to both $\ILP$ and~$\ILM$. For $\ILP$ this is clear, since it is an instance of~$P$. For $\ILM$ we apply $M$ with $C=\neg q$. It follows that $p\tri\Diamond q$ implies $(p\land\Box\neg q)\tri(\Diamond q\land\Box\neg q)$. The target of this formula is contradictory, because $\Diamond q$ is $\neg\Box\neg q$. Hence $(p\land\Box\neg q)\tri\bot$, which is equivalent to $\Box(p\to\Diamond q)$. As in~$\GL$, this implies $\Box\Box(p\to\Diamond q)$, and by necessitation of $(J1)$ and by~$(K)$ we obtain $\Box(p\tri\Diamond q)$. On the other hand, $\All$ is contained in $\ILM\cap\ILP$, because $\ILM$ and $\ILP$ are interpretability logics of arithmetical theories. Visser \cite[\S9.3]{VisserOverview} was the first to show that formulas of the form $A\tri\Diamond B\to\Box(A\tri\Diamond B)$ separate these logics. His proof uses a theorem of Shavrukov on the complexity of interpretability, and a more direct argument was asked for in \cite[\S5.2, Problem~1]{JV}.
\end{example}

\subsection{Packet denial in the models}\label{ssec:modalsound}

\begin{theorem}[Modal soundness]\label{thm:modalsound}
All theorems of $\ILb$ are true at all nodes of all models on two-sorted trees.
\end{theorem}

\begin{proof}
We use induction on the derivation. Tautologies are true at all nodes, and modus ponens preserves this property. For the other rule, let $A\to C$ and $B\to D$ be true at all nodes. Then $(A\lor\m B)\tri(C\lor\m D)$ is true at every node~$x$, because if $x$ realizes $A\lor\m B$ above~$m$, then $x$ also realizes $C\lor\m D$ above~$m$. It remains to show that the axioms are true at every node~$x$.

\ref{ax:tr} Suppose that $X\tri Y$ and $Y\tri Z$ are true at~$x$. Let $m\ge x$, and suppose that $x$ realizes $X$ above~$m$. Since $X\tri Y$ is true at~$x$, $x$ realizes $Y$ above~$m$. Since $Y\tri Z$ is true at~$x$, $x$ also realizes $Z$ above~$m$. Hence $X\tri Z$ is true at~$x$.

\ref{ax:un} Suppose that $X\tri Z$ and $Y\tri Z$ are true at~$x$. Let $m\ge x$, and suppose that $x$ realizes $X\lor Y$ above~$m$. Then $x$ realizes $X$ or $Y$ above~$m$, because a node at which a disjunction $A\lor C$ is true is an $A$-node or a $C$-node. In both cases $x$ realizes $Z$ above~$m$. Hence $(X\lor Y)\tri Z$ is true at~$x$.

\ref{ax:inc} Let $m\ge x$, and suppose that $x$ realizes $A$ above~$m$. Then $x$ sees an $A$-node above~$m$. In particular, there is an $A$-node above~$m$, and this means that $x$ realizes $\m A$ above~$m$. Hence $A\tri\m A$ is true at~$x$.

\ref{ax:lob} Suppose that $\bx A$ is false at~$x$. We have to show that $\bx(\bx A\to A)$ is false at~$x$. By assumption, $A$ is false at some node above~$x$. If $A$ is also false at a node above this one, then we pass to that node, and we repeat this as long as possible. Since the tree is finite, we arrive at a node $y$ above $x$ such that $A$ is false at~$y$, but true at all nodes above~$y$. Hence $\bx A$ is true at~$y$, and $\bx A\to A$ is false at~$y$. Since $y$ is above~$x$, it follows that $\bx(\bx A\to A)$ is false at~$x$.

\ref{ax:pd} Suppose that $X\tri(Z\lor\m D)$ is true at~$x$. We have to show that $\m{(\neg(X\tri\m D))}\tri Z$ is true at~$x$. So let $m\ge x$, and suppose that there is a node $y$ above $m$ at which $X\tri\m D$ is false. We have to show that $x$ realizes $Z$ above~$m$. Since $X\tri\m D$ is false at~$y$, there is a node $m'\ge y$ such that $y$ realizes $X$ above~$m'$, but there is no $D$-node above~$m'$. We show that $x$ realizes $Z$ above~$m'$. This is sufficient, because $m<y\le m'$, so that all nodes above $m'$ are also above~$m$.

Next, $x$ also realizes $X$ above~$m'$. Indeed, $x$ is below~$y$, and by~\eqref{eq:V} $x$ sees all nodes that $y$ sees. For a marked expression it does not matter which nodes are seen. Since $X\tri(Z\lor\m D)$ is true at~$x$, it follows that $x$ realizes $Z$ or $\m D$ above~$m'$. But $x$ does not realize $\m D$ above~$m'$, because there is no $D$-node above~$m'$. Hence $x$ realizes $Z$ above~$m'$.
\end{proof}

In this proof, condition \eqref{eq:V} was needed only for packet denial. The next proposition shows that packet denial expresses exactly this condition.

\begin{proposition}[Correspondence]\label{prop:correspondence}
Consider a finite tree with a relation $R$ between nodes such that $xRz$ implies $x<z$, and let truth be defined as in Definition~\ref{def:truth}. Packet denial is true at all nodes of all models on this tree if and only if \eqref{eq:V} holds.
\end{proposition}

\begin{proof}
If \eqref{eq:V} holds, then packet denial is true by Theorem~\ref{thm:modalsound}. Conversely, let packet denial be true in all models, let $x<y$, and let $y$ see~$z$. We have to show that $x$ sees~$z$. We consider a model in which $p$ is true at $z$ only, and we apply \ref{ax:pd} with $X=p$ and $Z=D=\bot$. The conclusion $\m{(\neg(p\tri\bot))}\tri\bot$ is false at~$x$, because $p\tri\bot$ is false at~$y$, which sees the $p$-node~$z$. Hence the premise $p\tri\bot$ is false at~$x$, which means that $x$ sees the only $p$-node~$z$.
\end{proof}

\section{Modal completeness}\label{sec:completeness}

In this section we prove the converse of Theorem~\ref{thm:modalsound} for unmarked formulas. The \emph{subformulas} of an unmarked formula are defined as usual, and a \emph{branch} of a tree is a maximal linearly ordered set of nodes.

\begin{theorem}[Modal completeness]\label{thm:completeness}
Let $F$ be an unmarked formula with $n$ subformulas that is not provable in~$\ILb$. Then $F$ is false at the root of a model on a two-sorted tree in which every branch has at most $2^{n+1}+2$ nodes and at most $2^n$ nodes are directly above any given node.
\end{theorem}

\subsection{The idea of the proof}\label{ssec:idea}

Let $F$ be an unmarked formula that is not provable in~$\ILb$. We want to construct a model in which $F$ is false at the root. As usual, we label the nodes $t$ of the model with maximal consistent sets $\Gamma_t$ of formulas (see Section~\ref{ssec:ideals}), where the label of the root contains~$\neg F$. We want a subformula of $F$ to be true at $t$ if and only if it belongs to~$\Gamma_t$. The main task is to achieve this for the formulas of the form $A\tri B$. For simplicity, we argue in this outline as if the same held for all formulas. In the proof it will be shown only for the subformulas of~$F$, and this is sufficient.

\emph{A single node $t$.} Recall from Definition~\ref{def:truth} that $t$ realizes a formula $A$ above $m$ if $t$ sees an $A$-node above~$m$, and that $A\tri B$ is true at $t$ if the following holds for every $m\ge t$: if $t$ realizes $A$ above~$m$, then $t$ realizes $B$ above~$m$.

Suppose first that $A\tri B$ does not belong to~$\Gamma_t$. Then it has to be false at~$t$, and we extend the model in order to achieve this. We need a node $m$ such that $t$ realizes $A$ above~$m$, but not~$B$. So we add a new node $m$ directly above~$t$, and we have to decide which expressions $t$ realizes above~$m$. We have already excluded~$B$, and this forces us to exclude other expressions as well. Indeed, if $X\tri B$ belongs to~$\Gamma_t$, then it has to be true at~$t$. So if $t$ realized $X$ above~$m$, then it would also have to realize $B$ above~$m$. Hence $t$ must not realize any such~$X$. We collect all these expressions in the set $I_t=\{X:X\tri B\in\Gamma_t\}$. It contains $B$ itself, because $B\tri B$ is provable in $\ILb$ and therefore belongs to~$\Gamma_t$. But it does not contain~$A$, because $A\tri B\notin\Gamma_t$. So we are free to realize~$A$. The node $m$ will be hidden from all nodes. Since unmarked formulas only refer to nodes that are seen, their truth at the other nodes does not depend on which formulas are true at~$m$. The formula $F$ is unmarked, and therefore $m$ needs no label. Such nodes will be called auxiliary.

We also need to make every formula $C\tri D\in\Gamma_t$ true at~$t$. Above~$m$, this requires that whenever $t$ sees a $C$-node above~$m$, it must also see a $D$-node above~$m$. We can meet this requirement for all such formulas at once by realizing every formula not excluded by~$I_t$: we add labelled nodes above $m$ such that, for every formula~$E$, $t$ sees an $E$-node above $m$ if and only if $E\notin I_t$. In the proof we shall do this only for the subformulas $E$ of~$F$. Since $A\notin I_t$ and $B\in I_t$, it follows that $t$ sees an $A$-node above $m$ but no $B$-node, so $A\tri B$ is false at~$t$. Now let $C\tri D\in\Gamma_t$, and suppose that $t$ sees a $C$-node above~$m$. Then $C\notin I_t$, that is, $C\tri B\notin\Gamma_t$. It follows that $D\notin I_t$ as well. For otherwise $D\tri B\in\Gamma_t$, and then axiom~\ref{ax:tr} would yield $C\tri B\in\Gamma_t$, since $\Gamma_t$ contains all theorems of $\ILb$ and is closed under modus ponens. Because $D\notin I_t$, the nodes we added above $m$ include a $D$-node seen by~$t$, as required.

So far we have only considered the node~$m$. For $C\tri D$ to be true at~$t$, the same must hold above every node $k\ge t$: whenever $t$ sees a $C$-node above~$k$, it must also see a $D$-node above~$k$. Above $m$ this followed from one property of the set~$I_t$: if $X\tri Y\in\Gamma_t$ and $Y\in I_t$, then $X\in I_t$. So it is enough that, for every $k\ge t$, the set $I$ of all expressions that $t$ does not realize above $k$ has the same property. Two further properties of $I$ hold automatically. It contains~$\bot$, since no node satisfies~$\bot$. And if it contains $X$ and~$Y$, then it also contains $X\lor Y$, since $t$ realizes $X\lor Y$ only if it realizes $X$ or~$Y$. A set of expressions with these three properties will be called an \emph{ideal} of~$\Gamma_t$. The set $I_t$ is an ideal, too: we have just used the first property, $\bot\in I_t$ because $\bot\tri B$ is provable, and the third property follows from~\ref{ax:un}. Hence all formulas $C\tri D\in\Gamma_t$ are true at $t$ if, for every $k\ge t$, the expressions that $t$ does not realize above $k$ form an ideal of~$\Gamma_t$.

\emph{The nodes below $t$.} Let $s$ be a labelled node below~$t$, and let $m'$ be the auxiliary node directly above $s$ and below~$t$. So we have $s<m'<t<m$. The new node $m$ is also above~$s$, and hence it also matters for the formulas $A\tri B$ at~$s$. So the set $I_s$ of all expressions that $s$ does not realize above $m$ has to be an ideal of~$\Gamma_s$. Moreover, $I_s$ has to satisfy three requirements.
\begin{enumerate}
	\item $I_s$ and $I_t$ contain the same marked expressions, because a marked expression refers to all nodes, whether they are seen or not.
	\item $I_s\subseteq I_t$. Indeed, by~\eqref{eq:V} $s$ sees all nodes that $t$ sees. Hence $s$ realizes every expression that $t$ realizes, and what $s$ does not realize, $t$ does not realize either.
	\item $I_s$ contains the older ideal, that is, the ideal that we have already chosen for $s$ and~$m'$. Indeed, $m$ is above~$m'$, and what $s$ does not realize above~$m'$, it does not realize above $m$ either.
\end{enumerate}

\emph{Packet denial and assembly.} Does an ideal $I_s$ with properties (1)--(3) exist? By (1) and~(3), any such ideal must contain the smallest ideal $J$ of $\Gamma_s$ containing the older ideal and all marked expressions in~$I_t$; by~(2), it must be contained in~$I_t$. Thus $J$ and $I_t$ form a lower and an upper bound for~$I_s$: such an $I_s$ exists if and only if $J\subseteq I_t$, in which case $J$ itself satisfies (1)--(3) and we can set $I_s=J$. So we have to show that $J\subseteq I_t$. We do this in Lemma~\ref{lem:main} by means of packet denial, and the idea is as follows. Let $X\in J$. As we shall see, this means that $X\tri(Z\lor\m D)\in\Gamma_s$ for some $Z$ in the older ideal and some $\m D\in I_t$. By packet denial, $\m{(\neg(X\tri\m D))}\tri Z$ also belongs to~$\Gamma_s$. Since $Z$ belongs to the older ideal, so does $\m{(\neg(X\tri\m D))}$. This means that $\neg(X\tri\m D)$ is false at all nodes above~$m'$, and in particular at~$t$. Hence $X\tri\m D\in\Gamma_t$. Since $\m D$ belongs to the ideal $I_t$ of~$\Gamma_t$, it follows that $X\in I_t$. This is the central step of the proof.

So the answer is yes, and we put $I_s=J$. If there are further labelled nodes below~$s$, then we repeat this step, going down one labelled node at a time. In this way every labelled node below $m$ obtains an ideal. We then choose the labelled nodes above~$m$, and decide from which nodes they are hidden, in such a way that each labelled node below $m$ realizes exactly those formulas above $m$ that do not belong to its ideal. By~(2), this can be done without violating condition~\eqref{eq:V}. At every labelled node, the subformulas $C\tri D$ of~$F$ in its label will be true in the final model, because we have chosen ideals. The other subformulas $A\tri B$ of~$F$ will be false there, because by~(3) what was excluded earlier remains excluded. Repeating this construction upward from a root whose label contains $\neg F$ (while keeping branches finite), we obtain a model on a two-sorted tree in which truth matches the labels for all subformulas of~$F$. So $F$ is false at the root.

\subsection{Ideals}\label{ssec:ideals}

A set $\Gamma$ of formulas of the two-sorted language is \emph{consistent} if there are no $B_1,\dots,B_k\in\Gamma$ such that $\neg(B_1\land\dots\land B_k)$ is provable in $\ILb$. A \emph{maximal consistent set} is a consistent set that is not properly contained in any other consistent set. We use the standard facts about maximal consistent sets. Every consistent set is contained in a maximal consistent set. A maximal consistent set $\Gamma$ contains all theorems of $\ILb$ and is closed under modus ponens. It contains exactly one of the formulas $B$ and $\neg B$, and it contains $B\lor C$ only if it contains $B$ or~$C$.

\begin{definition}\label{def:ideal}
An \emph{ideal} of a maximal consistent set $\Gamma$ is a set $I$ of expressions that contains~$\bot$ and has the following properties.
\begin{enumerate}[label=\textup{(\alph*)}]
\item If $X\tri Y\in\Gamma$ and $Y\in I$, then $X\in I$.
\item If $X\in I$ and $Y\in I$, then $X\lor Y\in I$.
\end{enumerate}
A maximal consistent set $\Delta$ is \emph{compatible} with $I$ if $\neg C\in\Delta$ for every formula $C$ with $\m C\in I$.
\end{definition}

Compatibility is needed for the labels. If $I$ is the ideal that has been chosen for a node~$m$, then $\m C\in I$ means that $C$ should be false at all nodes above~$m$. The labels of these nodes should therefore contain~$\neg C$, that is, they should be compatible with~$I$.

In the outline, the ideal $I_s$ had to contain the older ideal and all marked expressions in~$I_t$, and we took the smallest ideal with this property. In order to prove in the main lemma that this ideal is contained in~$I_t$, we have to know which expressions belong to it. The next lemma answers this question. Here $\bot$ counts as the disjunction of no expressions.

\begin{lemma}\label{lem:generated}
Let $\Gamma$ be a maximal consistent set and $G$ a set of expressions. Then
\[
J=\{X:X\tri(Y_1\lor\dots\lor Y_k)\in\Gamma\text{ for some }k\ge0\text{ and }Y_1,\dots,Y_k\in G\}
\]
is the smallest ideal of $\Gamma$ that contains~$G$.
\end{lemma}

\begin{proof}
	\emph{$J$ is an ideal.} We have $\bot\in J$, because $\bot\tri\bot$ is provable and $\bot$ is the disjunction of no elements of~$G$. It remains to show the properties (a) and~(b) of Definition~\ref{def:ideal}.
	
	(a) Suppose that $X\tri X'\in\Gamma$ and $X'\in J$. By the definition of~$J$, there is a disjunction $Y$ of elements of $G$ with $X'\tri Y\in\Gamma$. By~\ref{ax:tr}, $X\tri Y\in\Gamma$. Hence $X\in J$.
	
	(b) Suppose that $X\in J$ and $X'\in J$. By the definition of~$J$, there are disjunctions $Y$ and $Y'$ of elements of $G$ with $X\tri Y\in\Gamma$ and $X'\tri Y'\in\Gamma$. By the rule of~$\ILb$, $Y\tri(Y\lor Y')$ and $Y'\tri(Y\lor Y')$ are provable. By~\ref{ax:tr} it follows that $X\tri(Y\lor Y')\in\Gamma$ and $X'\tri(Y\lor Y')\in\Gamma$, and by~\ref{ax:un} that $(X\lor X')\tri(Y\lor Y')\in\Gamma$. Since $Y\lor Y'$ is also a disjunction of elements of~$G$, we obtain $X\lor X'\in J$.
	
	\emph{$J$ contains~$G$.} Let $X\in G$. Then $X\tri X$ is provable, and $X$ is a disjunction with one element of~$G$. Hence $X\in J$.
	
	\emph{$J$ is the smallest such ideal.} Let $I$ be an ideal of $\Gamma$ that contains~$G$, and let $X\in J$. By the definition of~$J$, there is a disjunction $Y$ of elements of $G$ with $X\tri Y\in\Gamma$. All these elements belong to~$I$, and hence $Y\in I$ by~(b). If $Y$ is~$\bot$, then $Y\in I$ holds because every ideal contains~$\bot$. From $X\tri Y\in\Gamma$ and $Y\in I$ we obtain $X\in I$ by~(a). Hence $J\subseteq I$.
\end{proof}

In the outline we wanted to realize every formula~$C$ that is not excluded by the ideal~$I$, that is, every $C$ with $C\notin I$. For this we need labels that are compatible with $I$ and contain~$C$. Part (1) of the next lemma says that such labels exist if $\m C\notin I$. By~\ref{ax:inc} and~(a), this holds in particular whenever $C\notin I$. Part (1) even provides a label that also contains $\bx\neg C$. This formula says that $C$ is false at all higher nodes, so that $C$ does not occur again further up. In this way we shall ensure that the tree is finite. Part (2) says that exclusions are passed on: if $\m C\in I$, then a compatible label contains not only~$\neg C$, but also $\bx\neg C$, so that $C$ remains excluded at all higher nodes.

\begin{lemma}\label{lem:successor}
Let $I$ be an ideal of a maximal consistent set~$\Gamma$.
\begin{enumerate}
\item If $\m C\notin I$, then there is a maximal consistent set that is compatible with $I$ and contains $C$ and~$\bx\neg C$.
\item If $\Delta$ is compatible with $I$ and $\m C\in I$, then $\Delta$ contains $\neg C$ and~$\bx\neg C$.
\end{enumerate}
\end{lemma}

\begin{proof}
(1) Let $\m C\notin I$. Consider the set that consists of $C$, $\bx\neg C$ and all formulas $\neg D$ with $\m D\in I$. If this set is consistent, then it is contained in a maximal consistent set, which has the required properties. Suppose that it is not consistent. Then there are formulas $D_1,\dots,D_k$ with $\m{D_1},\dots,\m{D_k}\in I$ such that $C\land\bx\neg C$ implies $D=D_1\lor\dots\lor D_k$, where $D=\bot$ if $k=0$. Since $I$ is an ideal, we have $\m D\in I$. By the rule of~$\ILb$, $\m{(C\land\bx\neg C)}\tri\m D$ is provable, and by Lemma~\ref{lem:pdcons}(3) so is $\m C\tri\m{(C\land\bx\neg C)}$. By~\ref{ax:tr}, $\m C\tri\m D$ is provable and therefore belongs to~$\Gamma$. Since $\m D\in I$, it follows by~(a) that $\m C\in I$, a contradiction.

(2) Let $\Delta$ be compatible with $I$, and let $\m C\in I$. Then $\neg C\in\Delta$ by the definition of compatibility. In order to obtain $\bx\neg C\in\Delta$, we show that $\m{(\dm C)}\in I$. This is to be expected: if $C$ is excluded at all nodes above~$m$, then no node above $m$ can have a $C$-node above it. By Lemma~\ref{lem:pdcons}(1), $\m{(\dm C)}\tri\m C$ is provable and therefore belongs to~$\Gamma$. Since $\m C\in I$, it follows by~(a) that $\m{(\dm C)}\in I$. By compatibility, $\Delta$ contains $\neg\dm C$, which is equivalent to~$\bx\neg C$.
\end{proof}

We now come to the central lemma. Let $s<t$ be labelled nodes with only one auxiliary node $g'$ between them, and let $g$ be an auxiliary node above~$t$. In the outline, $g'$ and $g$ were called $m'$ and~$m$. Suppose that we have already chosen an ideal $I$ for $s$ and~$g'$ and an ideal $I'$ for $t$ and~$g$. We need an ideal for $s$ and $g$ that satisfies the three requirements from Section~\ref{ssec:idea}. As we have seen there, it is sufficient to consider the smallest ideal $J$ that contains $I$ and all marked expressions in~$I'$, and to show that $J\subseteq I'$. This is what the lemma says, where $\Gamma$ is the label of~$s$ and $\Delta$ is the label of~$t$. Since $t$ is directly above~$g'$, $\Delta$ is compatible with~$I$. For the nodes further down we shall apply the lemma repeatedly, one step at a time.

\begin{lemma}[Main lemma]\label{lem:main}
Let $\Gamma$ and $\Delta$ be maximal consistent sets. Let $I$ be an ideal of~$\Gamma$, let $\Delta$ be compatible with~$I$, and let $I'$ be an ideal of~$\Delta$. Let $J$ be the smallest ideal of\/ $\Gamma$ that contains $I$ and all marked expressions in~$I'$. Then $J\subseteq I'$. In particular, $J$ and $I'$ contain the same marked expressions.
\end{lemma}

\begin{proof}
Let $X\in J$. We have to show that $X\in I'$. By Lemma~\ref{lem:generated}, $X\tri Y\in\Gamma$ for a disjunction $Y$ of elements of $I$ and marked expressions in~$I'$. We collect the elements of $I$ in one disjunction $Z$ and the marked expressions in $I'$ in another disjunction~$\m D$. If there are none of one kind, then we take~$\bot$. Since $I$ and $I'$ are ideals, we have $Z\in I$ and $\m D\in I'$. Moreover, $Y$ and $Z\lor\m D$ have the same disjuncts up to~$\bot$. So $Y\tri(Z\lor\m D)$ is provable by the rule of~$\ILb$, and by~\ref{ax:tr} we obtain $X\tri(Z\lor\m D)\in\Gamma$.

By packet denial, $\m{(\neg(X\tri\m D))}\tri Z\in\Gamma$. Since $Z\in I$ and $I$ is an ideal of~$\Gamma$, it follows that $\m{(\neg(X\tri\m D))}\in I$. Since $\Delta$ is compatible with~$I$, it contains the negation of $\neg(X\tri\m D)$, and hence also $X\tri\m D$. Since $\m D\in I'$ and $I'$ is an ideal of~$\Delta$, it follows that $X\in I'$.

This shows that $J\subseteq I'$. So every marked expression in $J$ belongs to~$I'$. Conversely, $J$ contains all marked expressions in $I'$ by definition.
\end{proof}

\subsection{The construction}\label{ssec:construction}

Let $F$ be an unmarked formula that is not provable in~$\ILb$, let $\Phi$ be the set of its subformulas, and let $n$ be the number of elements of~$\Phi$. In order to prove Theorem~\ref{thm:completeness}, we first construct the two-sorted tree. In Section~\ref{ssec:truth} we define a model on it and show that $F$ is false at the root.

In the outline we treated all formulas alike. But whether $F$ is true at the root only depends on the truth of its subformulas at the nodes of the tree. So all that matters about a labelled node is which formulas in $\Phi$ are true at it. For this there are only finitely many possibilities. Directly above an auxiliary node, one labelled node for each possibility will therefore be enough, and this will allow us to construct a finite tree.

\emph{Types.} The label $\Gamma$ of a node contains for every $A\in\Phi$ either $A$ or~$\neg A$. So it decides all formulas in $\Phi$ at once, like a row of a truth table. We describe this row by the set $\Gamma\cap\Phi$ of all formulas in $\Phi$ that belong to~$\Gamma$, and we call this set the \emph{type} of~$\Gamma$. Since $\Phi$ has $n$ elements, there are at most $2^n$ types. The labels with a given type $u\subseteq\Phi$ are precisely the maximal consistent extensions of the set that consists of all elements of $u$ and all formulas $\neg A$ with $A\in\Phi\setminus u$. We also write $u$ for the conjunction of these formulas. Hence a maximal consistent set contains the formula $u$ if and only if $u$ is its type.

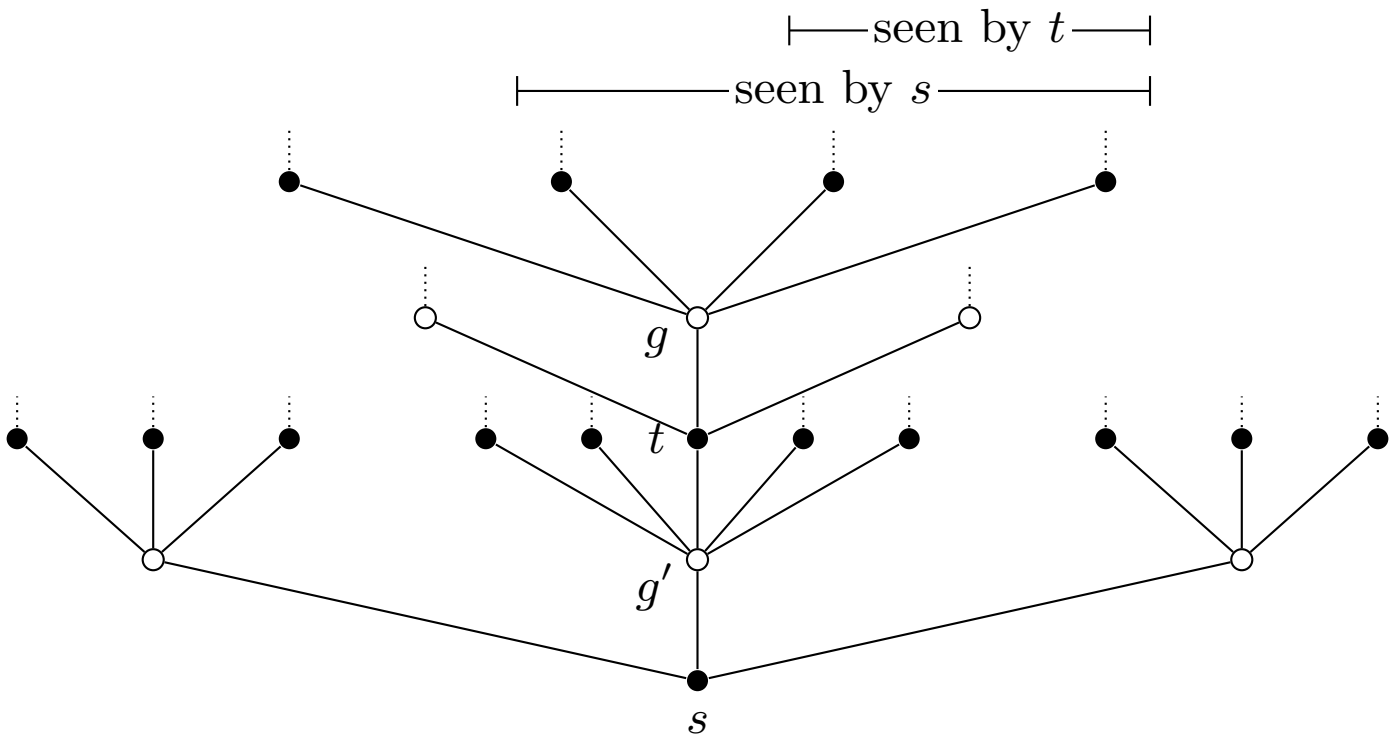
\begin{figure}[t]
	\centering
	\begin{tikzpicture}[>=stealth,
		pt/.style={circle,fill,inner sep=1.4pt},
		aux/.style={circle,draw,fill=white,inner sep=1.4pt},
		lab/.style={font=\footnotesize}]
		% the root s and the auxiliary nodes directly above it
		\node[pt,label={[lab]below:$s$}] (s) at (0,0) {};
		\node[aux] (h1) at (-3.6,0.8) {};
		\node[aux] (h2) at (0,0.8) {};
		\node[lab] at (-0.28,0.62) {$g'$};
		\node[aux] (h3) at (3.6,0.8) {};
		\foreach \i in {1,2,3}{\draw (s)--(h\i);}
		% the points directly above these auxiliary nodes
		\foreach \h/\x in {h1/-4.5,h1/-3.6,h1/-2.7,h2/-1.4,h2/-0.7,h2/0.7,h2/1.4,h3/2.7,h3/3.6,h3/4.5}{
			\node[pt] (b) at (\x,1.6) {};
			\draw (\h)--(b);
			\draw[densely dotted] (b)--(\x,1.88);}
		\node[pt,label={[lab]left:$t$}] (t) at (0,1.6) {};
		\draw (h2)--(t);
		% the auxiliary nodes directly above t
		\node[aux] (k1) at (-1.8,2.4) {};
		\node[aux] (g) at (0,2.4) {};
		\node[lab] at (-0.27,2.24) {$g$};
		\node[aux] (k3) at (1.8,2.4) {};
		\foreach \k in {k1,g,k3}{\draw (t)--(\k);}
		\draw[densely dotted] (k1)--(-1.8,2.75) (k3)--(1.8,2.75);
		% the points directly above g
		  \foreach \x in {-2.7,-0.9,0.9,2.7}{
			\node[pt] (a) at (\x,3.3) {};
			\draw (g)--(a);
			\draw[densely dotted] (a)--(\x,3.65);}
		\draw[|-|] (-1.2,3.9)--(3.0,3.9);
		\node[lab,fill=white,inner sep=1pt] at (0.9,3.9) {seen by $s$};
		\draw[|-|] (0.6,4.3)--(3.0,4.3);
		\node[lab,fill=white,inner sep=1pt] at (1.8,4.3) {seen by $t$};
	\end{tikzpicture}
	\caption{A sketch of the first levels of the tree, where $s$ is the root. Points are drawn as filled circles, and auxiliary nodes as empty ones. Directly above every point there is one auxiliary node for each $B\in\Phi$, and directly above every auxiliary node there is one point for each type that is possible there. The dotted lines indicate that the tree continues. The point with the type $u$ directly above $g$ is seen by $s$ if and only if $u\notin I_s(g)$, and by $t$ if and only if $u\notin I_t(g)$. Since $I_s(g)\subseteq I_t(g)$, $s$ sees all points that $t$ sees. In this example the first point from the left directly above $g$ is hidden from both.}
	\label{fig:group}
\end{figure}

\emph{The tree.} The tree has two kinds of nodes. The \emph{points} are labelled with maximal consistent sets. The other nodes are called \emph{auxiliary}. They have no labels, and they are only needed as the nodes $m$ in~\eqref{eq:truth}. The tree is constructed as follows, beginning with the root; see Figure~\ref{fig:group}.
\begin{itemize}
\item The root is a point, and its label $\Gamma$ contains~$\neg F$. Such a label exists, because $F$ is not provable, so that $\{\neg F\}$ is consistent.
\item Directly above a point $t$ there is one auxiliary node $g$ for every formula $B\in\Phi$. Like the node $m$ in the outline, it will make every formula $A\tri B\in\Phi$ false at $t$ that does not belong to~$\Gamma_t$. For this we put $I_t(g)=\{X:X\tri B\in\Gamma_t\}$. By Lemma~\ref{lem:generated}, this is the smallest ideal of $\Gamma_t$ that contains~$B$. If $A\tri B\notin\Gamma_t$, then $A\notin I_t(g)$, but $B\in I_t(g)$. So $t$ will see an $A$-node above~$g$, but no $B$-node. Since $I_t(g)$ does not depend on~$A$, one node $g$ is enough for all these formulas $A\tri B$.
\item Directly above this node $g$ there is one point for every $u\subseteq\Phi$ with $\m u\notin I_t(g)$. Its label is compatible with $I_t(g)$ and contains $u$ and~$\bx\neg u$. Such a label exists by Lemma~\ref{lem:successor}(1), and its type is~$u$. So all types occur directly above $g$ that are possible there. Indeed, if $\m u\in I_t(g)$, then no set with the type $u$ is compatible with $I_t(g)$, because by Definition~\ref{def:ideal} every compatible set contains~$\neg u$. Some of these points will be hidden from~$t$, namely those with $u\in I_t(g)$, because $t$ must not see a $u$-node above~$g$ if $u$ belongs to~$I_t(g)$. We add them nevertheless, because nodes below $t$ may have to see them.
\end{itemize}
The formula $\bx\neg u$ ensures that the tree is finite. To see this, let $s$ be a point other than the root, and let $u$ be its type. Then $\bx\neg u\in\Gamma_s$, and this formula is equivalent to $\m u\tri\bot$. Hence $\m u$ belongs to all ideals of~$\Gamma_s$. Let $s'$ be a point above $s$ such that only one auxiliary node $g$ lies between them. The label of $s'$ is compatible with $I_s(g)$, and by Lemma~\ref{lem:successor}(2) it contains $\neg u$ and~$\bx\neg u$. Repeating this argument, we see that $\neg u$ belongs to the labels of all points above~$s$. So the type $u$ does not occur again above~$s$, and a branch contains at most $2^n$ points besides the root. Since points and auxiliary nodes alternate, it also contains at most $2^n+1$ auxiliary nodes. Directly above a point there are $n\le2^n$ auxiliary nodes, and directly above an auxiliary node there are at most $2^n$ points. This proves the bounds in the theorem.

\emph{The ideals.} So far we have defined $I_s(g)$ only if $g$ is directly above~$s$. As explained in Section~\ref{ssec:idea}, we need an ideal $I_s(g)$ for every point $s$ below~$g$, and these ideals have to satisfy the three requirements given there. We define them by recursion on the number of points between $s$ and~$g$. If there are such points, let $t$ be the lowest of them, and let $g'$ be the auxiliary node between $s$ and~$t$. So we have $s<g'<t<g$, and $I_s(g')$ and $I_t(g)$ have already been defined. Let $I_s(g)$ be the smallest ideal of $\Gamma_s$ that contains $I_s(g')$ and all marked expressions in~$I_t(g)$, which exists by Lemma~\ref{lem:generated}. We claim that
\begin{equation}\label{eq:ideals}
	I_s(g')\subseteq I_s(g)\subseteq I_t(g) ,
\end{equation}
and that $I_s(g)$ and $I_t(g)$ contain the same marked expressions. The first inclusion holds by definition. The rest holds by the Main Lemma~\ref{lem:main}, which we can apply because the label $\Gamma_t$ was chosen to be compatible with~$I_s(g')$. So the three requirements are satisfied. Repeating this step, we see that the ideals $I_s(g)$ of all points $s$ below $g$ contain the same marked expressions, and that $I_s(g)\subseteq I_{s'}(g)$ whenever $s<s'<g$; see Figure~\ref{fig:group}.

\emph{Which nodes are seen?} Every point except the root is directly above exactly one auxiliary node~$g$. So we have to decide for every auxiliary node~$g$ which points below $g$ see the points directly above~$g$. Let $t$ be a point below~$g$, and let $a$ be the point with the type $u$ directly above~$g$. The label of $a$ contains the formula~$u$. So if $u\in I_t(g)$, then $a$ has to be hidden from~$t$, because $t$ must not see a $u$-node above~$g$. We do not hide any other points from~$t$, and define
\begin{equation}\label{eq:sees}
	tRa\iff u\notin I_t(g) .
\end{equation}
In Section~\ref{ssec:truth} we shall show that $t$ then sees an $A$-node directly above $g$ for exactly those $A\in\Phi$ that do not belong to~$I_t(g)$. For this we need that an ideal contains a formula from $\Phi$ if and only if it contains all types to which this formula belongs. Informally, $A$ is excluded if and only if every truth assignment on $\Phi$ that makes $A$ true is excluded. So for every ideal $I$ and every $A\in\Phi$ we have
\begin{equation}\label{eq:types}
	A\in I\iff u\in I\text{ for all }u\subseteq\Phi\text{ with }A\in u .
\end{equation}
To prove this, first note that if $B\to C$ is provable and $C\in I$, then $B\in I$. Indeed, the rule of $\ILb$ allows us to infer $B\tri C$ from $B\to C$, and $B\in I$ follows from property~(a) in Definition~\ref{def:ideal}. Now let $A\in I$ and $A\in u$. Then $A$ is one of the conjuncts of the formula~$u$. So $u\to A$ is a tautology, and hence $u\in I$. Conversely, suppose that $I$ contains all $u\subseteq\Phi$ with $A\in u$. By property~(b), $I$ also contains their disjunction. Since $A$ implies this disjunction by propositional logic, it follows that $A\in I$. 

Auxiliary nodes are hidden from all nodes. An auxiliary node itself sees a point $a$ if and only if some point above this node sees~$a$. For points, condition \eqref{eq:V} follows from the second inclusion in~\eqref{eq:ideals}, applied one step at a time. Now let $x<y$, let $y$ see~$a$, and let at least one of the nodes $x$ and $y$ be auxiliary. If $y$ is auxiliary, then by definition some point $y'$ above $y$ sees~$a$. If $y$ is a point, let $y'=y$. In both cases $y'$ is a point above $x$ that sees~$a$. So if $x$ is a point, then $x$ sees $a$ by the case of two points, and if $x$ is auxiliary, then $x$ sees $a$ by definition.

\subsection{The truth lemma}\label{ssec:truth}

We define a model on this tree. A letter $p$ is true at a point $t$ if and only if $p\in\Gamma_t$. At the auxiliary nodes all letters are false, but this is irrelevant for the truth of unmarked formulas at the points, because the auxiliary nodes are hidden from all nodes.

\begin{lemma}[Truth lemma]\label{lem:truth}
For every $A\in\Phi$ and every point $t$ we have $t\models A$ if and only if $A\in\Gamma_t$.
\end{lemma}

\begin{proof}
We use induction on~$A$. For letters the claim holds by definition, and for $\bot$ and implications it follows from the properties of maximal consistent sets. It remains to consider a formula $A\tri B$. We first show for every point $t$, every auxiliary node $g$ above $t$, and $C\in\{A,B\}$ that
\begin{equation}\label{eq:realized}
  t\text{ sees a point directly above }g\text{ at which }C\text{ is true}\iff C\notin I_t(g).
\end{equation}
By the induction hypothesis, $C$ is true at a point if and only if $C$ belongs to its type. So by~\eqref{eq:sees} the left-hand side says that directly above $g$ there is a point with a type $u$ such that $C\in u$ and $u\notin I_t(g)$. By~\eqref{eq:types}, the right-hand side says that there is a set $u\subseteq\Phi$ with $C\in u$ and $u\notin I_t(g)$. So the left-hand side implies the right-hand side. For the converse, let $u$ be such a set. We have to show that there is a point with the type $u$ directly above~$g$. Let $t'$ be the point directly below~$g$. By construction, we have to show that $\m u\notin I_{t'}(g)$. Since $u\tri\m u$ is an axiom and $u\notin I_t(g)$, property~(a) in Definition~\ref{def:ideal} yields $\m u\notin I_t(g)$. The ideals $I_t(g)$ and $I_{t'}(g)$ contain the same marked expressions, and hence $\m u\notin I_{t'}(g)$.

\emph{First case: $A\tri B\in\Gamma_t$.} Let $m\ge t$, and suppose that $t$ sees an $A$-node $a$ above~$m$. Then $a$ is a point, because auxiliary nodes are hidden. Let $g$ be the auxiliary node directly below~$a$. Since $m$ is also below~$a$, we have $m\le g$. By~\eqref{eq:realized}, $A\notin I_t(g)$. It follows that $B\notin I_t(g)$, because $A\tri B\in\Gamma_t$ and $B\in I_t(g)$ would imply $A\in I_t(g)$ by property~(a) in Definition~\ref{def:ideal}. By~\eqref{eq:realized}, $t$ sees a $B$-node directly above~$g$. Since $m\le g$, this node is above~$m$. Hence $t\models A\tri B$.

\emph{Second case: $A\tri B\notin\Gamma_t$.} Let $m$ be the auxiliary node that was added directly above $t$ for the formula~$B$. Then $A\notin I_t(m)$, and by \eqref{eq:realized} $t$ sees an $A$-node above~$m$. Suppose that $t$ also sees a $B$-node $b$ above~$m$, and let $g$ be the auxiliary node directly below~$b$. Since $m$ is also below~$b$, we have $m\le g$, and hence $I_t(m)\subseteq I_t(g)$ by the first inclusion in~\eqref{eq:ideals}. Since $B\in I_t(m)$, it follows that $B\in I_t(g)$, in contradiction to~\eqref{eq:realized}. Hence $t\not\models A\tri B$.
\end{proof}

Since $\neg F$ belongs to the label of the root, $F$ is false at the root. This proves Theorem~\ref{thm:completeness}.

\section{Arithmetical completeness}\label{sec:arcompleteness}

In this section we show that for every unmarked formula $A$ that is false at the root of a model on a two-sorted tree there is an arithmetical theory $T$ with $A\notin\IL(T)$. If no nodes are hidden, then this follows from a theorem of Visser on~$\ILP$, which we state first. In order to deal with hidden nodes, we change the presentation of a theory without changing its axioms. This idea goes back to Feferman \cite{Feferman}, and it is used systematically in~\cite{JMV}.

\subsection{Visser's theorem on \texorpdfstring{$\ILP$}{ILP}}\label{ssec:visser}

In this subsection we choose the theory $T_0$ and state Visser's theorem for it. The theorem requires a finitely axiomatized theory that is sufficiently strong. Peano arithmetic is not finitely axiomatizable, and we therefore use the following fragment. Let $I\Sigma_1$ be the fragment of $\PA$ in which induction is restricted to $\Sigma_1$ formulas, that is, to formulas $\exists\vec x\,\theta$ in which all quantifiers of $\theta$ are bounded. This theory is finitely axiomatizable \cite{HP}. The symbols of $\Lang$ that do not belong to the usual language of arithmetic have well-known definitions by bounded formulas \cite[pp.~89--92 and~99]{BussHandbook}. Let $T_0$ be a finite set of $\Lang$-sentences that consists of axioms for $I\Sigma_1$, these definitions, and the axioms of~$\Sb$. The axioms of $\Sb$ already follow from the others, but if we include them, then it is clear that $T_0$ proves them. All sentences in $T_0$ are true in the standard model~$\mathbb N$. As agreed in Section~\ref{ssec:theories}, the finite set $T_0$ is regarded as a theory, and it is an arithmetical theory.

\begin{theorem}[Visser {\cite[\S8]{VisserIL}}]\label{thm:visser}
Let $A$ be an unmarked formula that is not provable in~$\ILP$. Then there is an assignment $\rho$ such that the arithmetical instance $A^\rho$ in $T_0$ is not provable in~$T_0$.
\end{theorem}

This is a special case of Visser's result that $\ILP$ is the interpretability logic of every finitely axiomatized sequential theory $T$ that extends $I\Delta_0+\mathrm{SUPEXP}$ and does not prove any of the sentences $\Box_T\bot,\Box_T\Box_T\bot,\dots$. Here $I\Delta_0$ consists of the basic axioms of arithmetic and induction for bounded formulas, $\mathrm{SUPEXP}$ expresses that iterated exponentiation is total, and a theory is \emph{sequential} if finite sequences of its objects can be coded in it. The theory $T_0$ satisfies these conditions. Indeed, $I\Sigma_1$ proves the totality of all primitive recursive functions \cite[p.~97]{BussHandbook}, and in particular of iterated exponentiation. Sequences of numbers can be coded by numbers. Finally, all theorems of $T_0$ are true. Hence $\bot$ is not provable in~$T_0$, so that $\Box_{T_0}\bot$ is false and therefore not provable either, and so on.

Visser's notion of an interpretation is the same as in Definition~\ref{def:int}; see \cite[\S5.5]{VisserIL}. The details of the formalization, such as the choice of the proof system or the use of $\Box$ as a primitive symbol, are irrelevant, since $T_0$ proves that the usual variants are equivalent. An alternative proof of the theorem was given by Zambella \cite[\S4]{Zambella}.

\subsection{Taking the hidden nodes into account}\label{ssec:arcompl}

\begin{theorem}[Arithmetical completeness]\label{thm:arcompl}
	Let $A$ be an unmarked formula that is false at the root of a model on a two-sorted tree. Then there are an arithmetical theory $T$ and an assignment $\rho$ such that the instance $A^\rho$ in $T$ is not provable in~$T$. Moreover, $T$ has the same axioms as~$T_0$.
\end{theorem}

Let a model on a two-sorted tree be given in which $A$ is false at the root. We cannot apply Visser's theorem to $A$ directly, because $A$ may be provable in~$\ILP$. We therefore let every node see all nodes above it, and we record by new letters which nodes were hidden. By means of these letters, $A$ can be translated into a formula $A^\sharp$ that refers only to the nodes that were seen before, and that is therefore still false at the root. We will show that all theorems of $\ILP$ are true in the new model, so Visser's theorem yields an instance of $A^\sharp$ that is not provable in~$T_0$. But we need an unprovable instance of $A$ itself, and $A$ says nothing about which nodes were hidden. However, we are free to choose the theory. So we put this information into the axioms of a theory~$T$, in such a way that $T_0$ proves the instance of $A$ in $T$ to be equivalent to the instance of $A^\sharp$ in~$T_0$. Then the instance of $A$ is not provable in~$T_0$, and hence not in~$T$, because $T$ will have the same axioms as~$T_0$. We think of the nodes above a node $x$ as the models of $T_0$ from the point of view of~$x$. So $T$ needs additional axioms that are true at all nodes that $x$ saw before, and of which at least one is false at every node that was hidden from~$x$. These axioms must depend on~$x$.

We obtain these axioms from the new letters, which we now choose. For every node $v$ that was hidden from~$x$, we need an axiom that is false at~$v$, but true at all nodes that $x$ saw before. The simplest choice is a formula that is false at $v$ only. We therefore use the new letters as names of the nodes: for every node $v$ we take one letter $q_v$, and we let it be true at $v$ only. Then $\neg q_v$ is such a formula. Let $N_x$ be the conjunction of all formulas $\neg q_v$ such that $v$ was hidden from~$x$. Visser's theorem assigns a sentence to every letter, and hence also to~$N_x$. If this sentence is an axiom from the point of view of~$x$, then only those nodes above $x$ remain at which $N_x$ is true, and these are the nodes that $x$ saw before. So $N_x$ is the axiom that $x$ needs.

However, $N_x$ must not be an axiom from the point of view of the nodes below~$x$. Such a node may have seen nodes that were hidden from~$x$, and $N_x$ would remove them. We therefore add $N_x$ to $T_0$ only under a condition, which holds at $x$ but fails at the nodes below~$x$. What distinguishes $x$ from the nodes below it? In the new model, all nodes below $x$ see~$x$, but $x$ does not see itself. So $\neg q_x$ is true at all nodes that $x$ sees, whereas every node below $x$ sees a node at which $\neg q_x$ is false, namely~$x$. In other words, $T_0$ proves $\neg q_x$ from the point of view of~$x$, but not from the point of view of the nodes below~$x$. This is our condition: we add $N_x$ to $T_0$ if $T_0$ proves~$\neg q_x$.

The remaining nodes do not see $x$ either. So the condition also holds there, and $N_x$ is an axiom from their point of view, too. But it only removes nodes that they did not see before. Indeed, let $u$ be such a node. If $u$ is above~$x$, then by~\eqref{eq:V} all nodes above $u$ that were hidden from $x$ were also hidden from~$u$. If $u$ is neither above nor below~$x$, then no node is above both $u$ and~$x$, and $N_x$ removes no node above~$u$. So for every node, exactly those nodes remain that it saw before.

The condition can be built into the axioms by Craig's trick from Section~\ref{ssec:theories}, as in \cite[Definition~3.1]{JMV}. The additional axioms of $T$ are the sentences $N_x\land\top_w$ such that $x$ is a node and $w$ is a proof of $\neg q_x$ in~$T_0$. We shall apply Visser's theorem in such a way that $T_0$ proves none of the sentences~$\neg q_x$. So in fact there are no such proofs, and $T$ has the same axioms as~$T_0$. But by G\"odel's second incompleteness theorem $T_0$ does not prove this, and from the point of view of~$x$ there is a proof of~$\neg q_x$ and hence an axiom $N_x\land\top_w$.

\begin{proof}
	Let a model on a two-sorted tree be given in which $A$ is false at the root. For every node $x$ we take a new letter~$q_x$. Let the letters of $A$ be true at the same nodes as before, and let $q_x$ be true at $x$ only. Moreover, let every node now see all nodes above it. In this way we obtain a second model on the same tree. As we have seen in Example~\ref{ex:running}, the principle $P$ is true at all of its nodes. By Theorem~\ref{thm:modalsound} and Lemma~\ref{lem:contains}, the same holds for all theorems of $\IL$. Since modus ponens and necessitation preserve truth at all nodes, all theorems of $\ILP$ are true at all nodes of the second model.
	
	\emph{Which nodes are hidden?} In the following, ``hidden'' always refers to the first model. For every node $x$ let $N_x$ be the conjunction of all formulas $\neg q_v$ such that $v$ is hidden from~$x$. So $N_x$ is false exactly at the nodes that are hidden from~$x$. For every set $S$ of nodes let
	\[
	H_S=\bigwedge_{x\in S}\Box\neg q_x\land\bigwedge_{x\notin S}\neg\Box\neg q_x\qquad\text{and}\qquad L_S=\bigwedge_{x\in S}N_x .
	\]
	In the second model, $\Box\neg q_x$ is true at a node $u$ if and only if $x$ is not above~$u$. Hence $H_S$ is true at $u$ if and only if $S$ is the set of all nodes that are not above~$u$. We claim that for this set $S$ the formula $L_S$ describes the nodes that $u$ sees in the first model, that is, for every node $v$ above~$u$
	\begin{equation}\label{eq:seen}
		u\text{ sees }v\text{ in the first model}\iff L_S\text{ is true at }v .
	\end{equation}
	If $v$ is hidden from~$u$, then $N_u$ is false at~$v$. Since $u$ is not above itself, $N_u$ is one of the conjuncts of~$L_S$, and hence $L_S$ is false at~$v$. Conversely, if $L_S$ is false at~$v$, then $v$ is hidden from some $x\in S$. The nodes $u$ and $x$ are both below~$v$, and the nodes below $v$ are linearly ordered. Since $x$ is not above~$u$, it follows that $x\le u$. By~\eqref{eq:V}, $v$ is also hidden from~$u$.
	
	\emph{The translation.} For unmarked formulas that contain only letters from~$A$ we define $p^\sharp=p$, $\bot^\sharp=\bot$ and $(C\to D)^\sharp=(C^\sharp\to D^\sharp)$. The translation of $C\tri D$ refers only to the nodes that are seen in the first model:
	\[
	(C\tri D)^\sharp=\bigwedge_S\Bigl(H_S\to(L_S\land C^\sharp)\tri(L_S\land D^\sharp)\Bigr) ,
	\]
	where $S$ ranges over all sets of nodes. We need all of them, and not only those for which $H_S$ is true at some node, because in arithmetic $H_S$ can also be true for other sets~$S$. We show by induction on $B$ that $B$ is true at a node $u$ in the first model if and only if $B^\sharp$ is true at $u$ in the second one. For letters, $\bot$ and implications this is clear. Let $B$ be $C\tri D$, and let $S$ be the set of all nodes that are not above~$u$. Since $H_S$ is true at $u$ and $H_{S'}$ is false at $u$ for all other sets~$S'$, $B^\sharp$ is true at $u$ if and only if $(L_S\land C^\sharp)\tri(L_S\land D^\sharp)$ is. By~\eqref{eq:seen} and the induction hypothesis, the $C$-nodes that $u$ sees in the first model are exactly the nodes above $u$ at which $L_S\land C^\sharp$ is true in the second one. The same holds for~$D$. By~\eqref{eq:truth}, this proves the claim for~$B$.
	
	\emph{Application of Visser's theorem.} It follows that $A^\sharp$ is false at the root of the second model. We also want $T_0$ to prove none of the instances of the formulas~$\neg q_x$. We therefore apply Visser's theorem to the disjunction of $A^\sharp$ and all formulas $\neg q_x\land\Box\neg q_x$. It is false at the root. Indeed, if $x$ is the root, then $\neg q_x$ is false there, and if $x$ is above the root, then $\Box\neg q_x$ is false there. Hence it is not provable in~$\ILP$, and by Theorem~\ref{thm:visser} there is an assignment $\rho$ such that its instance in $T_0$ is not provable in~$T_0$. From now on, $\neg q_x$, $\Box\neg q_x$, $N_x$, $H_S$, $L_S$ and $B^\sharp$ also denote the instances of these formulas in $T_0$ under~$\rho$. Then $T_0$ does not prove~$A^\sharp$. Moreover, $T_0$ proves none of the sentences~$\neg q_x$. Otherwise it would also prove~$\Box\neg q_x$, by \eqref{eq:boxes} and~\eqref{eq:reflect}, and hence the disjunction.
	
	\emph{The theory.} The axioms of $T$ are the elements of $T_0$ and all sentences $N_x\land\top_w$ such that $x$ is a node and $w$ is a proof of $\neg q_x$ in~$T_0$; see Craig's trick in Section~\ref{ssec:theories}. These axioms are defined by a formula that is $\Delta^b_1$ in~$\Sb$, because $w$ can be read off from the axiom. As we have just seen, there are in fact no such proofs. So $T$ has the same axioms as~$T_0$, and in particular it is an arithmetical theory. We claim that for every set $S$ of nodes
	\begin{equation}\label{eq:hide}
		T_0\text{ proves: if }H_S\text{ is true, then }T\text{ and }T_0+L_S\text{ have the same theorems.}
	\end{equation}
	Let $S$ be given. We argue in~$T_0$ and assume that $H_S$ is true. By~\eqref{eq:boxes}, this means that $T_0$ proves $\neg q_x$ for every $x\in S$, but for no other node~$x$. So for every $x\in S$ the theory $T$ has at least one additional axiom $N_x\land\top_w$, and it has no additional axioms for other nodes~$x$. Since $L_S$ is the conjunction of the sentences $N_x$ with $x\in S$, $T$ proves~$L_S$. Conversely, $T_0+L_S$ proves all additional axioms of~$T$, because the sentences $\top_w$ are valid. Both theories contain the axioms of~$T_0$. So each of them proves the axioms of the other one, and hence they have the same theorems.
	
	\emph{Comparison of the instances.} For every unmarked formula $B$ that contains only letters from~$A$, let $B^\rho$ be the instance of $B$ in~$T$. We show by induction on $B$ that
	\begin{equation}\label{eq:claim}
		T_0\proves B^\rho\leftrightarrow B^\sharp .
	\end{equation}
	If $B$ is a letter or~$\bot$, then $B^\rho$ and $B^\sharp$ are the same sentence. If $B$ is $C\to D$, then the claim follows from the induction hypothesis for $C$ and~$D$. Now let $B$ be $C\tri D$. Then $B^\rho$ is the sentence $\Int(T+C^\rho,\,T+D^\rho)$, and $B^\sharp$ is the conjunction of the sentences $H_S\to G_S$, where $G_S$ is the sentence
	\[
	\Int\bigl(T_0+(L_S\land C^\sharp),\,T_0+(L_S\land D^\sharp)\bigr) .
	\]
	We argue in~$T_0$. Let $S$ be the set of all nodes $x$ for which $\Box\neg q_x$ is true. Then $H_S$ is true, and $H_{S'}$ is false for all other sets~$S'$. Hence $B^\sharp$ is equivalent to~$G_S$. We have to show that $B^\rho$ is also equivalent to~$G_S$. For every sentence $s$ we have
	\begin{align*}
		T+C^\rho\proves s&\iff T\proves C^\rho\to s&&\text{by Proposition~\ref{prop:basic}(1)}\\
		&\iff T_0+L_S\proves C^\rho\to s&&\text{by \eqref{eq:hide}}\\
		&\iff T_0+L_S\proves C^\sharp\to s&&\text{by the induction hypothesis and \eqref{eq:reflect}}\\
		&\iff T_0+(L_S\land C^\sharp)\proves s&&\text{by Proposition~\ref{prop:basic}(1)}.
	\end{align*}
	So $T+C^\rho$ and $T_0+(L_S\land C^\sharp)$ have the same theorems. In the same way we see that $T+D^\rho$ and $T_0+(L_S\land D^\sharp)$ have the same theorems. By~\eqref{eq:int}, whether one theory interprets another only depends on their theorems. Hence $B^\rho$ is equivalent to~$G_S$, and therefore to~$B^\sharp$. This proves~\eqref{eq:claim}.
	
	\emph{Conclusion.} Since $T_0$ does not prove~$A^\sharp$, it does not prove $A^\rho$ by~\eqref{eq:claim} for $B=A$. Since $T$ has the same axioms as~$T_0$, $T$ does not prove $A^\rho$ either.
\end{proof}

As an example, consider the two-sorted tree in Figure~\ref{fig:example}, and let $A$ be the formula~\eqref{eq:Pinstance}, which is false at the root. The only hidden node is $z$, which is hidden from~$x$. So $N_x$ is $\neg q_z$. For all other nodes the conjunction is empty, and we omit these axioms. The remaining additional axioms of $T$ are the sentences $\neg q_z\land\top_w$, where $w$ is a proof of $\neg q_x$ in~$T_0$. In this way we obtain a theory $T$ with the same axioms as $T_0$ such that $A\notin\IL(T)$, although $\IL(T_0)=\ILP$ contains~$A$. In particular, the interpretability logic of a theory is not determined by the set of its axioms. This is possible because $T_0$ cannot prove that the additional axioms do not exist.

\section{The logic of all reasonable theories}\label{sec:all}

In this section we put the previous results together. We first compare the two-sorted trees with the intersections of $\ILM$-frames and $\ILP$-frames, and then we prove Theorem~\ref{thm:A}. Finally, we show that other definitions of $\All$ in the literature yield the same logic.

\subsection{Veltman frames and their intersections}\label{ssec:intersections}

We recall the usual semantics of interpretability logic \cite{dJV,VisserIL}. For a relation $R$ on a set $W$ and $x\in W$ we write $R[x]$ for the set of all $y\in W$ with $xRy$.

\begin{definition}\label{def:frame}
A \emph{Veltman frame} is a triple $\F=(W,R,S)$, where $W$ is a finite nonempty set, $R$ is a transitive irreflexive relation on $W$, and $S$ assigns to every $x\in W$ a reflexive and transitive relation $S_x$ on the set $R[x]$ such that $xRyRz$ implies $yS_xz$. The elements of $W$ are called \emph{points}, and $y$ is \emph{accessible} from $x$ if $xRy$. The frame is an \emph{$\ILM$-frame} if moreover
\begin{equation*}
  yS_xz\ \text{ and }\ zRu\ \text{ imply }\ yRu,\tag{M}\label{eq:M}
\end{equation*}
and an \emph{$\ILP$-frame} if
\begin{equation*}
  xRyRz\ \text{ and }\ zS_xu\ \text{ imply }\ zS_yu.\tag{P}\label{eq:P}
\end{equation*}
\end{definition}

Note that the conclusion of \eqref{eq:P} includes $yRu$, because $S_y$ is a relation on~$R[y]$. The relation $R$ is called the \emph{accessibility relation}. A statement $yS_xz$ is called a \emph{comparison} at $x$, and $z$ is then called a \emph{target} for $y$ at~$x$.

Models on Veltman frames are defined for unmarked formulas as in Definition~\ref{def:truth}, except that $x\models A\tri B$ if and only if for every $y$ with $xRy$ and $y\models A$ there is a $z$ with $yS_xz$ and $z\models B$. It follows that $x\models\Box A$ if and only if $y\models A$ for all $y\in R[x]$. The relation $S_x$ says explicitly which transformations of models are possible, whereas in a tree this is determined by the positions of the nodes. An unmarked formula is \emph{valid} on a frame if it is true at every point of every model on this frame. All theorems of $\IL$ are valid on all Veltman frames. By the results of de Jongh and Veltman \cite{dJV}, $\ILM$ and $\ILP$ consist of the unmarked formulas that are valid on all $\ILM$-frames and on all $\ILP$-frames, respectively.

Now let $N_1=(W,R_1,S^1)$ be an $\ILM$-frame and $N_2=(W,R_2,S^2)$ an $\ILP$-frame with the same points. Their \emph{intersection} is
\[
  N_1\cap N_2=\bigl(W,\;R_1\cap R_2,\;(S^1_x\cap S^2_x)_{x\in W}\bigr).
\]
It follows directly from the definitions that this is again a Veltman frame. We show that, for unmarked formulas, these frames yield the same logic as the two-sorted trees. We begin with the passage from a tree to an intersection. The $\ILP$-frame describes the tree itself, and the $\ILM$-frame takes care of the hidden nodes.

\begin{lemma}\label{lem:tree}
For every model on a two-sorted tree there are an $\ILM$-frame $N_1$ and an $\ILP$-frame $N_2$, whose points are the nodes of the tree, such that with the same valuation of the letters every unmarked formula is true at the same nodes in the model on $N_1\cap N_2$ as in the given model.
\end{lemma}

\begin{proof}
Let $W$ be the set of nodes. We first describe truth in the given model by means of a relation $\preceq$ between the nodes. Then we use this relation to define $N_1$ and~$N_2$, and we show that their intersection has the same truth condition. We write $y\preceq z$ if every node below $y$ is also below~$z$. This relation is reflexive and transitive, and $y<z$ implies~$y\preceq z$. In the given model, $x\models A\tri B$ holds if and only if
\begin{equation}\label{eq:treetruth}
  \text{for every $A$-node $y$ that $x$ sees, $x$ sees a $B$-node $z$ with }y\preceq z .
\end{equation}
Indeed, let $x\models A\tri B$, let $x$ see the $A$-node~$y$, and let $m$ be the node directly below~$y$. By~\eqref{eq:truth}, $x$ sees a $B$-node $z$ above~$m$, and we have $y\preceq z$. Conversely, let \eqref{eq:treetruth} hold, and let $x$ see an $A$-node $y$ above~$m$. Then $x$ sees a $B$-node $z$ with $y\preceq z$, and $z$ is also above~$m$.

\emph{The $\ILP$-frame.} Let $R_2$ be the relation~$<$, and let $S^2_x$ be the restriction of $\preceq$ to the nodes above~$x$. If $x<y<z$ and $z\preceq u$, then $y<u$. This yields~\eqref{eq:P}, and the other conditions are clear.

\emph{The $\ILM$-frame.} The comparisons will again be given by~$\preceq$. So \eqref{eq:M} is satisfied if, whenever $y\preceq y'$, all nodes that are accessible from $y'$ are also accessible from~$y$. We therefore let $yR_1z$ if there is a node $y'$ with $y\preceq y'$ that sees~$z$, and let $S^1_x$ be the restriction of $\preceq$ to~$R_1[x]$. Since $\preceq$ is transitive, $y\preceq z$ and $zR_1u$ imply~$yR_1u$. This yields~\eqref{eq:M}. Moreover, $yR_1z$ implies $y\preceq z$, because $y\preceq y'<z$. It follows that $R_1$ is transitive and that $xR_1yR_1z$ implies~$yS^1_xz$. Finally, $yR_1y$ is impossible, since $y\preceq y'<y$ would imply~$y'<y'$.

\emph{The intersection.} We show that $R_1\cap R_2$ is the relation $R$ of the given tree, that is, that $x$ sees $z$ if and only if $xR_1z$ and $x<z$. Since all comparisons are given by~$\preceq$, the claim then follows from \eqref{eq:treetruth} by induction on the formula. If $x$ sees~$z$, then clearly $xR_1z$ and $x<z$. Conversely, let $x<z$, and let $x\preceq x'$, where $x'$ sees~$z$. Then $x$ and $x'$ are both below~$z$. Here $x'<x$ is impossible, since it would imply $x'<x'$. Hence $x\le x'$, and $x$ sees $z$ by~\eqref{eq:V}.
\end{proof}

For example, consider the frame $N_1\cap N_2=(W,R,S)$ that we obtain from the tree in Figure~\ref{fig:example}. We have $yS_wz$ and $zRu$, but not $yRu$, and we have $wRxRy$ and $yS_wz$, but not $xRz$. Hence this frame satisfies neither \eqref{eq:M} nor~\eqref{eq:P}. The formula \eqref{eq:Pinstance}, which belongs to both $\ILM$ and $\ILP$, is false at~$w$.

For the other direction we use a construction of Visser \cite[\S8.1]{VisserIL}, by which he transforms $\ILP$-frames into trees. Suppose that $y$ is accessible from $x$ in $N_1\cap N_2$. In the tree we need a node $m$ above~$x$ such that the nodes above $m$ that $x$ sees correspond to the common targets of $y$ at $x$ in $N_1$ and~$N_2$. We therefore add an auxiliary node $m$ for~$y$, and above $m$ we add copies of the targets of $y$ in~$N_2$. The $\ILM$-frame $N_1$ decides which of them are seen by~$x$. We only admit targets $z$ with $R_1[z]\subseteq R_1[y]$. This is needed for condition~\eqref{eq:V}, and by~\eqref{eq:M} all common targets of $y$ have this property.

\begin{lemma}\label{lem:unravel}
Let a model on $N_1\cap N_2$ be given, where $N_1$ is an $\ILM$-frame and $N_2$ an $\ILP$-frame, and let $x_0$ be a point. Then there is a model on a two-sorted tree such that an unmarked formula is true at the root if and only if it is true at~$x_0$.
\end{lemma}

\begin{proof}
	Let $N_1=(W,R_1,S^1)$, $N_2=(W,R_2,S^2)$ and $N_1\cap N_2=(W,R,S)$. We construct a tree whose nodes are labelled with points, except for some auxiliary nodes, and we verify condition~\eqref{eq:V}. Then we show that a node with the label $x$ satisfies the same unmarked formulas as the point~$x$. For the root, which has the label~$x_0$, this is the claim.
	
	\emph{The tree.} The construction is similar to that in Section~\ref{ssec:construction}. The root has the label~$x_0$. Directly above a node with the label $x$ there is one auxiliary node for every $y$ with~$xRy$. Directly above the auxiliary node for $y$ there is one node with the label $z$ for every point $z$ with
	\begin{equation}\label{eq:path}
		yS^2_xz\qquad\text{and}\qquad R_1[z]\subseteq R_1[y] .
	\end{equation}
	By~\eqref{eq:M}, this includes all $z$ with~$yS_xz$, and in particular $y$ itself. The tree is finite, because $yS^2_xz$ implies $xR_2z$, so that the labels on a branch form a chain for~$R_2$.
	
	\emph{Which nodes are seen?} Let $a$ be a node with the label~$x$, and let $g$ be the auxiliary node for $y$ directly above~$a$. Of the labelled nodes above~$g$, $a$ sees exactly those whose label $z$ satisfies~$yS_xz$. Auxiliary nodes are hidden from all nodes, and an auxiliary node sees a node if and only if some labelled node above it does. As in Section~\ref{ssec:construction}, it is then sufficient to verify \eqref{eq:V} for labelled nodes, and we can go down one labelled node at a time. So let $b$ be a node with the label $z$ directly above~$g$, and let $b$ see a node $c$ with the label~$u$. Then $y'S_zu$ for some~$y'$, and in particular~$zRu$. By~\eqref{eq:path} we have $yR_1u$, and since $xR_1y$, it follows that~$yS^1_xu$. Moreover, $xR_2zR_2u$ implies $zS^2_xu$, and since $yS^2_xz$, it follows that~$yS^2_xu$. Hence $yS_xu$, and $a$ also sees~$c$.
	
	\emph{Truth.} Let a letter be true at a labelled node if and only if it is true at its label in the given model. At the auxiliary nodes all letters are false. We show by induction that every unmarked formula is true at a labelled node if and only if it is true at its label. We only have to consider $A\tri B$. Let $a$ be a node with the label~$x$.
	
	First let $A\tri B$ be true at~$x$. Let $m\ge a$, and let $a$ see an $A$-node $b$ above~$m$. We have to show that $a$ also sees a $B$-node above~$m$. Let $z$ be the label of~$b$. The node $b$ is above the auxiliary node for some $y$ directly above~$a$, so that $yS_xz$, and in particular~$xRz$. By the induction hypothesis $A$ is true at~$z$. Hence there is a $u$ with $zS_xu$ at which $B$ is true. Let $h$ be the auxiliary node directly below~$b$. We show that there is also a node $c$ with the label $u$ directly above~$h$. Let $v$ be the label of the node directly below~$h$, and let $h$ be the auxiliary node for~$t$. By~\eqref{eq:path} we have $tS^2_vz$ and $R_1[z]\subseteq R_1[t]$. Since the labels on a branch form a chain for~$R_2$, we have $v=x$ or $xR_2vR_2z$. So $zS^2_xu$ implies $zS^2_vu$, in the second case by~\eqref{eq:P}. Hence~$tS^2_vu$. By~\eqref{eq:M} we have $R_1[u]\subseteq R_1[z]\subseteq R_1[t]$. So there is such a node~$c$. Below $c$ there are the same nodes as below~$b$. Hence $c$ is above~$m$ and above the auxiliary node for~$y$, and $a$ sees it because $yS_xzS_xu$. By the induction hypothesis it is a $B$-node. Hence $a\models A\tri B$.
	
	Now let $A\tri B$ be false at~$x$. Then there is a $y$ with $xRy$ at which $A$ is true, whereas $B$ is false at all $z$ with~$yS_xz$. Let $m$ be the auxiliary node for $y$ directly above~$a$. Directly above $m$ there is a node with the label~$y$. By the induction hypothesis it is an $A$-node, and $a$ sees it because~$yS_xy$. However, all nodes above $m$ that $a$ sees have a label $z$ with $yS_xz$, and therefore none of them is a $B$-node. Hence $a\not\models A\tri B$.
\end{proof}

Another description of $\All$ in terms of frames was conjectured by Joosten in \cite[Conjecture~5.1]{GJ-series}; see also \cite[\S3]{Tame}. We do not discuss this conjecture here.

\subsection{Proof of Theorem~\ref{thm:A}}\label{ssec:proofA}

Let $A$ be an unmarked formula. We first show that the following four statements are equivalent: $A$ is provable in~$\ILb$; all arithmetical instances of $A$ are provable in~$\Sb$; $A$ belongs to~$\All$; and $A$ is valid on all intersections $N_1\cap N_2$ of an $\ILM$-frame and an $\ILP$-frame. To do so, we show that the last three statements are true if $A$ is provable in~$\ILb$, and that they are false if it is not.

First suppose that $A$ is provable in~$\ILb$. By Theorem~\ref{thm:arsound}, all arithmetical instances of $A$ are provable in~$\Sb$. Since every arithmetical theory proves the axioms of~$\Sb$, it follows that $A$ belongs to~$\All$. By Theorem~\ref{thm:modalsound}, $A$ is true in all models on two-sorted trees, and hence it is valid on all frames $N_1\cap N_2$ by Lemma~\ref{lem:unravel}.

Now suppose that $A$ is not provable in~$\ILb$. By Theorem~\ref{thm:completeness}, $A$ is false at the root of a model on a two-sorted tree. By Theorem~\ref{thm:arcompl}, there is an arithmetical theory $T$ such that some instance of $A$ in $T$ is not provable in~$T$. So $A$ does not belong to~$\All$. This instance is not provable in $\Sb$ either, because $T$ proves the axioms of~$\Sb$. Finally, by Lemma~\ref{lem:tree} there is a frame $N_1\cap N_2$ on which $A$ is not valid.

The \emph{finite model property} means that every formula that does not belong to $\All$ fails on a finite Veltman frame on which all formulas in $\All$ are valid. As we have just seen, there is always such a frame of the form $N_1\cap N_2$.

In order to prove decidability, let $n$ be the number of subformulas of~$A$. We claim that $A$ belongs to $\All$ if and only if it is true in all models on two-sorted trees in which every branch has at most $2^{n+1}+2$ nodes and at most $2^n$ nodes are directly above any given node. If $A$ belongs to $\All$, then it is provable in~$\ILb$, and by Theorem~\ref{thm:modalsound} it is true in all these models. Otherwise it is false in one of them by Theorem~\ref{thm:completeness}. Up to isomorphism there are only finitely many two-sorted trees of this size, and only the letters that occur in $A$ are relevant. Hence the condition can be checked by an algorithm. \qed

\begin{remark}\label{rem:marked}
The arithmetical soundness of $\ILb$ (Theorem~\ref{thm:arsound}) holds for all formulas of the two-sorted language, whereas Theorems \ref{thm:completeness} and~\ref{thm:arcompl} are restricted to unmarked formulas. An arithmetical completeness theorem for all formulas would yield that $\GL$ is the provability logic of~$\Sb$. To our knowledge it is an open problem whether this is true; see \cite[\S1]{JV}. We now explain this connection.

Let $A$ be a formula of provability logic, that is, a formula that is built from letters and $\bot$ by means of $\to$ and~$\Box$. Let $A'$ be the result of replacing $\Box$ by $\bx$ in~$A$. By \eqref{eq:boxes} and induction on~$A$, the instances of $A'$ are equivalent in $\Sb$ to the sentences that are obtained from $A$ if $\Box$ is read as provability in~$\Sb$.

If $A$ is not provable in $\GL$, then $A'$ is not provable in~$\ILb$. Indeed, $A$ is then false at some point of a model on a finite set $W$ with a transitive and irreflexive relation~$R$ \cite[Theorem~3.6]{Solovay}. If we replace the points by the finite sequences $(x_0,\dots,x_k)$ with $x_0R\cdots Rx_k$ that begin with this point, we see that we may assume that $W$ is a finite tree, where $xRy$ means that $y$ is above~$x$. So $W$ is a two-sorted tree in which every node sees all nodes above it, and $\bx$ is evaluated by means of~$R$. Hence $A'$ is false at some node, whereas all theorems of $\ILb$ are true at all nodes.

Now suppose that $\ILb$ were complete in the following sense. For every formula of the two-sorted language that is not provable in $\ILb$ there is an arithmetical theory $T$ in the language $\Lang$ such that some instance of the formula in $T$ is not provable in~$T$. If $A$ is not provable in~$\GL$, then we could apply this to~$A'$. The instance of $A'$ would not be provable in $\Sb$ either, because $T$ proves the axioms of~$\Sb$. Since all theorems of $\GL$ are valid for $\Sb$ by \eqref{eq:reflect} and Proposition~\ref{prop:basic}, $\GL$ would be the provability logic of~$\Sb$.
\end{remark}

\subsection{Other definitions of \texorpdfstring{$\mathrm{IL}(\mathrm{All})$}{IL(All)}}\label{ssec:robust}

Up to the choice of the language, we have used the class of theories from \cite[pp.~2--5]{GJ-series}. Other authors use different classes, and the question of which theories should be called reasonable is part of the problem; see \cite[\S1]{JMV}. We now show that several variants from the literature yield the same logic. In all of them a theory is given by a formula that defines the set of its axioms, as in Definition~\ref{def:theory}.

Many theories, for instance set theories, do not refer to natural numbers directly. One therefore considers pairs $(T,N)$, where $T$ is a theory in an arbitrary finite relational language and $N$ is an interpretation of $\Sb$ in~$T$. The interpretation $N$ specifies the natural numbers; see \cite[\S1.2]{JV} and also \cite{JMV,Tame,VisserIL}. We call such a pair a \emph{theory with designated numbers}. An assignment $\rho$ maps letters to $\Lang_T$-sentences. The instances of unmarked formulas are defined as in Definition~\ref{def:instance}, but with
\[
  (A\tri B)^\rho=\Int(T+A^\rho,T+B^\rho)^N .
\]
An unmarked formula belongs to the interpretability logic of $(T,N)$ if all its instances are provable in~$T$. An arithmetical theory $T$ in our sense is identified with the pair $(T,\iota)$, where $\iota$ is the identity translation. This is possible because every sentence is equivalent to its translation under~$\iota$. By induction on the formula, the instances in $T$ and in $(T,\iota)$ are then equivalent in~$\Sb$.

Some authors impose additional conditions on the theories. For example, the theories are required to be sequential \cite[\S1.2]{JV}, to prove only true $\Sigma_1$ sentences \cite[p.~258]{deRijke}, or to contain the theory $I\Delta_0+\Omega_1$ \cite{GJ-R,VisserIL}. This theory extends $I\Delta_0$ by the totality of the function $2^{|x|^2}$.

\begin{theorem}\label{thm:robust}
Let $\Kclass$ be a class of theories with designated numbers that contains all arithmetical theories with the same axioms as the theory~$T_0$ from Section~\ref{ssec:visser}. Then $\All$ is the intersection of the interpretability logics of the elements of~$\Kclass$.
\end{theorem}

The theory $T_0$ is sequential, its axioms are true, and it proves the axioms of $I\Delta_0+\Omega_1$. Since these properties depend only on the axioms, the theorem applies to the class of all theories with designated numbers, and to the subclasses defined by one or several of the conditions above.

\begin{proof}
Let $A$ be an unmarked formula. If $A\notin\All$, then $A$ is not provable in $\ILb$ by Theorem~\ref{thm:A}. By Theorems \ref{thm:completeness} and \ref{thm:arcompl} there is an arithmetical theory $T$ with the same axioms as~$T_0$ such that $A\notin\IL(T)$. This theory belongs to~$\Kclass$, and hence $A$ does not belong to the intersection.

Conversely, let $A\in\All$, let $(T,N)$ be a theory with designated numbers, and let $\rho$ be an assignment. We have to show that $T$ proves~$A^\rho$. By Theorem~\ref{thm:A}, $A$ is provable in~$\ILb$, and we want to proceed as in the proof of Theorem~\ref{thm:arsound}. There we used that $T$ contains~$\Sb$, and hence that $T+B^\rho$ interprets $\Sb+B^\rho$. Now $T$ only proves the translations of the axioms of $\Sb$ under~$N$. In place of $\Sb+B^\rho$ we therefore use a theory $\Sb+B^*$, where $B^*$ is a sentence whose translation under $N$ is equivalent to $B^\rho$ in~$T$. Then $T+B^\rho$ interprets $\Sb+B^*$ by means of~$N$.

For a letter~$p$, the sentence $p^\rho$ need not be equivalent to the translation of an arithmetical sentence. We therefore take $p$ itself as a new symbol and translate it by~$p^\rho$. More precisely, we fix a derivation of $A$ in~$\ILb$ and regard the letters that occur in it as $0$-ary relation symbols. We add them to the language of~$T$, together with the symbols of $\Lang$ that do not belong to it, but we do not add any axioms. So $\Sb$ can be regarded as a theory in the language of~$T$, as in Section~\ref{ssec:language}. For sentences $\varphi$ and $\psi$ of the original language, $\Sb$ proves that the new symbols affect neither whether $T$ proves $\varphi$ nor whether $T+\varphi$ interprets $T+\psi$. Indeed, we can replace them by~$\bot$ in every proof. Hence $T+\varphi$ interprets the same theory in the larger language, where the new symbols are translated by~$\bot$. The converse is clear, the same holds for~$T+\psi$, and interpretations can be composed. We extend $N$ to the whole language: every letter $p$ is translated by~$p^\rho$, and all other symbols outside~$\Lang$ are translated by~$\bot$. Then $T$ still proves the translations of the finitely many elements of $(\Sb)^+$ from Definition~\ref{def:packet}. Hence there is a packet with the translation~$N$, and by the proof of Lemma~\ref{lem:packet}, $\Sb$ proves that $N$ is an interpretation of $\Sb$ in~$T$.

For all formulas $B$ that contain only these letters, we define $B^*$ in the same way as $B^\rho$ in Definition~\ref{def:instance}, except that $p^*=p$ for letters, and that a formula~$B$, used as an expression, stands for the theory $T+(B^*)^N$. So $\m B$ stands for $\Sb+B^*$. We show by induction that $T$ proves $(B^*)^N\leftrightarrow B^\rho$ if $B$ is unmarked. For letters, $\bot$ and implications this is clear. If $B$ is $C\tri D$, then by the induction hypothesis and the remark after Proposition~\ref{prop:basic}, $\Sb$ proves that $B^*$ is equivalent to $\Int(T+C^\rho,T+D^\rho)$, where it does not matter in which of the two languages $T$ is taken. Hence $T$ proves the translation of this equivalence under~$N$, and this is the claim.

So it is sufficient to show that $\Sb$ proves~$A^*$, because then $T$ proves $(A^*)^N$ and hence~$A^\rho$. We show by induction that $\Sb$ proves $B^*$ for all formulas $B$ in the derivation. We need two facts from Section~\ref{ssec:language}: \eqref{eq:joins}, and the second equivalence in \eqref{eq:boxes}, which now says that $(\bx B)^*$ is equivalent to $\Box_{\Sb}B^*$. They are proved as before, because $N$ commutes with the connectives and $T$ refutes~$\bot^N$. So the proof is the same as for Theorem~\ref{thm:arsound}, except for the two places where we used that $T$ contains~$\Sb$. The first one is the rule. Here we need: if $\Sb$ proves $B^*\to C^*$, then $T$ proves $(B^*)^N\to(C^*)^N$. This holds because $N$ is an interpretation of $\Sb$ in~$T$. The second one is the axiom~\ref{ax:inc}, whose instance for $B$ now says that $T+(B^*)^N$ interprets $\Sb+B^*$. We argue in~$\Sb$. If $\Sb+B^*$ proves~$s$, then $\Sb$ proves $B^*\to s$. Hence $T$ proves $(B^*)^N\to s^N$, and $T+(B^*)^N$ proves~$s^N$. So $N$ is such an interpretation.
\end{proof}

\begin{remark}\label{rem:variants}
The following variants of the definition also yield the logic~$\All$.

(a) \emph{Other notions of interpretability.} In \cite{JV} interpretability is defined by the condition that the translations of all \emph{axioms} are provable, where the logical sentences from Definition~\ref{def:packet} have to be included. In \cite{VisserFormalization} it is required in addition that interpretations are
\emph{smooth}, which means that for every bound on the axioms of the interpreted theory there is a common bound for the proofs of their translations. In the presence of $B\Sigma_1$, the scheme of collection for $\Sigma_1$ formulas, both notions are provably equivalent to ours \cite[Theorem~1]{Joosten}. By induction on $A$ it follows that, in a theory that proves $B\Sigma_1$, the instances of $A$ with respect to the different notions are provably equivalent. Since $T_0$ proves $B\Sigma_1$, Theorem~\ref{thm:robust} can be applied to the class of all theories that prove $B\Sigma_1$ for their designated numbers, and also to the smaller class that is considered in~\cite{JV}. We do not treat these notions for theories that do not prove $B\Sigma_1$.

(b) \emph{Sets of axioms defined by $\Sigma^b_1$ formulas.} In \cite[p.~85]{VisserFormalization} the formula $\Ax_T$ is only required to be $\Sigma^b_1$. This makes no difference. Let $T'$ be the theory whose axioms are the sentences $\varphi\land\top_w$ such that $w$ is a witness for $\Ax_T(\varphi)$ in the sense of \cite[pp.~127--128]{BussHandbook}. The axioms of $T'$ are given by a formula that is $\Delta^b_1$ in~$\Sb$. Moreover, $\Sb$ proves that $T$ and $T'$ have the same theorems. Here one uses the scheme of replacement for $\Sigma^b_1$ formulas, which is provable in $\Sb$ \cite[p.~109]{BussHandbook}, in order to find witnesses for all axioms that occur in a given proof. It follows that $T$ and $T'$ have the same interpretability logic.

(c) \emph{The usual language of arithmetic.} In \cite{GJ-R,GJ-series} the theories are based on the usual language of arithmetic instead of~$\Lang$. The additional symbols of $\Lang$ are then regarded as abbreviations, that is, $N$ is the translation that replaces them by their definitions. By Theorem~\ref{thm:robust}, all formulas in $\All$ belong to the interpretability logics of these theories. Conversely, the formulas that do not belong to $\All$ can also be refuted by theories in this language. To see this, we replace $T_0$ in Section~\ref{sec:arcompleteness} by a finite set of axioms for $I\Sigma_1$ in the usual language. Visser's theorem also holds for this theory, and the proof of Theorem~\ref{thm:arcompl} remains the same.
\end{remark}

\section{Non-finite axiomatizability in the usual language}\label{sec:letters}

In this section we prove Theorem~\ref{thm:B}. For every $n\ge1$ we define a formula $\Psi_n\in\All$ and a finite Veltman frame $K_n$ on which $\Psi_n$ is not valid. By Theorem~\ref{thm:A}, $K_n$ cannot be an intersection of an $\ILM$-frame and an $\ILP$-frame, because all formulas in $\All$ are valid on these frames. But it becomes such an intersection if one of $n$ particular comparisons is omitted. If a model with few letters is given, then one of these comparisons can be omitted without changing any truth values. Therefore all formulas in $\All$ with at most $k$ propositional letters are valid on $K_n$ if $n\ge2^k$. It follows that $\Psi_n$ is not derivable from such formulas.

\subsection{The formulas}\label{ssec:psi}

The formulas $\Psi_n$ generalize the formula \eqref{eq:psi1} from the introduction. For $n\ge1$ let
\begin{equation}\label{eq:psi}
	\begin{aligned}
		E_{n+1}&=\neg p_n,\\
		E_i&=(p_i\tri p_{i-1})\to\Box E_{i+1}\qquad(1\le i\le n),\\
		\Psi_n&=(p_0\tri\Diamond p_n)\to\Box E_1 .
	\end{aligned}
\end{equation}
For $n=1$ this is \eqref{eq:psi1} with $p_0,p_1$ in place of $p,q$, and
\[
  \Psi_2=(p_0\tri\Diamond p_2)\to\Box\bigl((p_1\tri p_0)\to\Box\bigl((p_2\tri p_1)\to\Box\neg p_2\bigr)\bigr).
\]

The formula $\Psi_n$ can be understood in the same way as \eqref{eq:psi1}. We write $p_i$ also for the sentence that is assigned to this letter. The first premise says that $T+p_0$ interprets $T+\Con(T+p_n)$, and the other premises say that $T+p_i$ interprets $T+p_{i-1}$ for $i=1,\dots,n$. If all these statements were given at the same level, then $T+p_n$ would interpret $T+\Con(T+p_n)$ by composition, and it would be inconsistent. However, each premise is stated within the scope of one more box than the preceding one, and the earlier premises need not be provable in~$T$. We therefore replace the first premise by its consequence that $T+p_0$ interprets the finitely axiomatized theory $\Sb+\Con(T+p_n)$. This statement implies its own provability. So it is available at the next level, where the second premise yields the same statement for $T+p_1$, which again implies its own provability, and so on. At the last level we obtain that $T+p_n$ interprets $\Sb+\Con(T+p_n)$, and hence it is inconsistent.

\begin{lemma}\label{lem:psi}
$\Psi_n\in\All$ for all $n\ge1$.
\end{lemma}

\begin{proof}
For $0\le i\le n$ let $D_i$ be the formula $p_i\tri\m{(\Diamond p_n)}$. We show by induction on $n-i$ that
\begin{equation}\label{eq:psistep}
	D_i\to\Box E_{i+1}
\end{equation}
is provable in $\ILb$. For $i=n$ this is Lemma~\ref{lem:second}. Let $i<n$. By \ref{ax:tr}, $D_i$ and $p_{i+1}\tri p_i$ imply $D_{i+1}$, and by the induction hypothesis $D_{i+1}$ implies $\Box E_{i+2}$. Hence $D_i$ implies $E_{i+1}$, and by Lemma~\ref{lem:basic}(2) $\Box D_i$ implies $\Box E_{i+1}$. Since the target of $D_i$ is marked, $D_i$ implies $\Box D_i$ by Lemma~\ref{lem:pdcons}(2) and Lemma~\ref{lem:basic}(2). This proves~\eqref{eq:psistep}.

By \ref{ax:inc} and \ref{ax:tr}, $p_0\tri\Diamond p_n$ implies $D_0$, and by \eqref{eq:psistep} $D_0$ implies $\Box E_1$. This shows that $\Psi_n$ is provable in~$\ILb$. By Theorem~\ref{thm:A}, $\Psi_n\in\All$.
\end{proof}

\subsection{The frames}\label{ssec:Kn}

The frame $K_n$ contains a chain $r_0,\dots,r_n$. The premises of $\Psi_n$ will be true at the points of this chain, one after the other, while the conclusion $\Box\neg p_n$ fails at~$r_n$. The other points $c_{-1},c_0,\dots,c_n$ serve as sources and targets of the comparisons: $p_h$ will be true at $c_h$ only, and $\Diamond p_n$ will be true at~$c_{-1}$.

\begin{definition}\label{def:Kn}
	Let $n\ge1$. The points of the frame $K_n$ are, in this order,
	\[
	r_0,\dots,r_n,\ c_{-1},c_0,\dots,c_n .
	\]
	Every $r_i$ has access to all points that come after it in the list, $c_{-1}$ has access only to~$c_n$, and $c_0,\dots,c_n$ have access to no point. For $y,z\in R[x]$ let $yS_xz$ if $y=z$ or if $y$ comes before $z$ in the list. In addition, let $c_iS_{r_i}c_{i-1}$ for $0\le i\le n$.
\end{definition}

\begin{figure}[ht]
	\centering
	\begin{tikzpicture}[>=stealth,
		pt/.style={circle,fill,inner sep=1.4pt},
		lab/.style={font=\footnotesize}]
		\node[pt,label={[lab]left:$c_2$}] (c2) at (0,1.5) {};
		\node[pt,label={[lab]above:$c_1$}] (c1) at (2.6,1.5) {};
		\node[pt,label={[lab]above:$c_0$}] (c0) at (5.2,1.5) {};
		\node[pt,label={[lab]right:$c_{-1}$}] (cm) at (7.8,1.5) {};
		\node[pt,label={[lab]below:$r_2$}] (r2) at (3.9,0) {};
		\node[pt,label={[lab]below:$r_1$}] (r1) at (2.2,0) {};
		\node[pt,label={[lab]below:$r_0$}] (r0) at (0.5,0) {};
		\draw[->] (r0)--(r1);
		\draw[->] (r1)--(r2);
		\draw[->] (r2)--(c2);
		\draw[->] (r2)--(c1);
		\draw[->] (r2)--(c0);
		\draw[->] (r2)--(cm);
		\draw[->] (cm) to[bend right=27] (c2);
		\draw[->,dashed] (c2)--node[lab,above]{$S_{r_2}$}(c1);
		\draw[->,dashed] (c1)--node[lab,above]{$S_{r_1}$}(c0);
		\draw[->,dashed] (c0)--node[lab,above]{$S_{r_0}$}(cm);
	\end{tikzpicture}
	\caption{The frame $K_2$. Solid arrows generate the relation $R$ by transitivity. The dashed arrows are the comparisons $c_iS_{r_i}c_{i-1}$. The other comparisons are omitted.}
	\label{fig:K2}
\end{figure}
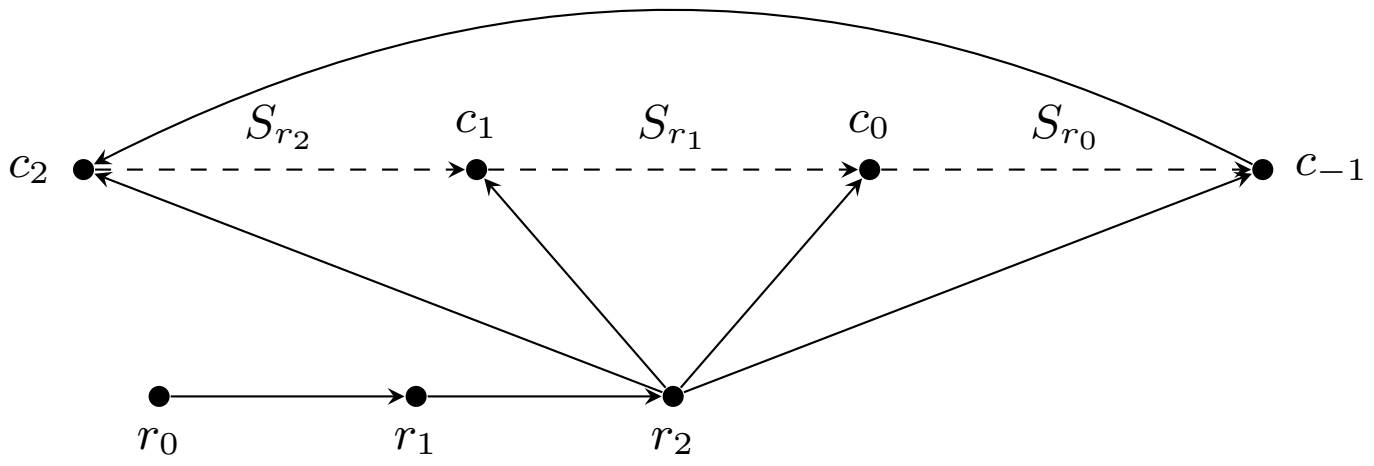

The comparisons $c_iS_{r_i}c_{i-1}$, which are shown in Figure~\ref{fig:K2} for $n=2$, correspond to the premises of~$\Psi_n$. The other comparisons ensure that $K_n$ and the $\ILM$-frame in the proof of Lemma~\ref{lem:cut} are Veltman frames.

We verify that $K_n$ is a Veltman frame. If $yRz$, then $y$ comes before $z$ in the list. Hence $R$ is irreflexive. The other conditions are trivial for $x=c_h$, because $c_h$ has access at most to~$c_n$, which has access to no point. Now let $x=r_i$. If $xRyRz$, then $y$ comes after $x$ and $z$ comes after~$y$, so that $xRz$ and~$yS_xz$. The relation $S_x$ is a linear order on $R[x]$, except that the neighbouring points $c_{i-1}$ and $c_i$ are related in both directions. Hence it is transitive.

\begin{lemma}\label{lem:psifails}
	Consider a model on $K_n$ in which $p_h$ is true at $c_h$ only, for $0\le h\le n$. Then $\Psi_n$ is false at~$r_0$.
\end{lemma}

\begin{proof}
	The formula $p_0\tri\Diamond p_n$ is true at $r_0$, since $c_0S_{r_0}c_{-1}$ and $c_{-1}Rc_n$. For $1\le i\le n$ the formula $p_i\tri p_{i-1}$ is true at $r_i$, since $c_iS_{r_i}c_{i-1}$. However, $\Box\neg p_n$ is false at $r_n$, since $r_nRc_n$. Hence $E_n$ is false at~$r_n$. As $r_iRr_{i+1}$, it follows successively that $E_{n-1},\dots,E_1$ are false at $r_{n-1},\dots,r_1$, and that $\Psi_n$ is false at~$r_0$.
\end{proof}

Why is $K_n$ not the intersection of an $\ILM$-frame and an $\ILP$-frame? The reason is the cycle that is formed by the dashed arrows and the arrow from $c_{-1}$ to $c_n$ in Figure~\ref{fig:K2}. These relations would hold in both frames. In the $\ILM$-frame, $c_0S_{r_0}c_{-1}$ and $c_{-1}Rc_n$ would imply by \eqref{eq:M} that $c_0$ has access to~$c_n$. In the same way this would follow for $c_1,\dots,c_n$, one after the other, which is impossible for $c_n$ itself. In the $\ILP$-frame, $r_nRc_{-1}Rc_n$ and $c_nS_{r_n}c_{n-1}$ would imply by \eqref{eq:P} that $c_{-1}$ has access to~$c_{n-1}$. In the same way it would then have access to $c_{n-2},\dots,c_0$ and to itself, which is also impossible. If we interrupt the cycle by deleting a comparison $c_iS_{r_i}c_{i-1}$ with $i<n$, then \eqref{eq:M} only requires that $c_0,\dots,c_{i-1}$ have access to~$c_n$, and \eqref{eq:P} only requires that $c_{-1}$ has access to $c_{n-1},\dots,c_i$. With these additional accessibilities we obtain an intersection of the required form.

\begin{lemma}\label{lem:cut}
	Let $0\le i<n$, and let $K_{n,i}$ be the frame that arises from $K_n$ if the comparison $c_iS_{r_i}c_{i-1}$ is deleted. Then all formulas in $\All$ are valid on~$K_{n,i}$.
\end{lemma}

\begin{proof}
	Let $L=\{c_{-1},\dots,c_{i-1}\}$ and $H=\{c_i,\dots,c_n\}$. The deleted comparison was the only one that leads from $H$ to~$L$. Indeed, for $j\neq i$ the points $c_j$ and $c_{j-1}$ belong to the same set, and the other comparisons follow the order of the list. So for all comparisons $yS_xz$ of $K_{n,i}$ we have
	\begin{equation}\label{eq:Erel}
		y\in H\ \text{ implies }\ z\in H .
	\end{equation}
	Moreover, $S_{r_i}$ is now the order of the list. Hence $K_{n,i}$ is a Veltman frame. By Theorem~\ref{thm:A} it is sufficient to show that it is the intersection of an $\ILM$-frame $N_1=(W,R_1,S^1)$ and an $\ILP$-frame $N_2=(W,R_2,S^2)$, where $W$ is the set of points of~$K_n$.
	
	\emph{The accessibility relations.} We obtain $R_1$ from $R$ by giving all points in $L$ access to~$c_n$, and $R_2$ by giving $c_{-1}$ access to all points in~$H$. The pairs that are new in $R_1$ start at one of the points $c_0,\dots,c_{i-1}$, and those that are new in $R_2$ start at~$c_{-1}$. Hence $R_1\cap R_2=R$. In both relations a point has access only to points that come after it in the list. So they are irreflexive. The points $c_h$ have access only to points in~$H$, and these have access to no point. So if $xR_1yR_1z$ or $xR_2yR_2z$, then $x$ is one of the points~$r_j$, and $z$ comes after it. Hence both relations are transitive.
	
	\emph{The $\ILM$-frame.} Let $S^1_x$ be the relation $S_x$ of $K_{n,i}$ if $x$ is one of the points~$r_j$, and the identity on $R_1[x]$ otherwise. If $xR_1yR_1z$, then $x$ is one of the points $r_j$ and $y$ comes before~$z$, so that $yS^1_xz$. Hence $N_1$ is a Veltman frame. For \eqref{eq:M} let $yS^1_xz$. We have to show that $R_1[z]\subseteq R_1[y]$. This is clear if $y=z$. Otherwise $yS_xz$ holds in~$K_{n,i}$. If $y$ is one of the points $r_j$, then $z$ comes after~$y$, and $y$ has access to all points that come after it. If $y\in L$, then $R_1[y]=\{c_n\}$, and $z$ has access at most to~$c_n$. If $y\in H$, then $z\in H$ by~\eqref{eq:Erel}, and $R_1[z]$ is empty.
	
	\emph{The $\ILP$-frame.} As in the proof of Lemma~\ref{lem:tree}, let $yS^2_xz$ for $y,z\in R_2[x]$ if every point that has access to $y$ in $N_2$ also has access to~$z$. This relation is reflexive and transitive. Since $R_2$ is transitive, $xR_2yR_2z$ implies $yS^2_xz$. Hence $N_2$ is a Veltman frame. For \eqref{eq:P} let $xR_2yR_2z$ and $zS^2_xu$. Then $y$ has access to $z$ and hence also to~$u$, and it follows that $zS^2_yu$.
	
	\emph{The intersection.} Since $S_x$ is the restriction of $S^1_x$ to $R[x]$ and $R=R_1\cap R_2$, it remains to show that $yS_xz$ implies $yS^2_xz$. Let $w$ have access to $y$ in~$N_2$. If $w$ is one of the points $r_j$, then $y$ comes after $w$, and so does~$z$, because $z$ comes before $y$ only if both are points~$c_h$. If $w=c_{-1}$, then $y\in H$, and hence $z\in H$ by~\eqref{eq:Erel}. In both cases $w$ has access to~$z$. So $N_1\cap N_2=K_{n,i}$.
\end{proof}

\subsection{Formulas with few letters}\label{ssec:few}

If only a few letters are considered in a model on $K_n$, then two of the points $c_0,\dots,c_n$ satisfy the same letters. In this case one of the comparisons $c_iS_{r_i}c_{i-1}$ can be omitted without changing the truth values, and $K_n$ can be replaced by one of the frames~$K_{n,i}$.

\begin{lemma}\label{lem:few}
Let $k\ge0$ and $n\ge2^k$. Then all formulas in $\All$ that contain at most $k$ propositional letters are valid on~$K_n$.
\end{lemma}

\begin{proof}
Let $A\in\All$ contain at most $k$ letters, and consider a model on~$K_n$. Since $n+1>2^k$, there are $i<h$ in $\{0,\dots,n\}$ such that the same letters of $A$ are true at $c_i$ and at~$c_h$. We consider the model on $K_{n,i}$ in which the letters are true at the same points as in the given model. We claim that every subformula $B$ of $A$ is true at the same points in both models. By Lemma~\ref{lem:cut}, $A$ is true at all points of the model on $K_{n,i}$, and therefore it is also true at all points of the model on~$K_n$.

The claim is proved by induction on $B$. The two frames differ only in the comparison $c_iS_{r_i}c_{i-1}$. Hence we only have to consider the case that $B$ is $C\tri D$ and that $B$ is evaluated at~$r_i$. By the induction hypothesis, $C$ and $D$ are true at the same points in both models. If $B$ is true at $r_i$ in the model on $K_{n,i}$, then it is also true there in the model on~$K_n$, because $K_n$ has more comparisons.

Conversely, suppose that $B$ is true at $r_i$ in the model on~$K_n$. Since $c_i$ is the only point whose targets at $r_i$ are different in the two frames, we only have to consider~$c_i$. So let $C$ be true at~$c_i$. We have to find a target of $c_i$ in $K_{n,i}$ at which $D$ is true. The points $c_i$ and $c_h$ have access to no point. Hence the truth value of $C$ at these points depends only on the letters of $A$ that are true there, and $C$ is also true at~$c_h$. By assumption there is a point $z$ with $c_hS_{r_i}z$ at which $D$ is true. Since $h>i$, this point is some $c_l$ with $l\ge h$. Hence $l>i$, and $c_iS_{r_i}c_l$ also holds in~$K_{n,i}$.
\end{proof}

\begin{proof}[Proof of Theorem~\ref{thm:B}]
Let $n=2^k$. By Lemma~\ref{lem:psi} the formula $\Psi_n$ belongs to $\All$, and by Lemma~\ref{lem:psifails} it is not valid on~$K_n$. The set of all formulas that are valid on $K_n$ contains $\IL$ and is closed under substitution, modus ponens and necessitation. By Lemma~\ref{lem:few} it contains all formulas in $\All$ with at most $k$ letters. Hence it contains all formulas that are derivable from $\IL$ and the substitution instances of these formulas, and $\Psi_n$ is not derivable from them.

Since a finite set of schemes contains only finitely many letters, it follows that $\All$ is not finitely axiomatizable over~$\IL$.
\end{proof}

\section{Conclusion}\label{sec:conclusion}

In this paper we have characterized the interpretability logic $\All$ of all reasonable arithmetical theories, and we have thus solved the problem that was raised by Visser~\cite{VisserIL}. By Theorem~\ref{thm:A}, this logic can be described in three ways. First, it consists of the unmarked theorems of the two-sorted logic $\ILb$. This logic is axiomatized by finitely many schemes, and its characteristic axiom is packet denial. Secondly, $\All$ is the logic of all finite frames that are intersections of an $\ILM$-frame and an $\ILP$-frame. Thirdly, it consists of all formulas of interpretability logic whose arithmetical instances in all arithmetical theories are provable in the weak theory~$\Sb$.

The proof is based on finite trees in which some nodes may be hidden from others. These trees have to satisfy one condition, and it is exactly the condition that is expressed by packet denial (Proposition~\ref{prop:correspondence}). We have also shown that $\All$ is decidable and has the finite model property. The definition of $\All$ refers to all arithmetical theories. By Theorem~\ref{thm:robust} and Remark~\ref{rem:variants}, several variants of this definition yield the same logic. It is even sufficient to consider those theories that have the same axioms as the finitely axiomatized theory $T_0$ from Section~\ref{ssec:visser}, but may define them by another formula. The interpretability logic of $T_0$ itself is~$\ILP$. So the difference between $\ILP$ and $\All$ is only due to the way in which the axioms are presented.

For a finite axiomatization, the extension of the language is essential. By Theorem~\ref{thm:B}, $\All$ cannot be axiomatized over $\IL$ by finitely many axiom schemes in the usual language, if the only rules are modus ponens and necessitation. This is not even possible with infinitely many schemes, if the number of their propositional letters is bounded.

We close with some further questions.

\emph{A single theory.} By definition, $\All$ is an intersection of infinitely many logics. Is it also the interpretability logic of a single theory? This question is mentioned in \cite[p.~52]{JoostenThesis} and \cite[pp.~12--13]{Mikec}, which we leave for future work.

\emph{Complexity.} The decision procedure in Section~\ref{ssec:proofA} is based on trees of doubly exponential size, and we have not tried to optimize it. What is the computational complexity of $\All$?

\emph{Axiomatizations in the usual language.} Every axiomatization of $\All$ over $\IL$ in the usual language needs infinitely many schemes. Is there a natural axiomatization of this kind? How are the formulas $\Psi_n$ from Section~\ref{sec:letters} related to the series of principles in \cite{GJ-series,Mikec}?

\emph{The two-sorted language.} Theorem~\ref{thm:A} is restricted to unmarked formulas. Which formulas of the two-sorted language are valid for all theories? By Remark~\ref{rem:marked}, this question is closely related to the problem of determining the provability logic of~$\Sb$. The marks can also be interpreted by an arbitrary finitely axiomatized subtheory $U$ of $T$ that contains $\Sb$, and the proof of Theorem~\ref{thm:arsound} remains valid with small changes. Which formulas of the two-sorted language are valid for natural pairs of theories, such as $U=I\Sigma_1$ and $T=\PA$?

\section*{Declaration of generative AI}

OpenAI's GPT-5.6 Sol assisted with the language, exposition and revising of portions of the manuscript. The author has checked it, and takes responsibility for the content of the manuscript.

\end{document}